\documentclass[12pt,reqno]{amsart}
\usepackage[T1]{fontenc}
\usepackage{txfonts}
\usepackage{a4wide}
\allowdisplaybreaks 
\usepackage{color}
\usepackage{exscale}
\usepackage{relsize}
\usepackage{graphicx}
\usepackage[pagewise]{lineno}
\usepackage[titletoc, title]{appendix}

 \usepackage{verbatim}
\numberwithin{equation}{section}

\newtheorem{theorem}{Theorem}[section]
\newtheorem{proposition}[theorem]{Proposition}

\newtheorem{lemma}[theorem]{Lemma}

\theoremstyle{definition}

\theoremstyle{remark}
\newtheorem{remark}[theorem]{Remark}

\usepackage{mathtools,bm,enumitem,bigints}
\usepackage[hidelinks]{hyperref}
\newcommand{\R}{\mathbb R}
\newcommand{\dd}{\,\mathrm dx}

\newcommand{\norm}[2][]{\left\lVert #2\right\rVert_{#1}}
\newcommand{\abs}[1]{\left\lvert #1\right\rvert}
\newcommand{\E}{\mathcal E}
\newcommand{\QQ}{\mathcal Q}
\newcommand{\MM}{\mathcal M}
\newcommand{\ind}{\mathbf 1}
\newcommand{\loc}{\mathrm{loc}}

\begin{document}
\title[Sharp stability for Gagliardo--Nirenberg--Sobolev inequalities]{Sharp stability for Gagliardo--Nirenberg--Sobolev inequalities with compactly supported extremals}
\author{Fengshuang Gao}
\address{School of Mathematics, Nanjing University of Aeronautics and Astronautics, Jiangsu, P.R.China}
\email{gfs@nuaa.edu.cn}
\author{Yuxia Guo}
\address{Department of Mathematical Science, Tsinghua University, Beijing, P.R.China}
\email{yguo@mail.tsinghua.edu.cn}

\begin{abstract}
We are concerned with the quantitative stability of the sharp Gagliardo--Nirenberg--Sobolev inequality
\[
 \|u\|_{1+s}
 \leq A\|\nabla u\|_p^\theta
 \|u\|_{\frac{ps}{p-1}}^{1-\theta},
\]
where $1<p<N$, $(p-1)/p<s<p-1$ and $\theta$ is determined by scaling. In this range, the extremals are compactly supported. Under suitable normalization conditions, we establish a global stability
estimate in $\dot W^{1,p}(\R^N)\cap L^{\frac{ps}{p-1}}(\R^N)$. Moreover, we prove that the optimal exponent is $\max\{2,p\}$ at small distances and $ps/(p-1)$ at large distances.

A major difficulty arises from the compact support of the extremals. By analyzing the associated singular Sturm--Liouville problems, we establish a spectral gap for the linearized operator. Although this spectral gap holds only on the support of the extremal, we show that it yields a local stability estimate for arbitrary small perturbations in the whole space. The global estimate then follows by concentration--compactness and the
normalization conditions.
\end{abstract}

\maketitle

\section{Introduction}\label{sec:intro}
Given a sharp functional inequality, it is natural to ask whether a function with small deficit must be close to the
set of extremals. The problem of quantifying this closeness in terms of the deficit is known as the quantitative stability problem. In recent years, this problem has attracted considerable attention, and quantitative stability estimates have been established for a wide range of inequalities.

A pioneering result in this direction was obtained by Bianchi and Egnell \cite{BE}, who established a quantitative
stability estimate for the classical Sobolev inequality in $\dot W^{1,2}(\R^N)$. For general $1<p<N$, the first stability estimate was obtained in \cite{CFMP09}, with the distance to the set of extremals measured in $L^{p^*}(\R^N)$, where $p^*=Np/(N-p)$. Stability in the stronger $\dot W^{1,p}(\R^N)$ norm was subsequently established in \cite{FN} for $2<p<N$ and in \cite{Neu20} for the full range $1<p<N$. The question of the optimal exponent was settled by Figalli and Zhang \cite[Theorem~1.1]{FZ}, who proved that for every $1<p<N$, there exists a constant $c_{N,p}>0$ such that
\[
 \frac{\|\nabla u\|_p}{\|u\|_{p^*}}-S_{N,p}
 \geq c_{N,p}
 \left(\inf_{v\in\mathcal M_p}
 \frac{\|\nabla u-\nabla v\|_p}
 {\|\nabla u\|_p}\right)^{\max\{2,p\}}
\]
for all nonzero $u\in\dot W^{1,p}(\R^N)$, where $S_{N,p}$ is the sharp Sobolev constant and $\mathcal M_p$ denotes the set of nonzero extremals. Moreover, the exponent $\max\{2,p\}$ is optimal.

Beyond the Sobolev inequality, sharp quantitative stability estimates have been established for the isoperimetric inequality \cite{CL12,FMP10,FMP08} and the Brunn--Minkowski inequality \cite{FMP10,FJ17,FHT}. For the Caffarelli--Kohn--Nirenberg inequalities \cite{CKN84}, the optimal exponent may depend on the
weights \cite{FP24,WW22}. We also refer to \cite{CFLL24,DTHS,DTCKN,ZZCKN} for related stability estimates and to
\cite{WWFS,ZZFS} for the stability of critical points along the Felli--Schneider curve.

In this paper, we are concerned with the stability of the sharp Gagliardo--Nirenberg--Sobolev (GNS) inequality
\begin{equation}\label{1-1}
 \|u\|_q\leq A\|\nabla u\|_p^\theta
              \|u\|_r^{1-\theta},
\end{equation}
where $N\geq2$, $1<p<N$, $1<r<q<p^*$ and $\theta\in(0,1)$ is determined by
\begin{equation}\label{ad1-2}
 \frac1q=\theta\left(\frac1p-\frac1N\right)
          +\frac{1-\theta}{r}.
\end{equation}
Here $A$ denotes the best constant in \eqref{1-1}, and $u$ belongs to the space
\[
 X=\{u\in L^r(\R^N):
          \nabla u\in L^p(\R^N;\R^N)\},
\]
endowed with the norm
\[
 \|u\|_X=\|\nabla u\|_p+\|u\|_r.
\]
In contrast to the Sobolev inequality, the best constant and the extremals of \eqref{1-1} are explicitly known only for certain choices of the exponents (see \cite{Agueh08,DPD02,DPD03}). Consequently, the study of quantitative stability has so far been largely restricted to these cases.

In particular, when  $q=1+s$, $r=ps/(p-1)$ with   $(p-1)/p<s<p-1$. It follows from \cite[Theorem~3.1]{DPD03} and \cite[Corollary~3.4(ii)]{Agueh08} that the nonzero nonnegative extremals of \eqref{1-1} are precisely
\begin{equation}\label{1-2}
 a\,w(b(\cdot-y)),\qquad a,b>0,\quad y\in\R^N,
\end{equation}
where
\begin{equation}\label{ad1-1}
 w(x)=\left(1-|x|^k\right)_+^\beta,\qquad k=\frac p{p-1},\qquad
 \beta=\frac{p-1}{p-1-s}.
\end{equation}
In this case, $1<r<q<p$ and \eqref{1-1} reduces to 
\begin{equation}\label{add1-1}
 \|u\|_{1+s}
 \leq A\|\nabla u\|_p^\theta
       \|u\|_{\frac{ps}{p-1}}^{1-\theta}.
\end{equation}
 In the present paper, we are concerned with the stability of the family of GNS inequalities corresponding to \eqref{add1-1}. 

To put our results into perspective, we briefly recall some related stability results for another family of GNS inequalities, namely,
\[
 \|u\|_{2t}\leq A_{N,t}\|\nabla u\|_2^{\theta_t}
                     \|u\|_{t+1}^{1-\theta_t},
\]
where $1<t<N/(N-2)$ if $N\geq3$ and $1<t<\infty$ if $N=2$, $\theta_t$ is given by \eqref{ad1-2}.  The nonnegative extremals of this inequality are precisely the functions of the form
\[
 a\,w_t(b(\cdot-y)),\qquad
 a\ne0,\quad b>0,\quad y\in\R^N,
\]
where
\[
 w_t(x)=(1+|x|^2)^{-\frac1{t-1}}.
\]
In contrast to the compactly supported extremals in \eqref{1-2}, these extremals are positive
throughout $\R^N$. One approach to the stability of this family of inequalities relies on a transformation which maps GNS extremals to Sobolev extremals in higher dimensions. This idea was exploited by Carlen and Figalli \cite{CF13} in the case $N=2$ and $t=3$ to derive a quantitative stability estimate from the Bianchi--Egnell inequality in dimension four. With the aid of a continuous-dimensional version of the Bianchi--Egnell inequality \cite{Seuffert17}, Seuffert \cite{Seuffert} extended their result to all $N\geq2$ and the full range of admissible
exponents $t$. For $1<t<(2N+1)/(2N-3)$, a stronger estimate involving also the $L^2$-distance between
the gradients was obtained in \cite{Nguyen}. The applicability of this approach, however, depends crucially on the explicit form of the extremals. In particular, the transformation used in \cite{CF13,Nguyen,Seuffert} does not carry over directly to the compactly supported extremals in \eqref{1-2}.

An alternative approach is provided by entropy methods for fast diffusion equations, which have been used to derive improved GNS inequalities with explicit remainder terms \cite{DT13,DT16}. More recently, constructive stability estimates were obtained along these lines in \cite{BDNS25} under suitable decay assumptions at infinity.  For the family under consideration, however, the corresponding evolution equation is of porous medium type even in the case $p=2$. Although improved inequalities have also been obtained in this setting \cite[Sections~4.2 and~5.3]{DT16}, the corresponding remainder terms do not directly control the distance to the set of extremals in $X$.

Recently, Zhang and Zhang \cite{ZZ} established a quantitative stability estimate for GNS inequalities in both the sublinear and superlinear cases for $p=2$ by a variational approach. A key observation in their proof is that, under a suitable normalization, the deficit can be expressed, up to a multiplicative constant, as
\[
 I(U+h)-I(U),
\]
where $I$ is the associated energy functional, $U$ is a normalized extremal and $h$ is a perturbation of $U$. This reduction enabled them to derive quantitative stability estimates from the nondegeneracy of $U$. In fact, they showed that quantitative stability is equivalent to the nondegeneracy of the corresponding ground states (see \cite[Section~4]{ZZ}).

 Motivated by \cite{ZZ}, we aim to establish a sharp quantitative stability estimate for \eqref{add1-1} in the full range $1<p<N$. To state our main result, we define the deficit associated with \eqref{1-1} by
\begin{equation}\label{1-3}
 \delta[u]=\left(A\|\nabla u\|_p^\theta\|u\|_r^{1-\theta}\right)^\gamma
 -\|u\|_q^\gamma
\end{equation}
where $\frac1\gamma=\frac\theta p+\frac{1-\theta}{r}$.  As in  \cite[Theorem~1.2]{ZZ}, we impose the normalization conditions
\begin{equation}\label{1-4}
 \|u\|_q=\|w\|_q,\qquad
 \frac{\|u\|_r^r}{\|\nabla u\|_p^p}
 =\frac{\|w\|_r^r}{\|\nabla w\|_p^p} =\frac{N+k[p(\beta-1)+1]}{N(\beta k)^p}.
\end{equation}
The  extremals satisfying \eqref{1-4} form the set
\[
 \mathcal W_\pm=\{\pm w(\cdot-y):y\in\R^N\}.
\]
We denote 
\[
 d_X(u,\mathcal W_\pm)=\inf_{v\in\mathcal W_\pm}\|u-v\|_X
\]
and $\alpha=\max\{2,p\}$. Then our main result can be stated as follows.
\begin{theorem}\label{the1-1}
Let \(1<p<N\) and \((p-1)/p<s<p-1\). The following estimates hold
for every  \(u\in X\) satisfying \eqref{1-4}.
\begin{enumerate}[label=\textup{(\roman*)},leftmargin=2.5em]
\item For every \(D>0\) there exists \(c_D>0\), depending only on
\(N,p,s\) and \(D\), such that
\begin{equation}\label{1-5}
 \delta[u]\geq c_D d_X(u,\mathcal W_\pm)^\alpha
 \end{equation}
 whenever $\delta[u]\leq D$.
\item There exists \(c>0\), depending only on \(N,p,s\), such that
\begin{equation}\label{1-6}
 \delta[u]\geq c\min\{d_X(u,\mathcal W_\pm)^\alpha,\,
                            d_X(u,\mathcal W_\pm)^r\}.
\end{equation}
\end{enumerate}
\end{theorem}
For $p=2$ and $N>2$, Theorem~\ref{the1-1} \textup{(i)} recovers the stability estimate of Zhang and Zhang \cite[Theorem~1.2]{ZZ}. Moreover, \eqref{1-6} removes the restriction on the size of the deficit by replacing
$\alpha$ with the smaller exponent $r$ at large distances.  The necessity of the exponent $r$ at large distances can be seen directly from \eqref{1-3} and \eqref{1-4}, which yield
\[
 1+\frac{\delta[u]}{\|w\|_q^\gamma}
 =\frac{\|\nabla u\|_p^p}{\|\nabla w\|_p^p}
 =\frac{\|u\|_r^r}{\|w\|_r^r}.
\]
Since $r<p$, it follows that, for
$\delta[u]$ sufficiently large,
\[
 c\delta[u]^{1/r}
 \leq d_X(u,\mathcal W_\pm)
 \leq C\delta[u]^{1/r}
\]
for some positive constants $c$ and $C$.
In particular, the constant $c_D$ in
\eqref{1-5} cannot be chosen independently
of $D$.  In fact,  both exponents in \eqref{1-5} and \eqref{1-6} are optimal. More precisely, $\alpha=\max\{2,p\}$ cannot be
decreased as $d_X(u,\mathcal W_\pm)\to0$, whereas $r$ cannot be increased as $d_X(u,\mathcal W_\pm)\to\infty$. The proof of sharpness is given in Section~\ref{sec:global}.

We now outline the main ideas of the proof. Choose \(a_U,R>0\) so that $U(x)=a_Uw(x/R)$ satisfies
 \[
 \int_{\R^N}U^q\,dx=1,\qquad
 \int_{\R^N}U^r\,dx
 =\frac{1-\theta}{\theta}\int_{\R^N}|\nabla U|^p\,dx.
\]
The function \(U\) minimizes the functional
\[
 I(v)=\frac1p\int_{\R^N}|\nabla v|^p\,dx
      +\frac1r\int_{\R^N}|v|^r\,dx
\]
on the manifold
\[
 \MM_q=\left\{u\in X:\int_{\R^N}|u|^q\dd=1\right\},
\]
and satisfies
\[
 -\Delta_p U+U^{r-1}=\lambda U^{q-1}\qquad\text{in }\R^N
\]
for some \(\lambda>0\). For any $u\in X$ satisfying \eqref{1-4}, set $v(x)=a_Uu(x/R)$. Then
\[
 \|v\|_q=1,\qquad
 \|v\|_r^r=\frac{1-\theta}{\theta}\|\nabla v\|_p^p,\qquad
 \delta[v]=\frac{I(v)-I(U)}{I(U)}.
\]
After translation and a possible change of sign, we write \(v=U+h\). As in \cite{ZZ}, the stability problem thus reduces to estimating \(I(U+h)-I(U)\) from below. The main difficulty is to establish such a lower bound for sufficiently small perturbations $h$ in $X$. Once this local stability estimate is established, the global estimate follows from the compactness of minimizing sequences up to translations and the normalization conditions.

For $p=2$, Zhang and Zhang \cite[Proposition~3.3]{ZZ} established the local stability estimate by combining Ekeland variational principle with the nondegeneracy of $U$. More precisely, arguing by contradiction, they showed that the weak limit of the normalized perturbations satisfies the linearized equation in $\Omega=B_R$ and vanishes outside $\Omega$. The nondegeneracy of $U$, together with a suitable choice of translations, then implies that this limit is zero. Further energy estimates yield the desired contradiction.

In the above argument, the linearity of the Laplace operator and the quadratic structure of the gradient term in $I$ play a crucial role. For $p\ne2$, however,  the $p$-Laplace operator is nonlinear, and its linearization at $U$ involves the weight $|\nabla U|^{p-2}$, which degenerates for $p>2$ and becomes singular for $1<p<2$ as $|\nabla U|\to0$. Consequently, the argument in \cite{ZZ} does not readily extend to the general case.

To overcome these difficulties and obtain the local stability, we follow the strategy developed by Figalli and Zhang
\cite{FZ} for the Sobolev inequality.   For $a>1$, set
\[
 B_a(z,h)=\frac{|z+h|^a-|z|^a}{a}
           -|z|^{a-2}z\cdot h.
\]
It follows from the Euler--Lagrange equation satisfied by $U$ and the constraint
$\|U+h\|_q=1$ that
\[
 I(U+h)-I(U)
 =\E(h)-\lambda\int_{\R^N}B_q(U,h)\,dx,
\]
where
\[
 \E(h)=\int_{\R^N}B_p(\nabla U,\nabla h)\,dx
       +\int_{\R^N}B_r(U,h)\,dx.
\]
We can show that
\[
 \E(h)\geq c\|h\|_X^{\max\{2,p\}}
 \qquad\text{for }\|h\|_X\leq1.
\]
It therefore suffices to show that there exists
$\sigma>0$ such that
\begin{equation}\label{add11}
 \lambda\int_{\R^N}B_q(U,h)\,dx
 \leq(1-\sigma)\E(h)
\end{equation}
for all sufficiently small perturbations $h\in X$ satisfying the mass constraint and suitable orthogonality conditions. 

Our proof proceeds in two steps. We first establish a spectral gap for the linearized problem and then use it to derive the above  estimate.

To establish the spectral gap, we consider the weighted eigenvalue problem
\[
 \QQ(\varphi,\psi)
 =\mu\int_\Omega U^{q-2}\varphi\psi\,dx,
 \qquad \forall\,\psi\in H,
\]
where $\QQ$ is the symmetric bilinear form associated with the linearization of
\[
 -\Delta_p u+u^{r-1}=\lambda u^{q-1}
\]
at $u=U$, and $H$ is the weighted Sobolev space introduced in Section~\ref{sec:explicitgap}. 

Following Figalli and Neumayer \cite{FN}, we use separation of variables to reduce the above eigenvalue problem to a family of one-dimensional Sturm--Liouville problems on $(0,R)$. Although the interval is bounded, the vanishing of both $U$ and $|U'|$ at $R$ gives rise to a singular endpoint, so that the classical theory for regular problems does not apply directly. Adapting the arguments of \cite[Section~6]{FN}, we prove that, for each fixed $\ell$, the eigenvalues are simple and the $j$th eigenfunction has exactly $j-1$ zeros in $(0,R)$.

With these results at hand, we turn to the identification of the nonpositive eigenvalues and the corresponding
eigenspaces. In the Sobolev case, the extremal and its derivative with respect to the dilation parameter give the first two radial eigenfunctions \cite[Proposition~3.1]{FN}. In our case, however, the additional term
$U^{r-1}$ in the Euler--Lagrange equation implies that $U$ itself is no longer an eigenfunction. We therefore seek the first two radial eigenfunctions as linear combinations of $U$ and $x\cdot\nabla U$. By counting their zeros and comparing the eigenvalues for different spherical harmonic degrees, we conclude that $\QQ$ has Morse index one and
\[
 \ker\QQ=\operatorname{span}
 \{\partial_1U,\ldots,\partial_NU\}.
\]

We next use the spectral gap to prove \eqref{add11}. In the Sobolev case, the extremal is positive throughout $\R^N$ and the spectral gap holds on the whole space \cite{FZ}. In our case, however, the spectral gap holds only on $\Omega=B_R$, whereas the perturbations need not be supported in $\Omega$. Moreover, since $U$ vanishes on $\partial\Omega$, the smallness of $\|h\|_X$ does not guarantee that $|h|$ is small compared with $U$ near the boundary.

Arguing by contradiction, we consider a sequence $h_j\to0$ in $X$ satisfying the normalization and orthogonality
conditions such that
\[
\lambda\int_{\R^N}B_q(U,h_j)\,dx
\geq \left(1-\frac{1}{j}\right)\E(h_j).
\]
We first show that the integral of $B_q(U,h_j)$ over the region where $U$ vanishes or is small is negligible compared with $\E(h_j)$. To this end, fix $\varepsilon,\eta>0$. Since $r<q$, we use the term $B_r(U,h_j)$
in $\E(h_j)$ to control $B_q(U,h_j)$ on the set $\{U\leq\varepsilon,\ |h_j|\leq\eta\}$. The contribution from $\{|h_j|>\eta\}$ is estimated by a truncation argument. Combining these estimates and letting $\eta\to 0$, we obtain
\begin{equation}\label{add1-2}
 \lim_{\varepsilon\to 0}
 \limsup_{j\to\infty}
 \frac{1}{\E(h_j)}
 \int_{\{U\leq\varepsilon\}}
 B_q(U,h_j)\,dx=0.
\end{equation}

It therefore suffices to consider compact subsets of $\Omega$, where $U$ is bounded away from zero. By truncation and local compactness, we show that, up to a subsequence, there exists $\varphi\in L^2_{\loc}(\Omega)$ such that, for every $\eta>0$,
\[
 \frac{T_\eta(h_j)}{\sqrt{\E(h_j)}}
 \longrightarrow\varphi
 \quad\text{in }L^2_{\loc}(\Omega),
\]
where $T_\eta(h)=\max\{-\eta,\min\{h,\eta\}\}$. Combining this convergence with Taylor's formula, the estimate on $\{|h_j|>\eta\}$ and \eqref{add1-2}, we obtain
\[
 \lim_{j\to\infty}
 \frac{\lambda}{\E(h_j)}
 \int_{\R^N}B_q(U,h_j)\,dx
 =\frac{\lambda(q-1)}2
 \int_\Omega U^{q-2}\varphi^2\,dx.
\]

By convex duality, we further show that $\varphi\in H$ and
\[
\begin{aligned}
 \frac12\int_\Omega\Biggl[
 &|\nabla U|^{p-2}
 \left(
 |\nabla\varphi|^2+(p-2)
 \frac{|\nabla U\cdot\nabla\varphi|^2}
 {|\nabla U|^2}
 \right)+(r-1)U^{r-2}\varphi^2
 \Biggr]\,dx\leq1.
\end{aligned}
\]
Passing to the limit in the normalization and orthogonality conditions on $h_j$, we find that $\varphi$ satisfies the constraints required for the spectral gap. Consequently, the preceding estimates yield
\[
 1\leq\frac{\lambda(q-1)}2
 \int_\Omega U^{q-2}\varphi^2\,dx
 \leq1-\kappa,
\]
a contradiction.

Having established the local stability estimate, we use the compactness of minimizing sequences up to translations to show that functions with sufficiently small deficit are close to the set of extremals. The remaining case is then treated by exploiting the normalization conditions.

Finally, we mention that it would be interesting to extend our results to other families of GNS inequalities for which the extremals are explicitly known. We leave this question for future investigation. 

The paper is organized as follows. In Section~\ref{sec:normalization}, we introduce some preliminary results and reduce the proof of Theorem~\ref{the1-1} to the case $\|v\|_q=1$. Section~\ref{sec:explicitgap} is devoted to
the proof of the constrained spectral gap, which is subsequently used in Section~\ref{sec:localstability} to establish
the local stability estimate. In Section~\ref{sec:global}, we complete the proof of Theorem~\ref{the1-1} and establish the optimality of both exponents. Finally, Appendix~\ref{app:sl} contains the spectral analysis of the linearized operator and the proof of an identity in Section~\ref{sec:explicitgap}.

Throughout the paper, $c$ and $C$ denote positive constants that may vary from line to line. For two nonnegative quantities $A$ and $B$, we write $A\sim B$ if
\[
 cB\leq A\leq CB
\]
for some positive constants $c$ and $C$.

\section{Preliminaries and reduction to normalized stability}\label{sec:DPD}\label{sec:normalization}
Let $1<p<N$,  $\frac{p-1}{p}<s<p-1$, and define
\begin{equation}\label{2-1}
 r=\frac{ps}{p-1},\qquad q=1+s.
\end{equation}
We introduce the space
\begin{equation}\label{2-2}
 X=\{u\in L^r(\R^N):\nabla u\in L^p(\R^N;\R^N)\},
 \qquad \norm[X]{u}=\norm[p]{\nabla u}+\norm[r]{u},
\end{equation}
which is a Banach space.  Moreover, $X$ embeds continuously into $W^{1,p}(\R^N)$.  In fact,  by interpolation inequality, we have
\begin{align*}
 \|u\|_p\leq &C\|u\|_{p^*}^\eta\|u\|_r^{1-\eta}\leq  C\|\nabla u\|_p^\eta\|u\|_r^{1-\eta}\\
\leq& C\bigl(\|\nabla u\|_p+\|u\|_r\bigr),
\end{align*}
where $\eta\in(0,1)$  and $1/p=\eta/p^*+(1-\eta)/r$. In particular, bounded subsets of $X$ are bounded in $W^{1,p}(\R^N)$.

Throughout the paper,  we use the Gagliardo--Nirenberg--Sobolev inequality
\begin{equation}\label{2-3}
 \norm[q]{u}\leq A\norm[p]{\nabla u}^{\theta}\norm[r]{u}^{1-\theta}
\end{equation}
where $A$ is the optimal constant and $\theta$ is uniquely  determined by
\begin{equation}\label{2-4}
 \frac1q=\theta\left(\frac1p-\frac1N\right)+\frac{1-\theta}{r}.
\end{equation}
Noting that   $1<r<q<p$,  we have
\[
 0<\theta=\frac{1/r-1/q}{1/r-1/p+1/N}<1.
\]

By Del Pino--Dolbeault \cite[Theorem~3.1]{DPD03}, every nontrivial nonnegative extremal for \eqref{2-3} is of the form 
\begin{equation}\label{2-6}
 aw(t(x-y)),\qquad a,t>0,\quad y\in\R^N,
 \qquad w(x)=(1-|x|^k)_+^\beta,
\end{equation}
where $k$ and $\beta$ are given by
\begin{equation}\label{ad2-1}
 k=\frac p{p-1},\qquad \beta=\frac{p-1}{p-1-s}.
\end{equation}

%This family is also obtained in \cite[Corollary~3.4(ii)]{Agueh08}; the full equality classification follows from \cite[Theorem~3.1]{DPD03}. By the embeddings established above, cutoff and mollification approximate every $u\in X$ by smooth compactly supported functions in $L^r$ and $L^q$, with gradients converging in $L^p$. Thus the cited theorem applies to $X$. Since the extremals in \eqref{2-6} belong to $X$, the sharp constant and equality cases remain unchanged.

To select a fixed representative of this family, we define the functional
 \[
  I(u)=\frac1p\int_{\R^N}\abs{\nabla u}^p\dd+\frac1r\int_{\R^N}\abs u^r\dd,
  \]
 Set
\begin{equation}\label{2-5}
 \frac1\gamma=\frac\theta p+\frac{1-\theta}r.
\end{equation}
A direct calculation shows that  $0<\gamma<q$. Moreover, the Gagliardo--Nirenberg--Sobolev inequality yields the following estimate.
\begin{lemma}\label{le2-1}
There is a constant $C>0$ such that
\begin{equation}\label{2-7}
 \norm[q]{u}^{\gamma}\leq C I(u).
\end{equation}
\end{lemma}
\begin{proof}
Let $a=\theta\gamma/p$ and $b=(1-\theta)\gamma/r$.
Then $a,b\in(0,1)$ and $a+b=1$. By \eqref{2-3} and Young's inequality, we obtain
\[
 \norm[q]{u}^{\gamma}
 \leq A^{\gamma}\left(\int_{\R^N}\abs{\nabla u}^p\dd\right)^a
                    \left(\int_{\R^N}\abs u^r\dd\right)^b
 \leq A^{\gamma}\left(a\int_{\R^N}\abs{\nabla u}^p\dd+b\int_{\R^N}\abs u^r\dd\right),
\]
thus \eqref{2-7} holds.
\end{proof}
We now minimize $I(u)$ at fixed mass. Following Zhang--Zhang \cite[Section~3]{ZZ}, we consider
\begin{equation}\label{2-8}
 \inf_{u\in\MM_q}I(u),\qquad
 \MM_q=\left\{u\in X:\int_{\R^N}|u|^q\dd=1\right\}.
\end{equation}

\begin{lemma}\label{le2-2}
There are unique $a_U,R>0$ such that
\begin{equation}\label{2-9}
 U(x)=a_U w\left(\frac{x}{R}\right)=a_U\left(1-\left(\frac{|x|}{R}\right)^k\right)_+^\beta,
\end{equation}
satisfies
\begin{equation}\label{2-10}
 \int_{\R^N} U^q\dd=1,\qquad
 \int_{\R^N} U^r\dd=\frac{1-\theta}{\theta}\int_{\R^N}|\nabla U|^p\dd.
\end{equation}
Moreover,  for every $v\in X$,
\begin{equation}\label{2-11}
 I(v)\geq I(U)\left(\int_{\R^N}|v|^q\dd\right)^{\gamma/q},
\end{equation}
In particular,
\begin{equation}\label{2-12}
 \inf_{u\in\MM_q}I(u)=I(U)
 =\left[A^\gamma\gamma\theta^{\theta\gamma/p}
 (1-\theta)^{(1-\theta)\gamma/r}\right]^{-1}.
\end{equation}
Thus all real-valued minimizers of \eqref{2-8} are precisely $\pm U(\cdot-y)$, with $y\in\R^N$.
\end{lemma}
\begin{proof}
For $U(x)=a_U w(x/R)$,   \eqref{2-10} is equivalent to 
\begin{equation}\label{2-13}
 a_U^qR^N\int_{\R^N} w^q\dd=1,
 \qquad
 a_U^{p-r}R^{-p}=\frac{\theta}{1-\theta}
 \frac{\int_{\R^N} w^r\dd}{\int_{\R^N}|\nabla w|^p\dd}.
\end{equation}
This system has a unique solution $(a_U,R)\in(0,\infty)\times (0,\infty)$. 

Moreover, by \eqref{2-3}, Young's inequality, and $\theta\gamma/p+(1-\theta)\gamma/r=1$, we have
\begin{equation}\label{2-14}
\begin{aligned}
\frac{\|v\|_q^\gamma}
 {A^\gamma\gamma\theta^{\theta\gamma/p}(1-\theta)^{(1-\theta)\gamma/r}}
\leq&
 \left(\frac{\|\nabla v\|_p^p}{\theta\gamma}\right)^{\theta\gamma/p}
 \left(\frac{\|v\|_r^r}{(1-\theta)\gamma}\right)^{(1-\theta)\gamma/r}\\
 \leq&\frac1p\|\nabla v\|_p^p+\frac1r\|v\|_r^r=I(v),
\end{aligned}
\end{equation}
where equality in the last inequality holds precisely when
\[
 \|v\|_r^r=\frac{1-\theta}{\theta}\|\nabla v\|_p^p.
\]
Both inequalities are equalities for $v=U$, and $\|U\|_q=1$. Hence 
\[
I(U)=\frac{1}
 {A^\gamma\gamma\theta^{\theta\gamma/p}(1-\theta)^{(1-\theta)\gamma/r}}
\]
 and \eqref{2-11}--\eqref{2-12} are obtained.

Finally, if $v\geq0$, $v\in\MM_q$, and $I(v)=I(U)$,  \eqref{2-14} and the classification in \eqref{2-6} give
\[
 v=aw(t(\cdot-y)),\qquad
 \|v\|_q=1,\qquad
 \|v\|_r^r=\frac{1-\theta}{\theta}\|\nabla v\|_p^p.
\]
Thus $v=U(\cdot-y)$ in the nonnegative case.

 For an arbitrary real-valued minimizer $v$,
\[
 I(|v|)=I(v).
\]
Hence $|v|=U(\cdot-y)$. Moreover, on $B_R(y)$, put
$\sigma=v/U(\cdot-y)$. Since $U(\cdot-y)$ is positive and $C^1$ in $B_R(y)$, we have
\[
 \sigma\in W^{1,p}_{\loc}(B_R(y)),\qquad
 \sigma^2=1,\qquad 2\sigma\nabla\sigma=\nabla(\sigma^2)=0.
\]
Thus, \(\sigma\) is constant on \(B_R(y)\), with \(\sigma=1\) or \(\sigma=-1\). It follows that
\[
v=\pm U(\cdot-y)\quad\text{in }\mathbb{R}^N.
\]

Conversely, every function of the form \(\pm U(\cdot-y)\) has unit mass and energy \(I(U)\).
\end{proof}

By the Lagrange multiplier rule, there is a constant $\lambda$ such that 
\begin{equation}\label{2-15}
 -\Delta_pU+U^{r-1}=\lambda U^{q-1}\quad\text{in }\R^N,
\end{equation}
where $\lambda=\|\nabla U\|_p^p+\|U\|_r^r
 =\frac1\theta\|\nabla U\|_p^p>0$. We next relate $U$ to the constraints in Theorem~\ref{the1-1}.  
 
 Let $a_U,R$ be the constants in Lemma~\ref{le2-2}, so that $U=a_U w(\cdot/R)$, and set
\[
 I_0=I(U),\qquad \mathcal M_\pm=\{\pm U(\cdot-y):y\in\R^N\},\qquad
 d_X(v,\mathcal M_\pm)=\inf_{f\in\mathcal M_\pm}\|v-f\|_X.
\]
Define
\begin{equation}\label{2-17}
 \mathcal A=\left\{v\in X:\int_{\R^N}|v|^q=1,\quad
 \int_{\R^N}|v|^r=\frac{1-\theta}{\theta}\int_{\R^N}|\nabla v|^p\right\}.
\end{equation}
For \(u\in\mathcal A\), $\delta[u]$ can be expressed in terms of $I(u)$ as follows.

\begin{lemma}\label{le2-4}
Let $u\in X$ satisfy
\begin{equation}\label{2-18}
 \int_{\R^N}|u|^q\dd=1,\qquad
 \int_{\R^N}|u|^r\dd=\frac{1-\theta}{\theta}\int_{\R^N}|\nabla u|^p\dd,
\end{equation}
Then
\begin{equation}\label{2-19}
 \delta[u]=\frac{I(u)-I(U)}{I(U)}.
\end{equation}
\end{lemma}
\begin{proof}
By \eqref{2-10} and \eqref{2-18},
\[
 \frac{\|\nabla u\|_p^p}{\|\nabla U\|_p^p}
 =\frac{\|u\|_r^r}{\|U\|_r^r}=\frac{I(u)}{I(U)}.
\]
Since $A^\gamma\|\nabla U\|_p^{\theta\gamma}\|U\|_r^{(1-\theta)\gamma}=1$,
\[
 \delta[u]+1
 =\left(\frac{I(u)}{I(U)}\right)^{\theta\gamma/p+(1-\theta)\gamma/r}
 =\frac{I(u)}{I(U)}.
\]
\end{proof}
By Lemma~\ref{le2-4}, for $u\in\mathcal A$,
$\delta[u]\leq D
\text{ if and only if }
I(u)\leq (1+D)I_0.
$
For $u\in X$, put $v(x)=a_U u(x/R)$. Then
\[
 \|v\|_q^q=a_U^qR^N\|u\|_q^q,\qquad
 \|v\|_r^r=a_U^rR^N\|u\|_r^r,\qquad
 \|\nabla v\|_p^p=a_U^pR^{N-p}\|\nabla u\|_p^p.
\]
Moreover,  by \eqref{2-10}, we obtain
\[
 a_U^qR^N\|w\|_q^q=1,\qquad
 a_U^{r-p}R^p\frac{\|w\|_r^r}{\|\nabla w\|_p^p}
 =\frac{1-\theta}{\theta}.
\]
Consequently, there is a one-to-one correspondence between $\mathcal A$ and 
\[
\left\{u\in X:\ u\text{ satisfies }\eqref{1-4}\right\}.
\]

By \eqref{2-4},
\begin{equation}\label{2-20}
 \delta[v]=a_U^\gamma R^{N\gamma/q}\delta[u]
 =\|w\|_q^{-\gamma}\delta[u].
\end{equation}
In particular, for any fixed $D>0$, the condition $\delta[u]\leq D$ is equivalent to
\[
\delta[v]\leq D\|w\|_q^{-\gamma}.
\]
Furthermore, 
\[
\begin{gathered}
 d_X(v,\mathcal M_\pm)=\inf_{f\in\mathcal W_\pm}
 \left\{a_U R^{N/p-1}\|\nabla(u-f)\|_p
       +a_U R^{N/r}\|u-f\|_r\right\}.
\end{gathered}
\]
Hence, with $m=a_U\min\{R^{N/p-1},R^{N/r}\}$ and
$M=a_U\max\{R^{N/p-1},R^{N/r}\}$,
\begin{equation}\label{2-21}
 m\,d_X(u,\mathcal W_\pm)\leq d_X(v,\mathcal M_\pm)
 \leq M\,d_X(u,\mathcal W_\pm).
\end{equation}
Thus Theorem~\ref{the1-1}\textup{(i)} is equivalent to the following statement.

\begin{theorem}\label{the2-5}
For every $D>0$ there exists $c_D>0$, depending only on $D$ and the fixed parameters,
such that for all  $u\in\mathcal A$ with $\delta[u]\leq D$
\begin{equation}\label{2-22}
\delta[u]\geq c_D d_X(u,\mathcal M_\pm)^\alpha.
\end{equation}
\end{theorem}
Likewise, \eqref{2-21} gives
\[
\begin{aligned}
 \min\{m^\alpha,m^r\}\min\{d_X(u,\mathcal W_\pm)^\alpha,d_X(u,\mathcal W_\pm)^r\}
 \leq\min\{d_X(v,\mathcal M_\pm)^\alpha,d_X(v,\mathcal M_\pm)^r\}\\
 \leq\max\{M^\alpha,M^r\}\min\{d_X(u,\mathcal W_\pm)^\alpha,d_X(u,\mathcal W_\pm)^r\}.
\end{aligned}
\]
This proves the equivalence of Theorem~\ref{the1-1}\textup{(ii)} and the following result.
\begin{theorem}\label{the5-1}
There exists $c>0$, depending only on the fixed parameters, such that, for all
$u\in\mathcal A$,
\begin{equation}\label{5-1}
 \delta[u]\geq c\min\{d_X(u,\MM_\pm)^\alpha,d_X(u,\MM_\pm)^r\}.
\end{equation}
\end{theorem}
 The proof of the above theorems will be given in Section~\ref{sec:global}.  
 \vskip 8pt
 By Lemma \ref{le2-4}, for \(u\in\mathcal A\) with \(\delta[u]\leq D\), the computation of \(\delta[u]\) reduces to evaluating \(I(u)-I(U)\).  To this end, we establish the following lemma.

For $a>1$ and $z,h\in\R^m$, with $m=1$ or $m=N$, define
\begin{equation}\label{2-23}
 B_a(z,h)=\frac{|z+h|^a-|z|^a}{a}-|z|^{a-2}z\cdot h.
\end{equation}
At $z=0$, the linear term is defined to be zero.

\begin{lemma}\label{le2-6}
For each $a>1$, there exist $c_a,C_a>0$ such that
\begin{equation}\label{2-24}
 c_a(|z|+|h|)^{a-2}|h|^2\leq B_a(z,h)
 \leq C_a(|z|+|h|)^{a-2}|h|^2,
\end{equation}
where both sides are understood to be zero when \(z=h=0\).  Moreover,  $B_a(z,h)\leq C_a|h|^a$ if $1<a<2$. And if $a\geq2$, then
\begin{equation}\label{2-25}
 B_a(z,h)\leq C_a(|z|^{a-2}|h|^2+|h|^a),\qquad
 B_a(z,h)\geq c_a|h|^a.
\end{equation}
\end{lemma}
\begin{proof}
The assertion is immediate when $h=0$, so assume that $h\ne0$.

First suppose that $|h|\leq|z|/2$. Then $z\ne0$ and
\begin{equation}\label{2-26}
 \frac{|z|}{2}\leq |z+th|\leq\frac{3|z|}{2},
 \qquad 0\leq t\leq1.
\end{equation}
For $F(\xi)=|\xi|^a/a$ ,  Taylor's formula gives
\begin{equation}\label{2-27}
 B_a(z,h)=\int_0^1(1-t)\,h\cdot D^2F(z+th)h\,dt.
\end{equation}
For $\xi\ne0$, we have
\[
 h\cdot D^2F(\xi)h
 =|\xi|^{a-2}|h|^2
  +(a-2)|\xi|^{a-4}(\xi\cdot h)^2.
\]
Since $0\leq(\xi\cdot h)^2\leq|\xi|^2|h|^2$, it follows that
\[
\begin{aligned}
 \min\{1,a-1\}|\xi|^{a-2}|h|^2\leq h\cdot D^2F(\xi)h\leq\max\{1,a-1\}|\xi|^{a-2}|h|^2.
\end{aligned}
\]
Then \eqref{2-26} implies
\[
 |z+th|^{a-2}\sim |z|^{a-2}.
\]
Substituting these estimates into \eqref{2-27}, we obtain
\[
 c_a|z|^{a-2}|h|^2\leq B_a(z,h)
 \leq C_a|z|^{a-2}|h|^2.
\]
Since $|z|\leq|z|+|h|\leq3|z|/2$, this proves
\eqref{2-24} in the first case.

Suppose now that \(|h|>|z|/2\). We first show that
\[
c_a|h|^a\leq B_a(z,h)\leq C_a|h|^a.
\]
Observing that
\[
\frac{B_a(z,h)}{|h|^a}
=B_a\left(\frac{z}{|h|},\frac{h}{|h|}\right),
\]
it suffices to  prove
\[
c_a\leq B_a(z,h)\leq C_a
\]
on the compact set
\[
\{(z,h): |z|\leq 2,\ |h|=1\}.
\]
The function $B_a$ is continuous.
Moreover, strict convexity of $F$ implies
\[
 F(z+h)>F(z)+DF(z)\cdot h,
\]
$\text{whenever }h\ne0$. Consequently $B_a$ is strictly positive on the compact set
$\{(z,h):|z|\leq2,\ |h|=1\}$, and
\[
 0<\min_{|z|\leq2,\ |h|=1}B_a(z,h)
 \leq\max_{|z|\leq2,\ |h|=1}B_a(z,h)<\infty.
\]
Since $|h|\leq|z|+|h|<3|h|$, in this case,
\[
 (|z|+|h|)^{a-2}|h|^2\sim|h|^a,
\]
we obtain \eqref{2-24}.

The remaining bounds follow from 
\[
(|z|+|h|)^{a-2}
\leq
\begin{cases}
|h|^{a-2}, & \hbox{ if }1<a<2,\\[2mm]
C_a\bigl(|z|^{a-2}+|h|^{a-2}\bigr), &\hbox{ if } a\geq 2.
\end{cases}
\]
The proof is completed.
\end{proof}

%\begin{lemma}[Exact mass and energy identities]\label{le3-9}
%If $U+h\in\MM_q$, then
%\begin{gather}
% \int_{\R^N} U^{q-1}h\dd=-\int_{\R^N} \left(\frac{|U+h|^q-U^q}{q}-U^{q-1}h\right)\dd,\label{3-23}\\
% I(U+h)-I(U)=\E(h)-\lambda\int_{\R^N} \left(\frac{|U+h|^q-U^q}{q}-U^{q-1}h\right)\dd.
%\end{gather}
%\end{lemma}

\section{The constrained spectral gap}\label{sec:weightedcompact}\label{sec:explicitgap}

Let \(R\) be as defined in Lemma~\ref{le2-2}, and set \(\Omega:=B_R\). For \(x\in\Omega\setminus\{0\}\), define
\[
 W=|\nabla U|^{p-2},
 \qquad V=U^{r-2}.
\]
Consider the weighted space \(H\) defined by
\[
 H=\left\{\varphi\in W^{1,1}_{\loc}(\Omega):
 \int_\Omega W|\nabla\varphi|^2\dd+\int_\Omega V\varphi^2\dd<\infty\right\}
\]
with the norm 
\[
 \norm[H]{\varphi}^2=\int_\Omega W|\nabla\varphi|^2+V\varphi^2\dd,
\]
and the associated inner product
 \begin{equation}\label{3-1}
 (\varphi,\psi)_H
 =\int_\Omega W\nabla\varphi\cdot\nabla\psi\dd
  +\int_\Omega V\varphi\psi\dd.
\end{equation}
We next show that \(H\), endowed with the inner product \eqref{3-1}, is a Hilbert space.
\begin{lemma}\label{le3-1}
The space $H$, equipped with the inner product \eqref{3-1}, is a Hilbert space.
\end{lemma}
\begin{proof}
We first establish the local integrability properties of the weights.
For every open set \(D\) compactly contained in \(\Omega\), the positivity and continuity of \(U\) imply that
\[
 0<c_D\leq U\leq C_D\text{ on }D,
 \qquad V,V^{-1}\in L^\infty(D).
\]
By \eqref{2-9}, for $0<|x|<R$,
\[
 |\nabla U(x)|=\frac{a_U\beta k}{R^k}|x|^{k-1}
 \left(1-\left(\frac{|x|}{R}\right)^k\right)^{\beta-1}.
\]
In particular, near the origin,
\[
 |\nabla U(x)|\sim |x|^{1/(p-1)},
 \]
 thus
 \[
 W^{-1}(x)\sim |x|^{-(p-2)/(p-1)}.
\]
For $1<p\leq 2$, $W^{-1}$ is locally bounded, whereas for $p>2$, 
$0<(p-2)/(p-1)<1<N$, and hence, for sufficiently small $\rho>0$,
\[
 \int_{B_\rho}|x|^{-(p-2)/(p-1)}\dd
 =|\mathbb S^{N-1}|\int_0^\rho
 t^{N-1-(p-2)/(p-1)}\,dt<\infty.
\]
On the other hand, \(W^{-1}\) is bounded on every compact subset of \(\Omega\setminus\{0\}\),
we conclude that $W^{-1}\in L^1(D)$.

Since $V^{-1}$, $W^{-1}\in L^1(D)$, it yields from H\"older's inequality that
\begin{equation}\label{ad3-5}
\begin{aligned}
 \int_D|\varphi|\dd
 &\leq\left(\int_D V\varphi^2\dd\right)^{1/2}
       \left(\int_D V^{-1}\dd\right)^{1/2}\\
 \int_D|\nabla\varphi|\dd
 &\leq\left(\int_D W|\nabla\varphi|^2\dd\right)^{1/2}
       \left(\int_D W^{-1}\dd\right)^{1/2}.
\end{aligned}
\end{equation}
Consequently
\[
 \|\varphi\|_{W^{1,1}(D)}\leq C_D\|\varphi\|_H.
\]

To prove completeness, let $\{\varphi_j\}_j$ be
Cauchy in $H$. Since 
\[
0<V(x)<\infty, a.e.\, x\in\Omega, \quad 0<W(x)<\infty, a.e.\, x\in\Omega\setminus\{0\},
\]
The completeness of $L^2(\Omega)$ implies that $L^2(\Omega, V\,dx)$ and $L^2(\Omega, W\,dx, \mathbb{R}^N)$ are  complete.  Thus
\[
\begin{aligned}
 \varphi_j&\longrightarrow\varphi
 &&\text{in }L^2(\Omega,V\,dx),\\
 \nabla\varphi_j&\longrightarrow g
 &&\text{in }L^2(\Omega,W\,dx;\R^N).
\end{aligned}
\]
Applying the estimates in \eqref{ad3-5} to \(\varphi_j-\varphi\) and \(\nabla\varphi_j-g\), respectively, we obtain
\[
\varphi_j\to\varphi,\qquad
\nabla\varphi_j\to g
\quad\text{in } L^1(D)
\]
for every $D$ compactly contained in $\Omega$. Therefore, for $\zeta\in C_c^\infty(\Omega)$
and $1\leq i\leq N$,
\[
\begin{aligned}
 \int_\Omega\varphi\,\partial_i\zeta\dd
 =\lim_j\int_\Omega\varphi_j\,\partial_i\zeta\dd
 =-\lim_j\int_\Omega\partial_i\varphi_j\,\zeta\dd
 =-\int_\Omega g_i\zeta\dd.
\end{aligned}
\]
Thus $\varphi\in W^{1,1}_{\loc}(\Omega)$ with 
$\nabla\varphi=g$.  Consequently, $\varphi\in H$ and
\[
 \|\varphi_j-\varphi\|_H^2
 =\int_\Omega W|\nabla\varphi_j-g|^2\dd
  +\int_\Omega V|\varphi_j-\varphi|^2\dd\to0.
\]
This proves that $H$ is Hilbert.
\end{proof}
\begin{lemma}\label{le3-4}
The embedding $H\hookrightarrow L^2(\Omega, U^{q-2}\dd)$ is compact.
\end{lemma}
\begin{proof}
Let $\{\varphi_j\}$ be bounded in $H$. On each set $D$ compactly contained in $\Omega$,  if $1<p\leq 2$, we have
\[
\|\varphi_j\|_{H^1(D)}\leq C.
\]
Thus, up to a subsequence,  we obtain 
\begin{equation}\label{ad3-6}
 \varphi_j\rightharpoonup\varphi\text{ in }H, \quad \varphi_j\to\varphi\text{ in }L^2_{\loc}(\Omega).
\end{equation}

On the other hand, if $p>2$, choose
\begin{equation}\label{3-8}
 \max\left\{1,\frac{2N}{N+2}\right\}<\ell<\frac{2N}{N+\frac{p-2}{p-1}}<2.
\end{equation} 
Since $W(x)\sim |x|^{\frac{p-2}{p-1}}$ near $x=0$ and $\frac{\frac{p-2}{p-1}\ell}{2-\ell}<N$, we obtain 
\[
W^{-\ell/(2-\ell)}\in L^1(D).
\]
Thus, it yields from H\"older's inequality that
\begin{equation}\label{3-9}
\begin{aligned}
 \norm[L^\ell(D)]{\nabla \varphi_j}^2
 \leq&\left(\int_DW|\nabla \varphi_j|^2\dd\right)
 \left(\int_DW^{-\ell/(2-\ell)}\dd\right)^{(2-\ell)/\ell}\\
 \leq&C\int_DW|\nabla \varphi_j|^2\dd,
 \end{aligned}
\end{equation}
and 
\[
 \|\varphi_j\|_{W^{1,\ell}(D)}
 \leq C\left(\|\varphi_j\|_{L^2(D)}+
       \left(\int_DW|\nabla \varphi_j|^2\dd\right)^{1/2}\right).
\]
Combining this with \eqref{3-8}, we conclude that \eqref{ad3-6} also holds for $p>2$.

For any fixed constant $\varepsilon>0$,   there exists a smooth domain $D_\varepsilon$ compactly contained in $\Omega$ such that
\[
\{x\in\Omega:U(x)>\varepsilon\}\subset D_\varepsilon.
\]
From \eqref{ad3-6}, we have
\[
\int_{\{U>\varepsilon\}}U^{q-2}|\varphi_j-\varphi|^2\dd\to0,
\]
as $j\to \infty$. In addition, 
\[
\begin{aligned}
 \int_{\{x\in\Omega:U(x)\leq\varepsilon\}}U^{q-2}|\varphi_j-\varphi|^2\dd
 &\leq\varepsilon^{q-r}\int_\Omega V|\varphi_j-\varphi|^2\dd
 \leq C\varepsilon^{q-r},
\end{aligned}
\]
thus 
\[
\limsup_j\int_\Omega U^{q-2}|\varphi_j-\varphi|^2\leq C\varepsilon^{q-r}.
\]
Letting $\varepsilon\to 0$,  we complete the proof.
\end{proof}

With $\lambda$ fixed as in Section~\ref{sec:DPD}, we define the quadratic form associated with the second variation of 
\[
I(v)-\frac{\lambda}{q}\int_{\R^N} |v|^q
\]
at the critical point \(U\) by
\begin{equation}\label{3-3}
\begin{aligned}
 \QQ[\varphi]=&\bigintsss_\Omega |\nabla U|^{p-2}
 \left(|\nabla\varphi|^2+(p-2)\, \frac{|\nabla U\cdot\nabla\varphi|^2}{|\nabla U|^2}\right)\dd+(r-1)\int_\Omega U^{r-2}\varphi^2\dd\\
&-\lambda(q-1)\int_\Omega U^{q-2}\varphi^2\dd.
\end{aligned}
\end{equation}
The associated  bilinear form is given by
\[
\QQ(\varphi,\psi)
=\frac14\bigl(\QQ[\varphi+\psi]-\QQ[\varphi-\psi]\bigr).
\]
\begin{lemma}\label{adle3-1}
For any $\varphi\in H$, we have 
\begin{equation}\label{3-4}
\begin{aligned}
 c\|\varphi\|_H^2\leq
 \bigintsss_\Omega |\nabla U|^{p-2}
 \left(|\nabla\varphi|^2+(p-2)\, \frac{|\nabla U\cdot\nabla\varphi|^2}{|\nabla U|^2}\right)
 +(r-1)U^{r-2}\varphi^2\dd
 \leq C\|\varphi\|_H^2.
\end{aligned}
\end{equation}
Moreover, both \(\QQ\) and the linear functional \(\varphi\mapsto\int_\Omega U^{q-1}\varphi\) are continuous on \(H\).
\end{lemma}
\begin{proof}
Since $\nabla U\neq 0$ on $\Omega\setminus\{0\}$,
the Cauchy--Schwarz inequality gives
\[
 0\leq\frac{|\nabla U\cdot\nabla\varphi|^2}{|\nabla U|^2}
 \leq|\nabla\varphi|^2
\]
almost everywhere. Considering separately $p\geq2$ and $1<p<2$, we obtain
\begin{equation}\label{ad3-hessian}
\begin{aligned}
 \min\{1,p-1\}|\nabla\varphi|^2
 &\leq |\nabla\varphi|^2
 +(p-2)\frac{|\nabla U\cdot\nabla\varphi|^2}{|\nabla U|^2}\\
 &\leq\max\{1,p-1\}|\nabla\varphi|^2.
\end{aligned}
\end{equation}
Multiplying \eqref{ad3-hessian} by \(W\), integrating over \(\Omega\), and adding \((r-1)\int_\Omega U^{r-2}\varphi^2\,\mathrm{d}x\), we deduce \eqref{3-4}. 

To prove the continuity of \(\QQ\), we write $\QQ(\varphi,\psi)$ as
\[
\begin{aligned}
 \QQ(\varphi,\psi)
 ={}&\bigintsss_\Omega W\Biggl[
 \nabla\varphi\cdot\nabla\psi
 +(p-2)\frac{(\nabla U\cdot\nabla\varphi)
                  (\nabla U\cdot\nabla\psi)}{|\nabla U|^2}
 \Biggr]\dd\\
 &+(r-1)\int_\Omega V\varphi\psi\dd
 -\lambda(q-1)\int_\Omega U^{q-2}\varphi\psi\dd,
\end{aligned}
\]
where the mixed gradient term can be estimated as follows
\[
 \left|\frac{(\nabla U\cdot\nabla\varphi)
                   (\nabla U\cdot\nabla\psi)}{|\nabla U|^2}\right|
 \leq|\nabla\varphi||\nabla\psi|.
\]
Moreover, $q>r$ implies
\[
 U^{q-2}=U^{q-r}V\leq CV,
\]
therefore 
\[
 |\QQ(\varphi,\psi)|\leq C\|\varphi\|_H\|\psi\|_H.
\]
In particular, if $\varphi_j\to\varphi$ in $H$, then
\[
 |\QQ[\varphi_j]-\QQ[\varphi]|
 =|\QQ(\varphi_j-\varphi,\varphi_j+\varphi)|
\leq C\|\varphi_j-\varphi\|_H
       (\|\varphi_j\|_H+\|\varphi\|_H)\to 0.
\]

Finally, writing $U^{q-1}\varphi=(U^{(r-2)/2}\varphi)U^{q-r/2}$
and applying  H\"older's inequality yields
\begin{equation}\label{3-5}
 \left|\int_\Omega U^{q-1}\varphi\dd\right|^2
 \leq\left(\int_\Omega V\varphi^2\dd\right)
      \left(\int_\Omega U^{2q-r}\dd\right).
\end{equation}
Since $2q-r>0$,  we obtain 
\[
 \left|\int_\Omega U^{q-1}\varphi\dd\right|
 \leq C\|\varphi\|_H,
\]
which proves continuity of the  functional  \(\varphi\mapsto\int_\Omega U^{q-1}\varphi\).
\end{proof}
To establish the spectral gap for \(\QQ\), we follow the strategy of \cite[Proposition~3.1]{FN}. In the present problem, however, the singular endpoints require a separate argument. We therefore provide the necessary auxiliary results in Appendix~\ref{app:sl} and apply them below to establish the desired spectral gap.
\begin{proposition}\label{prop3-12}
The quadratic form $\QQ$ has Morse index one on $H$, and  the kernel of the bilinear form associated with \(\QQ\) is
\[
 \{\varphi\in H:\QQ(\varphi,\psi)=0\text{ for every }\psi\in H\}
 =\operatorname{span}\{\partial_1U,\ldots,\partial_NU\}.
\]
\end{proposition}
\begin{proof}
This is an immediate consequence of Theorem~\ref{the:sl-low}.
\end{proof}
Define
\[
m(\varphi):=\int_\Omega U^{q-1}\varphi\,dx,
\qquad
T:=\ker m.
\]
Then \(T\) is a closed subspace of codimension one in \(H\).  Under the mass constraint, we now establish the corresponding  spectral gap result on \(T\).
\begin{lemma}\label{le3-15} Set 
\[
 S=U+\frac{r-p}{p}x\cdot\nabla U.
\]
Then $S\in H$, $m(S)=1+N(p-r)/(pq)>0$, and for every $\varphi\in H$,
\begin{equation}\label{3-15}
 \QQ(S,\varphi)=-\lambda(q-r)m(\varphi).
\end{equation}
In particular, $\QQ[S]=-\lambda(q-r)m(S)<0$.
\end{lemma}
\begin{proof}
The proof is given at the end of Appendix~\ref{app:sl}.
\end{proof}

\begin{lemma}\label{le3-16}
The quadratic form \(\QQ\) is nonnegative on \(T\). Moreover
\[
 \{\varphi\in T:\QQ[\varphi]=0\}
 =\operatorname{span}\{\partial_1U,\ldots,\partial_NU\}.
\]
\end{lemma}
\begin{proof}By Lemma~\ref{le3-15}, we obtain that  for each $\varphi\in T$
\begin{equation}\label{ad3-11}
  \QQ(S,\varphi)=0.
\end{equation}
 Thus if $\QQ[\varphi]<0$ for some $\varphi\in T$, then  for any $(a,b)\ne(0,0)$
\[
 \QQ[aS+b\varphi]=a^2\QQ[S]+b^2\QQ[\varphi]<0.
\]
Since \(S\) and \(\varphi\) are orthogonal, this contradicts Proposition~\ref{prop3-12}. Hence $\QQ\geq0$ on $T$.

If $\varphi\in T$ and $\QQ[\varphi]=0$, then for every $\psi\in T$ and
$\tau\in\R$,
\[
 0\leq\QQ[\varphi+\tau\psi]
 =2\tau\QQ(\varphi,\psi)+\tau^2\QQ[\psi],
\]
thus $\QQ(\varphi,\psi)=0$.   Combining this with \eqref{ad3-11}, we conclude that $\varphi$ belongs to
the kernel of the bilinear form associated with $\QQ$. Consequently, Proposition~\ref{prop3-12} and $m(\partial_iU)=0$ yield  the desired. 
\end{proof}
Let \(\chi\) be a nonzero nonnegative radial function in \(C_c^\infty(\Omega\setminus\{0\})\).  We define 
\[
\xi_i=\chi\partial_iU,
\]
then  $\xi_i\in C_c^\infty(\Omega\setminus\{0\})$. Moreover, for $i=1, \dots, N$,  it can be verified that 
\[
\varphi\mapsto\int_\Omega\xi_i\varphi
\]
is continuous on $H$ and on $X$, and
\begin{equation}\label{3-6}
 M_{ij}:=\int_\Omega\xi_i\partial_jU\dd
 =\frac{\delta_{ij}}N\int_\Omega\chi|\nabla U|^2\dd.
\end{equation}
Thus  $M$ is invertible.  Denote
\begin{equation}\label{3-7}
 T_0=\left\{\varphi\in H:
 \int_\Omega U^{q-1}\varphi\dd=0 \hbox{ and }
 \int_\Omega\xi_i\varphi\dd=0, i=1,\dots, N\right\}.
\end{equation}
Then the following spectral gap theorem holds on \(T_0\).
\begin{theorem}\label{the3-17}
For $U$ defined in Lemma \ref{le2-2},  there exists a constant $\kappa\in(0,1)$ such that  for any $\varphi\in T_0$
\begin{equation}\label{3-16}
\begin{gathered}
 \QQ[\varphi]\geq
 \kappa \bigintsss_\Omega\Biggl[|\nabla U|^{p-2}
 \left(|\nabla\varphi|^2+(p-2)\, \frac{|\nabla U\cdot\nabla\varphi|^2}{|\nabla U|^2}\right)
 +(r-1)U^{r-2}\varphi^2\Biggr]\dd.
\end{gathered}
\end{equation}
\end{theorem}
\begin{proof}
Suppose, for contradiction, that there exist $\varphi_j\in T_0$, such that 
\[
 \QQ[\varphi_j]+\lambda(q-1)\int_\Omega U^{q-2}\varphi_j^2\dd=1 \hbox{ and }
 \QQ[\varphi_j]\to0.
\]
Then \eqref{3-4} implies that, up to a subsequence,
\[
\varphi_j\rightharpoonup\varphi\quad\text{in }H
\]
for some $\varphi\in H$. Moreover
\[
\int_\Omega U^{q-1}|\varphi_j-\varphi|\dd\leq C\left(\int_\Omega U^q\dd\right)^{\frac{1}{2}}\left(\int_\Omega U^{q-2}|\varphi_j-\varphi|^2\dd\right)^{\frac{1}{2}}.
\]
 In above, we obtain from Lemma~\ref{le3-4} that
\[
 \varphi_j\to\varphi\text{ in }L^2(\Omega, U^{q-2}\dd),
\]
thus $\int_\Omega U^{q-1}\varphi=0$,  and 
\begin{equation}\label{addd3-1}
 \lambda(q-1)\int_\Omega U^{q-2}\varphi^2\dd
 =\lim_j(1-\QQ[\varphi_j])=1.
\end{equation}
Similarly, we can show that $\int_{\Omega}\xi_i\varphi\dd=0$. Consequently, $\varphi\in T_0$.

On the other hand, 
\[
\begin{aligned}
 \QQ[\varphi]+\lambda(q-1)\int_\Omega U^{q-2}\varphi^2\dd
 &\leq\liminf_j\left(\QQ[\varphi_j]
 +\lambda(q-1)\int_\Omega U^{q-2}\varphi_j^2\dd\right)=1.
\end{aligned}
\]
Since \eqref{addd3-1} and  $\varphi\in T_0\subset T$, we conclude
\[
\QQ[\varphi]=0.
\]
 For any $ \varphi\in T_0$ with $\QQ[\varphi]=0$, it yields from
Lemma~\ref{le3-16}   that , 
\[
 \varphi=\sum_i c_i\partial_iU,
\]
Denote $c=(c_i)_i$ and \(M=(M_{ij})_{i,j}\), where \(M_{ij}\) is defined in \eqref{3-6}, this shows that
\[
 Mc=0,
 \]
 thus $ \varphi=0$, a contradiction. 
\end{proof}

\section{Local stability}\label{sec:localstability}
%To prove this estimate, we consider a sequence \(0\ne h_j\to0\) in \(X\)
%satisfying these constraints and set \(t_j=\sqrt{\mathcal E(h_j)}\).
%By truncation, we obtain a subsequence such that \(h_j/t_j\) converges
%in \(L^1_{\mathrm{loc}}(\Omega)\) to a function \(\varphi\in H\).
%We bound the quadratic energy of \(\varphi\) and identify the limit of
%\(t_j^{-2}\int_{\mathbb R^N}B_q(U,h_j)\,dx\), including the contribution
%from the region where \(U\) is small or zero.
%The constraints imply that \(\varphi\in T_0\), so the spectral gap
%of Theorem~\ref{the3-17} gives the required estimate.
%Finally, for a function close to a translate of \(U\), we choose a
%translation so that the resulting perturbation satisfies the moment
%conditions. Lemma~\ref{le2-7} then gives the local stability estimate
%in terms of the \(X\)-distance to the translates of \(U\).

Throughout this section,  we extend $U$  by zero outside $\Omega=B_R$, and regard it as a function on $\R^N$. For any $h\in X$, we define
\begin{equation}\label{2-28}
\begin{aligned}
 \E(h)=&\int_{\R^N}\left(\frac{|\nabla U+\nabla h|^p-|\nabla U|^p}{p}
       -|\nabla U|^{p-2}\nabla U\cdot\nabla h\right)\dd\\
       &+\int_{\R^N}\left(\frac{|U+h|^r-U^r}{r}-U^{r-1}h\right)\dd\\
 =&\int_{\R^N} B_p(\nabla U,\nabla h)\dd+\int_{\R^N} B_r(U,h)\dd.
\end{aligned}
\end{equation}
Then it follows from  Lemma \ref{le2-6} that  $\E(h)$ is well defined for $h\in X$,  $\E(h)\geq 0$ and $\E(h)=0$ if and only if $h=0$. 

The main purpose of this section is to prove local stability.  To this end, by \eqref{2-15},  for any \(U+h\in\MM_q\), we have
\begin{equation}\label{2-29}
\begin{aligned}
 I(U+h)-I(U)
 &=\E(h)+\int_{\R^N}|\nabla U|^{p-2}\nabla U\cdot\nabla h\dd
       +\int_{\R^N} U^{r-1}h\dd\\
 &=\E(h)+\lambda\int_{\R^N} U^{q-1}h\dd\\
 &=\E(h)-\lambda \int_{\mathbb{R}^N}B_q(U,h)\dd.
\end{aligned}
\end{equation}
Our main step is to show that, if \(\|h\|_X\) is sufficiently small and
\(\int_{\mathbb R^N}\xi_i h\,dx=0\) for \(i=1,\ldots,N\), then
\begin{equation}\label{addd4-1}
 \lambda\int_{\mathbb R^N}B_q(U,h)\,dx
 \leq (1-\kappa/2)\mathcal E(h),
\end{equation}
where \(\kappa\) is the constant in Theorem~\ref{the3-17}.  If \eqref{addd4-1} holds, then the local stability follows from the following result.
\begin{lemma}\label{le2-7}
There exists $c>0$ such that
\begin{equation}\label{2-30}
 \E(h)\geq c\norm[X]{h}^{\alpha}\qquad\text{if }\norm[X]{h}\leq1.
\end{equation}
\end{lemma}
\begin{proof}
For $1<a<2$, H\"older's inequality gives
\begin{equation}\label{2-31}
 \|h\|_a^2\leq
 \left(\int_{\R^N}(|z|+|h|)^{a-2}|h|^2\dd\right)
 \left(\int_{\R^N}(|z|+|h|)^a\dd\right)^{(2-a)/a},
\end{equation}
 for any fixed   $z\in L^a$ and $\|h\|_a\leq1$. Hence,  we obtain from  Lemma~\ref{le2-6} that 
\[
 \int_{\R^N} B_a(z,h)\dd\geq
 \begin{cases}
 c\|h\|_a^2,&1<a<2,\\
 c\|h\|_a^a,&a\geq2.
 \end{cases}
\]
Since \(1<r<p\), we obtain
\[
\E(h)\geq C\bigl(\|\nabla h\|_p^2+\|h\|_r^2\bigr)
\geq C\|h\|_X^2
\]
when \(1<p<2\), whereas
\[
\E(h)\geq C\bigl(\|\nabla h\|_p^p+\|h\|_r^{\max\{2,r\}}\bigr)
\geq C\|h\|_X^p
\]
when \(p\geq2\) and \(\|h\|_X\leq1\).
\end{proof}
To prove \eqref{addd4-1}, we first estimate the integral of \(B_q(U,h_j)\)
over \(\{|h_j|>\eta\}\) for each fixed \(\eta>0\).
This estimate then shows that the integral of \(B_q(U,h_j)\) over the region
where \(U\) vanishes or is small is negligible compared with \(\mathcal E(h_j)\).

\begin{lemma}\label{le4-2}
Let $h_j\neq 0$ with $h_j\to0$ in $X$. For every fixed $\eta>0$, we have
\begin{enumerate}
\item[(1)] $\frac1{\E(h_j)}\int_{\{|h_j|>\eta\}}\left(\frac{|U+h_j|^q-U^q}{q}-U^{q-1}h_j\right)\dd\to 0,$
\item[(2)]  $\frac{\eta^2}{\E(h_j)}|\{|h_j|>\eta\}|\to0,$
\item[(3)]  $\int_{\{|h_j|>\eta\}}|h_j|\dd\leq C_\eta \E(h_j).$
\end{enumerate}
\end{lemma}
\begin{proof}
For every $\eta>0$ and $h\in X$, set $A_\eta=\{x\in\R^N:|h(x)|>\eta/2\}$. Observing that $1\leq\frac{U+|h|}{|h|}\leq1+\frac{2\|U\|_\infty}{\eta}$ on $A_\eta$,  we obtain from  \eqref{2-24} that
\[
 B_r(U,h)\geq c_\eta|h|^r\quad\text{on }A_\eta.
\]
Thus
\begin{equation}\label{4-3}
 |A_\eta|\leq(2/\eta)^r\int_{A_\eta}|h|^r\dd\leq C_\eta\E(h).
\end{equation}

Define $z=(|h|-\eta/2)_+\in X$. Then $|\nabla z|=\ind_{A_\eta}|\nabla h|$ almost everywhere in $\R^N$. For $p\geq2$, \eqref{2-25} gives
\[
\int_{\R^N}|\nabla z|^p\dd\leq C\E(h).
\]
For $1<p<2$, set
\[
 G=\{x\in\R^N:|\nabla U(x)|>0,\ |\nabla h(x)|\leq2|\nabla U(x)|\}.
\]
Then $G\subset\Omega$. By \eqref{2-24},
\[
 B_p(\nabla U,\nabla h)\geq
 \begin{cases}
 cW|\nabla h|^2,&x\in G,\\
 c|\nabla h|^p,&x\in\R^N\setminus G.
 \end{cases}
\]
Combining with H\"older's inequality and \eqref{4-3}, we obtain
\begin{equation}\label{4-4}
\begin{aligned}
 \int_{A_\eta\cap G}|\nabla h|^p\dd
 &\leq\left(\int_{G}W|\nabla h|^2\dd\right)^{p/2}
       \left(\int_{A_\eta}|\nabla U|^p\dd\right)^{1-p/2}\\
 &\leq C\E(h)^{p/2}
       (\|\nabla U\|_\infty^p|A_\eta|)^{1-p/2}
 \leq C_\eta\E(h).
\end{aligned}
\end{equation}
Consequently, in both cases
\[
I(z)=\frac1p\int_{\R^N}|\nabla z|^p\dd
      +\frac1r\int_{\R^N}|z|^r\dd\leq C_\eta\E(h).
\] 
Since $|h|\leq2z$ on $\{|h|>\eta\}$, Lemma~\ref{le2-1} gives
\[
 \int_{\{|h|>\eta\}}|h|^q\dd\leq2^q\|z\|_q^q
 \leq C I(z)^{q/\gamma}\leq C_\eta\E(h)^{q/\gamma}.
\]
We obtain
\begin{equation}\label{4-2}
 \int_{\{|h|>\eta\}}|h|^q\dd\leq C_\eta \E(h)^{q/\gamma}.
\end{equation}

We now consider $h_j\to 0$ on $X$ and prove assertions (1)-(3). Indeed, on $\{x\in\R^N:|h_j(x)|>\eta\}$, it follows from \eqref{2-24} that
\[
 0\leq\frac{|U+h_j|^q-U^q}{q}-U^{q-1}h_j\leq C_\eta|h_j|^q.
\]
In above,  by \eqref{4-2},
\[
 \frac1{\E(h_j)}\int_{\{|h_j|>\eta\}}|h_j|^q\dd
 \leq C_\eta\E(h_j)^{q/\gamma-1}.
 \]
Moreover,   it yields from $h_j\to0$ in $X$ and H\"older's inequality that $\E(h_j)\to0$.  Since $q/\gamma>1$, assertion (1) follows. Similarly, we have
\[
 \frac{\eta^2|\{|h_j|>\eta\}|}{\E(h_j)}
 \leq\frac{\eta^{2-q}}{\E(h_j)}\int_{\{|h_j|>\eta\}}|h_j|^q\dd\to0.
\] 
On the other hand,  from \eqref{4-3},
  \[
 \int_{\{|h_j|>\eta\}}|h_j|\dd
 \leq\eta^{1-r}\int_{\{|h_j|>\eta\}}|h_j|^r\dd\leq C_\eta\E(h_j),
 \]
we complete the proof.
\end{proof}

\begin{lemma}\label{le4-3}
Let $h_j\neq 0$ with $h_j\to0$ in $X$,  then
\begin{equation}\label{4-9}
 \lim_{\varepsilon\to0}\limsup_{j\to\infty}
 \frac1{\E(h_j)}\int_{\{x\in\R^N:U(x)\leq\varepsilon\}}\left(\frac{|U+h_j|^q-U^q}{q}-U^{q-1}h_j\right)\dd=0.
\end{equation}
\end{lemma}
\begin{proof}
By \eqref{2-24},
\begin{equation}\label{4-10}
 \frac{|U+h|^q-U^q}{q}-U^{q-1}h
 \leq C(U+|h|)^{q-r}B_r(U,h).
\end{equation}
Splitting the integral into the regions \(\{|h_j|\leq\eta\}\) and \(\{|h_j|>\eta\}\), from Lemma \ref{le4-2}, we have 
\[
\begin{aligned}
&\frac1{\E(h_j)}
\int_{\{U\leq\varepsilon\}}
\left(\frac{|U+h_j|^q-U^q}{q}-U^{q-1}h_j\right)\,\dd\\
\leq&
\frac{C(\varepsilon+\eta)^{q-r}}{\E(h_j)}
\int_{\R^N} B_r(U,h_j)\,\dd+o(1)\leq C(\varepsilon+\eta)^{q-r}+o(1).
\end{aligned}
\]
Then \eqref{4-9} follows by taking $\eta=\varepsilon\to0$.
\end{proof}

 Fix a sequence \(0\ne h_j\to0\) in \(X\), and set
\begin{equation}\label{4-11}
t_j=\sqrt{\mathcal E(h_j)}>0.
\end{equation}
Then \(t_j\to0\). For each fixed \(\eta>0\), we have already shown that
\[
\int_{\{|h_j|>\eta\}}B_q(U,h_j)\,dx=o(t_j^2).
\]
It remains to consider the region \(\{|h_j|\leq\eta\}\). Fix \(K\) compactly contained in  \(\Omega\) and choose \(0<\eta<\frac12\min_K U\). On \(K\cap\{|h_j|\leq\eta\}\), Taylor's formula gives
\[
B_q(U,h_j)
=\frac{q-1}{2}U^{q-2}h_j^2
+O_K(\eta h_j^2).
\]
Thus, it is necessary to understand the behavior of \(h_j/t_j\) on this region. To this end, we introduce the truncation 
\[
T_\eta(h_j)=\max\{-\eta,\min\{h_j,\eta\}\},
\]
which coincides with \(h_j\) on \(\{|h_j|\leq\eta\}\). Moreover, $T_\eta(h_j)^2$ is controlled by \(B_r(U,h_j)\) on \(K\). The next two lemmas show that, after passing to a subsequence, \(T_\eta(h_j)/t_j\) converges strongly in \(L^2_{\mathrm{loc}}(\Omega)\) to a limit independent of the choice of \(\eta\).
\begin{lemma}\label{le4-4}
For each fixed \(\eta>0\),  after passing to a subsequence, there exists \(\varphi_\eta\) such that
\[
\frac{T_\eta(h_j)}{t_j}\to \varphi_\eta \hbox{ in }L^2_{\mathrm{loc}}(\Omega)
\]
 Moreover, $\varphi_\eta\in W_{\mathrm{loc}}^{1,1}(\Omega)
\cap H_{\mathrm{loc}}^1(\Omega\setminus\{0\})$ if $p\geq 2$, and $\varphi_\eta\in H^1_{loc}(\Omega)$ if $1<p<2$.
\end{lemma}
\begin{proof}
For any $D$ compactly contained in $\Omega$ and  any $x\in D$,
\[
0<\min\limits_{x\in \overline D}U(x)\leq U(x)\leq\|U\|_\infty.
\]
Thus if $|h(x)|\leq \eta$,  \eqref{2-24} implies that 
\begin{equation}\label{ad4-1}
 B_r(U(x),h(x))\geq c|h(x)|^2,
\end{equation}
for some $c=c(D,\eta)>0$. On the other hand,  if $|h(x)|>\eta$,  set \(\sigma=\operatorname{sgn}(h(x))\). The function 
\[
g(t):=B_r(U(x),\sigma t)
\]
 is convex and $g(t)\geq 0=g(0)$ for $t\geq 0$. Hence, for any $0\leq s<t$, 
\[
g(s)\leq \left(1-\frac{s}{t}\right)g(0)+\frac{s}{t}g(t)\leq g(t),
\]
 that is,  $g(t)$ is nondecreasing on \([0,\infty)\). Therefore, 
\begin{equation}\label{ad4-2}
B_r(U(x),h(x))\ge B_r(U(x),\sigma\eta)
\ge c\eta^2.
\end{equation}
Combining \eqref{ad4-1} and \eqref{ad4-2}, we obtain
\[
 |T_\eta(h)(x)|^2\leq C(D,\eta)B_r(U(x),h(x)),
 \qquad\text{ a.e. }x\in D.
\]
Taking \(h=h_j\) and integrating over \(D\), we deduce from the definition of \(\mathcal E\)  that
\begin{equation}\label{4-12}
 \int_D\left|\frac{T_\eta(h_j)}{t_j}\right|^2\,dx
 \leq \frac{C}{t_j^2}\int_D B_r(U,h_j)\,dx
 \leq C.
\end{equation}
In the following,  we consider the cases \(p\geq 2\) and \(1<p<2\) separately.  For simplicity, for each fixed \(\eta>0\), we write
\[
\varphi_j:=\frac{T_\eta(h_j)}{t_j}
\]

\textbf{Case 1: $p\geq 2$.} By \eqref{2-24} and \eqref{4-12}
\[
 \int_D\bigl(|\varphi_j|^2+W|\nabla \varphi_j|^2\bigr)\dd =  \int_D|\varphi_j|^2\dd +t_j^{-2}\int_{D\cap \{|h_j|\leq \eta\}}W|\nabla h_j|^2\dd \leq C
\]
Thus, by \eqref{3-9}, the sequence $\{\varphi_j\}$ is bounded in $H^1(D)$ if $p=2$, while  $\varphi_j\in W^{1,\ell}(D)$ for some
\[
\max\left\{1,\frac{2N}{N+2}\right\}<\ell<\frac{2N}{N+\frac{p-2}{p-1}}<2,
\]
if $p>2$.  Consequently, since $W$ is bounded away from zero  on every compact subset  of $\Omega\setminus\{0\}$, there exists a function $\varphi\in W^{1,1}_{\loc}(\Omega)\cap H^1_{\loc}(\Omega\setminus\{0\})$ such that
\[
 \varphi_j\to\varphi\text{ in }L^2_{\loc}(\Omega).
\]

\textbf{Case 2: $1<p< 2$.} Let \(K\) be a compact subset of \(D\). Choose \(\chi\in C_c^\infty(D)\) such that \(0\leq\chi\leq1\) and \(\chi=1\) near \(K\). Setting
\[
w_j:=\frac{\chi T_\eta(h_j)}{t_j},
\qquad
G_j:=\{x\in D:|\nabla U(x)|>0,\ |\nabla h_j(x)|\leq 2|\nabla U(x)|\},
\]
then we have
\begin{equation}\label{ad4-3}
\nabla w_j=g_j+b_j,
\end{equation}
where
\[
\begin{gathered}
g_j=\frac{\chi\ind_{\{|h_j|<\eta\}\cap G_j}\nabla h_j
+T_\eta(h_j)\nabla\chi}{t_j},
\qquad
b_j=\frac{\chi\ind_{\{|h_j|<\eta\}\cap(D\setminus G_j)}\nabla h_j}{t_j}.
\end{gathered}
\]
Note that $|\nabla U|^{p-2}\geq c>0$ almost everywhere on  $\Omega$. It yields from \eqref{2-24} and \eqref{4-12} that
\begin{equation}\label{ad4-3-bound}
\begin{aligned}
\|g_j\|_{L^2(D)}\leq& Ct_j^{-1}\left(\int_{\{|h_j|<\eta\}\cap G_j}|\nabla h_j|^2\dd+\int_{D} |T_\eta(h_j)|^2\dd\right)^{\frac{1}{2}}\\
\leq&Ct_j^{-1}\left(\int_{\{|h_j|<\eta\}\cap G_j}|\nabla U|^{p-2}|\nabla h_j|^2\dd\right)^{\frac{1}{2}}+Ct_j^{-1}\left(\int_{D} |T_\eta(h_j)|^2\dd\right)^{\frac{1}{2}}\\
\leq&Ct_j^{-1}\left(\int_{\{|h_j|<\eta\}\cap G_j}(|\nabla U|+|\nabla h_j|)^{p-2}|\nabla h_j|^2\dd\right)^{\frac{1}{2}}+C
\leq C.
\end{aligned}
\end{equation}
Similarly, we obtain 
\begin{equation}\label{4-15}
\begin{aligned}
 \|b_j\|_{L^p(D)}\leq& Ct_j^{-1}\left(\int_{\{|h_j|<\eta\}\cap(D\setminus G_j)}|\nabla h_j|^p\dd\right)^{\frac{1}{p}}\\
 \leq&Ct_j^{-1}\left(\int_{\{|h_j|<\eta\}\cap(D\setminus G_j)}(|\nabla U|+|\nabla h_j|)^{p-2}|\nabla h_j|^2\dd\right)^{\frac{1}{p}}\\
 \leq&\frac{C\E(h_j)^{1/p}}{t_j}
 =Ct_j^{2/p-1}\to0.
 \end{aligned}
\end{equation}

We now denote $a_j\in H_0^1(D)$ and $d_j\in W_0^{1,p}(D)$ as  solutions of
\[
\begin{cases}
-\Delta a_j=-\operatorname{div}g_j & \text{in }D,\\
a_j=0 & \text{on }\partial D,
\end{cases}
\qquad
\begin{cases}
-\Delta d_j=-\operatorname{div}b_j & \text{in }D,\\
d_j=0 & \text{on }\partial D.
\end{cases}
\]
Since 
\[
\begin{cases}
-\Delta w_j=-\operatorname{div}g_j-\operatorname{div}b_j  & \text{in }D,\\
w_j=0 & \text{on }\partial D,
\end{cases}
\]
by uniqueness
\[
 w_j=a_j+d_j.
\]
Moreover,  we deduce from the standard  $W^{1,p}$ estimate that
\begin{equation}\label{4-16}
 \|a_j\|_{H^1(D)}\leq C\|g_j\|_{L^2(D)}\leq  C,\qquad
 \|d_j\|_{W^{1,p}(D)}\leq C\|b_j\|_{L^p(D)}\leq Ct_j^{2/p-1}.
\end{equation}

We further estimate  $d_j$ as follows. If \(p^*=Np/(N-p)\geq2\), then \(\|d_j\|_{L^2(D)}\to0\).
If \(p^*<2\), set \(A_j=2\eta/t_j\). By Sobolev's inequality, we deduce
\begin{equation}\label{4-17}
\begin{aligned}
\int_{D\cap\{|d_j|\leq A_j\}}|d_j|^2\,\mathrm dx
&\leq A_j^{2-p^*}\|d_j\|_{L^{p^*}(D)}^{p^*}\leq C_\eta t_j^{2p^*/p-2}\to0.
\end{aligned}
\end{equation}
On the other hand, since  $|w_j|\leq A_j/2$,  we obtain $|a_j|\geq|d_j|/2>A_j/2$ on $\{|d_j|>A_j\}$. Thus it follows  that
\begin{equation}\label{4-18}
 \int_{D\cap\{|d_j|>A_j\}}|d_j|^2\dd
 \leq C\int_{D\cap\{|a_j|>A_j/2\}}|a_j|^2\dd
 \leq C(A_j/2)^{2-2^*}\|a_j\|_{L^{2^*}(D)}^{2^*}\to0.
\end{equation}
Combining \eqref{4-16}-\eqref{4-18}, we obtain \(d_j\to0\) in \(L^2(D)\), while \(\{a_j\}\) is relatively compact in \(L^2(D)\). Thus, after passing to a subsequence,  there exists $\varphi$ such that
\[
w_j\to\varphi\quad\text{strongly in }L^2(D).
\]
Moreover, \eqref{ad4-3-bound} implies that \((g_j)\) is bounded in \(L^2(D)\). Hence, after passing to a subsequence, there exists \(g\in L^2(D)\) such that
\[
g_j\rightharpoonup g
\quad\text{ weakly in }L^2(D).
\]
 Then, combining with \eqref{ad4-3} and \eqref{4-15},  we have
\[
\nabla\varphi=g.
\]
That is $w_j\to \varphi$ in $L^2(D)$ and $\varphi\in H_0^1(D)$. 

Finally, since $w_j=\varphi_j$ on $K$, we get
\[
\varphi_j\to \varphi \hbox{ in }L^2(K).
\]
Applying this argument on a countable cover of $\Omega$ by sets compactly contained in $\Omega$, and using a diagonal argument, we obtain a subsequence such that
\[
\varphi_j=\frac{T_\eta(h_j)}{t_j}\to\varphi
\quad\text{in }L^2_{\mathrm{loc}}(\Omega),
\qquad
\varphi\in H^1_{\mathrm{loc}}(\Omega).
\]
We conclude  the desired.
\end{proof}
\begin{lemma}\label{le4-7}
After passing to a subsequence, there exists a function \(\varphi\in W^{1,1}_{loc}(\Omega)\), independent of \(\eta\), such that
\begin{equation}\label{4-19}
 \frac{h_j}{t_j}\to\varphi\quad\text{in }L^1_{\loc}(\Omega),
 \qquad
 \frac{T_\eta(h_j)}{t_j}\to\varphi\quad\text{in }L^2_{\loc}(\Omega)
\end{equation}
for every  $\eta>0$. Moreover, if $1<p<2$, then $\varphi\in H^1_{\loc}(\Omega)$. If $p\geq2$, then
$\varphi\in H^1_{\loc}(\Omega\setminus\{0\})$.
\end{lemma}
\begin{proof}
By Lemma \ref{le4-4}, there exists $\varphi$ such that 
$T_1(h_j)/t_j\to\varphi$ in $L^2_{\loc}(\Omega)$. Moreover, $\varphi\in H^1_{loc}(\Omega)$ if $1<p<2$, and $\varphi\in  W^{1,1}_{loc}(\Omega)\cap H^1_{\loc}(\Omega\setminus\{0\})$ if $p\geq 2$. 

For any $D$ compactly contained in $\Omega$,  since 
\[
0<\min\limits_{x\in \overline D}U(x)\leq U(x)\leq\|U\|_\infty,
\]
we obtain
\[
\begin{aligned}
 &\frac1{t_j}\int_D|h_j-T_1(h_j)|\dd
 \leq\frac C{t_j}\int_{\{|h_j|>1\}}|h_j|\dd\\
 \leq &\frac C{t_j}\int_{\{|h_j|>1\}}(|U|+|h_j|)^{r-2}|h_j|^2\dd
 \leq Ct_j\to0.
 \end{aligned}
\]
Thus
\[
\frac{h_j}{t_j}\to\varphi\quad\text{in }L^1_{\loc}(\Omega).
\]
In addition, for every fixed $\eta>0$, it yields from  Lemma \ref{le4-2} that
\[
 \int_D\left|\frac{T_\eta(h_j)-T_1(h_j)}{t_j}\right|^2\dd
 \leq\frac{4\max\{\eta,1\}^2}{\E(h_j)}
 |\{|h_j|>\min\{\eta,1\}\}|\to0.
\]
The desired result follows from Lemma \ref{le4-4}.
\end{proof}
\begin{lemma}\label{le4-11}
Let \(\varphi\) be the common limit defined in Lemma \ref{le4-7}.  If $\varphi\in H$ then 
\begin{equation}\label{4-27}
 \lim_{j\to\infty}\frac1{\E(h_j)}\int_{\R^N} \left(\frac{|U+h_j|^q-U^q}{q}-U^{q-1}h_j\right)\dd
 =\frac{q-1}{2}\int_\Omega U^{q-2}\varphi^2\dd.
\end{equation}
In particular, $\int_{\R^N} \left(\frac{|U+h_j|^q-U^q}{q}-U^{q-1}h_j\right)\dd=O(\E(h_j))$.
\end{lemma}
\begin{proof}
For each compact subset $K$ of $\Omega$, we first show that
\begin{equation}\label{4-24}
 \lim_{j\to\infty}\frac1{\E(h_j)}\int_K\left(\frac{|U+h_j|^q-U^q}{q}-U^{q-1}h_j\right)\dd
 =\frac{q-1}{2}\int_KU^{q-2}\varphi^2\dd.
\end{equation}
To this end, choosing $0<\eta<\frac12\min_KU$, for $|h|\leq\eta$, we have
\begin{equation}\label{4-25}
 \left|\frac{|U+h|^q-U^q}{q}-U^{q-1}h
 -\frac{q-1}{2}U^{q-2}h^2\right|
 \leq\omega_K(\eta)h^2,
\end{equation}
where $\omega_K(\eta)\to0$ as $\eta\to 0$.
By \eqref{2-24},  we obtain 
\begin{equation}\label{4-26}
 \frac1{\E(h_j)}\int_{K\cap\{|h_j|\leq\eta\}}h_j^2\dd\leq  \frac{C}{\E(h_j)}\int_{K\cap\{|h_j|\leq\eta\}}|U|^{r-2}h_j^2\dd \leq C_K
\end{equation}
for some $C_K$ independent of $\eta$. Moreover,  the assertion (2) in Lemma \ref{le4-2} and \eqref{4-19} imply
\[
\begin{aligned}
 \frac1{t_j^2}\int_{K\cap\{|h_j|\leq\eta\}}U^{q-2}h_j^2\dd=&\int_KU^{q-2}\left|\frac{T_\eta(h_j)}{t_j}\right|^2\dd-\int_{K\cap\{|h_j|>\eta\}}U^{q-2}\left|\frac{\eta}{t_j}\right|^2\dd\\
 =&\int_KU^{q-2}\left|\frac{T_\eta(h_j)}{t_j}\right|^2\dd+o(1)\to \int_KU^{q-2}\varphi^2\dd.
 \end{aligned}
\]
Therefore,  the assertion (1) in Lemma \ref{le4-2} yields
\[
\begin{aligned}
 \limsup_j\left|
 \frac1{\E(h_j)}\int_K\left(\frac{|U+h_j|^q-U^q}{q}-U^{q-1}h_j\right)\dd
 -\frac{q-1}{2}\int_KU^{q-2}\varphi^2\dd\right|
 \leq C_K\omega_K(\eta).
\end{aligned}
\]
Letting $\eta\to 0$, we obtain \eqref{4-24}.

Now for $0<\varepsilon<\|U\|_\infty$, set $K_\varepsilon=\{x\in\R^N:U(x)\geq\varepsilon\}$.
Using \eqref{4-24} on $K_\varepsilon$,  we obtain
\[
\begin{aligned}
&\limsup_{j\to\infty}\left|
 \frac1{\E(h_j)}\int_{\R^N}
 \left(\frac{|U+h_j|^q-U^q}{q}-U^{q-1}h_j\right)\dd
 -\frac{q-1}{2}\int_\Omega U^{q-2}\varphi^2\dd\right|\\
&\quad\leq
 \limsup_{j\to\infty}\frac1{\E(h_j)}
 \int_{\R^N\setminus K_\varepsilon}
 \left(\frac{|U+h_j|^q-U^q}{q}-U^{q-1}h_j\right)\dd
 +\frac{q-1}{2}\int_{\Omega\setminus K_\varepsilon}U^{q-2}\varphi^2\dd.
\end{aligned}
\]
By Lemma~\ref{le4-3}, the first term tends to zero as $\varepsilon\to 0$.
For the second term,  it follows from $\varphi\in H$ that
\[
 \int_{\{0<U<\varepsilon\}}U^{q-2}\varphi^2\dd
 \leq\varepsilon^{q-r}\int_\Omega U^{r-2}\varphi^2\dd\to0.
\]
Letting $\varepsilon\to0$ , we obtain \eqref{4-27}.
\end{proof}

Suppose now that \eqref{addd4-1} fails. Then there exist
\(0\ne h_j\to0\) in \(X\), with \(U+h_j\in\MM_q\) and
\(\int_{\mathbb R^N}\xi_i h_j\,dx=0\) for every \(i\), such that
\[
 1-\frac{\kappa}{2}
 <\frac{\lambda}{t_j^2}\int_{\mathbb R^N}B_q(U,h_j)\,dx.
\]
To apply the preceding lemma, we first show that \(\varphi\in H\).
In fact, we prove that
\begin{equation}\label{addd4-2}
\begin{aligned}
 &\frac12\int_\Omega
 \left[
 |\nabla U|^{p-2}
 \left(
 |\nabla\varphi|^2
 +(p-2)\frac{(\nabla U\cdot\nabla\varphi)^2}{|\nabla U|^2}
 \right)
 +(r-1)U^{r-2}\varphi^2
 \right]\,dx\\
 \leq&\liminf_{j\to\infty}\frac{\mathcal E(h_j)}{t_j^2}=1,
 \end{aligned}
\end{equation}
and  \(\varphi\in T_0\). Then the preceding lemma and the
spectral gap in Theorem~\ref{the3-17} will therefore give
\[
 1-\frac{\kappa}{2}
 \leq \frac{\lambda(q-1)}{2}\int_\Omega U^{q-2}\varphi^2\,dx
 \leq 1-\kappa,
\]
a contradiction.

Let us prove  \eqref{addd4-2}.  To this end, we need to establish the conjugacy identities which can be deduced  from standard properties of convex conjugates; see \cite[Section~3.3 and Exercises~3.39--3.40]{BV04}. For the reader's convenience, we include a proof.

\begin{lemma} \label{le4-8}
Let \(a>1\), \(a'=a/(a-1)\), and \(f_a(z)=|z|^a/a\) for \(z\in\mathbb R^m\). For \(v\in\mathbb R^m\setminus\{0\}\) and \(t>0\), define
\[
F_{a,t}(z)=\frac{B_a(v,tz)}{t^2}
=\frac{f_a(v+tz)-f_a(v)-tDf_a(v)\cdot z}{t^2}.
\]
Then the convex conjugate
\[
F_{a,t}^*(J):=\sup_{z\in\mathbb R^m}\{J\cdot z-F_{a,t}(z)\}, \qquad J\in \mathbb{R}^m
\]
satisfies
\begin{equation}\label{4-20}
F_{a,t}^*(J)
=\frac{f_a^*(Df_a(v)+tJ)-f_a^*(Df_a(v))-t\,v\cdot J}{t^2},
\end{equation}
where $f_a^*(\zeta)=\frac{|\zeta|^{a'}}{a'}$. Moreover, for every compact set \(K\subset\mathbb R^m\setminus\{0\}\) and every \(M>0\),
\begin{equation}\label{4-21}
\lim_{t\to0}
\sup_{\substack{v\in K\\|J|\le M}}
\left|
F_{a,t}^*(J)-\frac12J\cdot\bigl(D^2f_a(v)\bigr)^{-1}J
\right|=0,
\end{equation}
where $|J|=\left(\sum_{i=1}^mJ_i^2\right)^{1/2}$.
\end{lemma}

\begin{proof}By definition,  for any $\zeta\in \mathbb{R}^m$, the convex conjugate of \(f_a\) is
\[
f_a^*(\zeta)
=\sup_{y\in\mathbb R^m}
\left\{\zeta\cdot y-\frac{|y|^a}{a}\right\}
=\frac{|\zeta|^{a'}}{a'}.
\]
For simplicity, for each fixed \(a\), we write \(F_{a,t}\) and \(F_{a,t}^*\)  as \(F_t\) and \(F_t^*\), respectively. Making the change of variables \(y=v+tz\) in the definition of \(F_t^*\), we obtain
\[
\begin{aligned}
t^2F_t^*(J)
&=\sup_{y\in\mathbb R^m}
\left\{
(Df_a(v)+tJ)\cdot(y-v)-f_a(y)+f_a(v)
\right\}\\
&=f_a^*(Df_a(v)+tJ)
-Df_a(v)\cdot v-t\,v\cdot J+f_a(v).
\end{aligned}
\]
Since
\[
f_a(v)+f_a^*(Df_a(v))=Df_a(v)\cdot v,
\]
this proves \eqref{4-20}.

For \(v\ne0\), direct differentiation gives
\begin{equation}\label{ad4-6}
Df_a^*(Df_a(v))=v.
\end{equation}
Differentiating this identity with respect to \(v\) , we obtain
\[
D^2f_a^*(Df_a(v))D^2f_a(v)=\operatorname{Id}.
\]
Hence \(D^2f_a(v)\) is invertible and
\[
D^2f_a^*(Df_a(v))=\bigl(D^2f_a(v)\bigr)^{-1}.
\]

For any compact subset \(K\subset\mathbb R^m\setminus\{0\}\)  and \(M>0\). The set \(Df_a(K)\) is compact and has positive distance from the origin. Hence, for all sufficiently small \(t>0\), the points
\[
\{Df_a(v)+stJ: v\in K,  |J|\le M\hbox{ and } s\in[0,1]\},
\]
lie in a fixed compact subset of \(\mathbb R^m\setminus\{0\}\).  Therefore, using \eqref{4-20}, \eqref{ad4-6},  and Taylor's formula with integral remainder, we obtain
\[
F_t^*(J)
=\int_0^1(1-s)\,
J\cdot D^2f_a^*(Df_a(v)+stJ)J\,ds.
\]
It follows that
\[
\begin{aligned}
\left|
F_t^*(J)-\frac12J\cdot\bigl(D^2f_a(v)\bigr)^{-1}J
\right|\le
\frac{M^2}{2}
\sup_{s\in[0,1]}
\left\|
D^2f_a^*(Df_a(v)+stJ)-D^2f_a^*(Df_a(v))
\right\|.
\end{aligned}
\]
The Hessian \(D^2f_a^*\) is uniformly continuous on the compact set above, so the right-hand side tends to zero uniformly for \(v\in K\) and \(|J|\le M\). This proves \eqref{4-21}.
\end{proof}

\begin{lemma}\label{le4-9}
Let \(\varphi\) be the common limit defined in Lemma \ref{le4-7}. Then  $\varphi$ belongs to $H$ and satisfies
\begin{equation}\label{4-22}
\bigintsss_\Omega\Biggl[|\nabla U|^{p-2}
 \left(|\nabla\varphi|^2+(p-2)\, \frac{|\nabla U\cdot\nabla\varphi|^2}{|\nabla U|^2}\right)
 +(r-1)U^{r-2}\varphi^2\Biggr]\dd\leq2.
\end{equation}
\end{lemma}
\begin{proof}
Fix an annulus $D$ with $D$ compactly contained in $\Omega\setminus\{0\}$,
$J\in C_c^\infty(D;\mathbb R^N)$, and
$\psi\in C_c^\infty(D)$. It yielfs from Fenchel's inequality that
\begin{equation}\label{ad4-7}
\begin{aligned}
F_{p,t_j}\left(\frac{\nabla h_j}{t_j}\right)
+F_{p,t_j}^*(J)
&\geq J\cdot\frac{\nabla h_j}{t_j},\\
F_{r,t_j}\left(\frac{h_j}{t_j}\right)
+F_{r,t_j}^*(\psi)
&\geq \psi\frac{h_j}{t_j},
\end{aligned}
\end{equation}
where
\[
F_{p,t_j}\left(\frac{\nabla h_j}{t_j}\right)
=\frac{B_p(\nabla U,\nabla h_j)}{t_j^2},
\qquad
F_{r,t_j}\left(\frac{h_j}{t_j}\right)
=\frac{B_r(U,h_j)}{t_j^2}.
\]
Since $t_j^2=\mathcal E(h_j)$, integrating \eqref{ad4-7} over $D$ gives
\[
\begin{aligned}
1\geq{}&
t_j^{-2}\int_D
\left(B_p(\nabla U,\nabla h_j)+B_r(U,h_j)\right)\dd\\
\geq{}&
\int_D\left(
J\cdot\frac{\nabla h_j}{t_j}
+\psi\frac{h_j}{t_j}\right)\dd
-\int_D\bigl(F_{p,t_j}^*(J)+F_{r,t_j}^*(\psi)\bigr)\dd.
\end{aligned}
\]
In above
\[
\int_D J\cdot\frac{\nabla h_j}{t_j}\dd
=-\int_D(\operatorname{div}J)\frac{h_j}{t_j}\dd.
\]
Using Lemmas~\ref{le4-7},  \ref{le4-8} and passing to
the limit as $j\to\infty$, we obtain
\begin{equation}\label{4-23}
\int_D(J\cdot\nabla\varphi+\psi\varphi)\dd
-\frac12\int_D\left(
J\cdot(D^2f_p(\nabla U))^{-1}J
+((r-1)U^{r-2})^{-1}\psi^2\right)\dd
\leq1.
\end{equation}

Since $D^2f_p(\nabla U)$ is symmetric, by direct calculations, we have
\[
\begin{aligned}
&J\cdot\nabla\varphi
-\frac12J\cdot(D^2f_p(\nabla U))^{-1}J\\
=&\frac12\nabla\varphi\cdot
D^2f_p(\nabla U)\nabla\varphi-\frac12
(J-D^2f_p(\nabla U)\nabla\varphi)\cdot
(D^2f_p(\nabla U))^{-1}
(J-D^2f_p(\nabla U)\nabla\varphi),
\end{aligned}
\]
and
\[
\begin{aligned}
\psi\varphi-\frac12((r-1)U^{r-2})^{-1}\psi^2
=&\frac12(r-1)U^{r-2}\varphi^2-\frac12((r-1)U^{r-2})^{-1}
(\psi-(r-1)U^{r-2}\varphi)^2.
\end{aligned}
\]
Consequently,
\begin{equation}\label{ad4-11}
\begin{aligned}
&\int_D(J\cdot\nabla\varphi+\psi\varphi)\dd
-\frac12\int_D\left(
J\cdot(D^2f_p(\nabla U))^{-1}J
+((r-1)U^{r-2})^{-1}\psi^2\right)\dd\\
={}&\int_D\left(
\frac12\nabla\varphi\cdot D^2f_p(\nabla U)\nabla\varphi
+\frac12(r-1)U^{r-2}\varphi^2\right)\dd\\
&-\frac12\int_D
(J-D^2f_p(\nabla U)\nabla\varphi)\cdot
(D^2f_p(\nabla U))^{-1}
(J-D^2f_p(\nabla U)\nabla\varphi)\dd\\
&-\frac12\int_D((r-1)U^{r-2})^{-1}
(\psi-(r-1)U^{r-2}\varphi)^2\dd.
\end{aligned}
\end{equation}

By Lemma~\ref{le4-7}, $\varphi\in H^1(D)$.
Since $D^2f_p(\nabla U)$ and $(r-1)U^{r-2}$ are bounded on $D$,
we may choose
\[
J_n\in C_c^\infty(D;\mathbb R^N),
\qquad
\psi_n\in C_c^\infty(D)
\]
such that
\[
J_n\to D^2f_p(\nabla U)\nabla\varphi
\quad\text{in }L^2(D;\mathbb R^N),
\qquad
\psi_n\to (r-1)U^{r-2}\varphi
\quad\text{in }L^2(D).
\]
To pass to the limit in \eqref{ad4-11}, recall that
\[
D^2f_p(\nabla U)
=|\nabla U|^{p-2}\operatorname{Id}
+(p-2)|\nabla U|^{p-4}\nabla U\otimes\nabla U.
\]
Hence the eigenvalues of $D^2f_p(\nabla U)$ are $|\nabla U|^{p-2}$ in directions
orthogonal to $\nabla U$ and
$(pa-1)|\nabla U|^{p-2}$ in the direction of $\nabla U$.
Moreover, $U$ and $|\nabla U|$ are bounded away from zero
on $\overline D$, thus both $(D^2f_p(\nabla U))^{-1}$ and
$((r-1)U^{r-2})^{-1}$ are bounded on $D$. Therefore,
\[
\begin{aligned}
&\frac12\int_D
(J_n-D^2f_p(\nabla U)\nabla\varphi)\cdot
(D^2f_p(\nabla U))^{-1}
(J_n-D^2f_p(\nabla U)\nabla\varphi)\dd\\
&+\frac12\int_D((r-1)U^{r-2})^{-1}
(\psi_n-(r-1)U^{r-2}\varphi)^2\dd
\to0.
\end{aligned}
\]
Substituting $(J_n,\psi_n)$ into \eqref{4-23} and
letting $n\to\infty$, we conclude that
\[
\frac12\bigintsss_D\Biggl[
|\nabla U|^{p-2}
\left(
|\nabla\varphi|^2
+(p-2)\frac{|\nabla U\cdot\nabla\varphi|^2}{|\nabla U|^2}
\right)
+(r-1)U^{r-2}\varphi^2
\Biggr]\dd\leq1.
\]
Letting $D$ increase to $\Omega\setminus\{0\}$, the monotone convergence
theorem yields \eqref{4-22}.  Moreover,  
\eqref{ad3-hessian} implies that 
\[
\int_\Omega |\nabla U|^{p-2}|\nabla \varphi|^2+\int_\Omega U^{r-2}\varphi^2<\infty.
\]
 Together with
$\varphi\in W^{1,1}_{\mathrm{loc}}(\Omega)$ from
Lemma~\ref{le4-7}, we obtain  $\varphi\in H$.
\end{proof}
We now show that, under suitable assumptions on \(h_j\), the limit
\(\varphi\) belongs to \(T_0\) and hence satisfies the spectral gap
estimate in Theorem~\ref{the3-17}.
\begin{lemma}\label{le4-13}
Suppose that $U$,  $U+h_j\in\MM_q$, and
$\int_{\R^N}\xi_i h_j\dd=0$ for every $i$. Then the common limit $\varphi$ belongs to $T_0$.
\end{lemma}
\begin{proof}
Recall that in \eqref{3-7}, $T_0$ is defined by 
\[
 T_0=\left\{\phi\in H:
 \int_\Omega U^{q-1}\phi\dd=0 \hbox{ and }
 \int_\Omega\xi_i\phi\dd=0, i=1,\dots, N\right\}.
\]
Since $\xi_i\in C_c^\infty(\Omega)$,  we obtain from Lemma \ref{le4-7} that
\[
 \int_\Omega\xi_i\varphi\dd=\lim_{j\to\infty}\frac1{t_j}\int_{\R^N}\xi_i h_j\dd=0,
 \] 
 for $1\leq i\leq N$.
 
On the other hand,  $U$ and $U+h_j\in \MM_q$, thus
\[
 0=\frac1q\int_{\R^N}\bigl(|U+h_j|^q-U^q\bigr)\dd
  =\int_{\R^N}U^{q-1}h_j\dd
   +\int_{\R^N}\left(\frac{|U+h_j|^q-U^q}{q}-U^{q-1}h_j\right)\dd.
\]
From this,  it follows from  Lemma~\ref{le4-11} that
\[
\lim_{j\to\infty}\int_{\R^N} U^{q-1}\frac{h_j}{t_j}\dd
 =\lim_{j\to\infty}\left[-\frac1{t_j}\int_{\R^N}
 \left(\frac{|U+h_j|^q-U^q}{q}-U^{q-1}h_j\right)\dd\right]
 =\lim_jO(t_j)=0.
\]
Since $U^{q-1}=0$ on $\R^N\setminus\Omega$, it remains to prove
\[
 \int_\Omega U^{q-1}\varphi\dd
 =\lim_{j\to\infty}\int_{\R^N} U^{q-1}\frac{h_j}{t_j}\dd.
\]
To this end, for each fixed \(\eta>0\), we estimate the integrals over the following three regions separately:
\[
 \{h_j>\eta\},\qquad \{0<U<\varepsilon, h_j\leq\eta\},\qquad \{U\geq\varepsilon, h_j\leq\eta\}. 
 \]
 
 Indeed,  on $\{h_j>\eta\}$, it yields from the assertion (3) in Lemma \ref{le4-2} that
\[
 \frac1{t_j}\int_{\{|h_j|>\eta\}}U^{q-1}|h_j|\dd\leq C_\eta t_j\to0.
\]
On $D_{\varepsilon,j}=\{0<U\leq\varepsilon,\ |h_j|\leq\eta\}$, applying \eqref{2-24}  and H\"older's inequality, we obtain 
\begin{equation}\label{4-29}
\begin{aligned}
 \left|\int_{D_{\varepsilon,j}}U^{q-1}\frac{h_j}{t_j}\dd\right|^2
 &\leq\frac{\int_{D_{\varepsilon,j}}(U+|h_j|)^{r-2}h_j^2\dd}{\E(h_j)}
 \int_{D_{\varepsilon,j}}U^{2q-2}(U+|h_j|)^{2-r}\dd\\
 &\leq C_\eta\begin{cases}
 \displaystyle\int_{\{0<U\leq\varepsilon\}}U^{2q-2}\dd,&\hbox{ if }r<2,\\
\displaystyle\int_{\{0<U\leq\varepsilon\}}U^{2q-r}\dd,&\hbox{ if }r\geq2.
 \end{cases}
\end{aligned}
\end{equation}
Thus, in both cases,   we have as $\varepsilon\to 0$
\[
\left|\int_{D_{\varepsilon,j}}U^{q-1}\frac{h_j}{t_j}\dd\right|^2\to 0 \hbox{ uniformly in } j.
\]
Similarly,
\[
 \left|\int_{\{0<U\leq\varepsilon\}}U^{q-1}\varphi\dd\right|^2
 \leq\|\varphi\|_H^2\int_{\{0<U\leq\varepsilon\}}U^{2q-r}\dd\to0.
\]
On $\{U\geq\varepsilon\}$, using \eqref{4-19} and letting $j\to \infty$, we have
\[
\lim_{j\to\infty}\int_{U\geq \varepsilon} U^{q-1}\frac{h_j}{t_j}\dd
 =\int_{U\geq \varepsilon} U^{q-1}\varphi\dd.
\]
We then let \(\varepsilon\to 0\) and use the preceding estimates on \(\{0<U<\varepsilon\}\) to  obtain 
\begin{equation}\label{4-28}
 \lim_{j\to\infty}\int_\Omega U^{q-1}\frac{h_j}{t_j}\dd
 =\int_\Omega U^{q-1}\varphi\dd.
\end{equation}
The proof is completed.
\end{proof}

We are now ready to prove \eqref{addd4-1}.
\begin{proposition}\label{prop4-15}
Let $\kappa$ be the constant in Theorem~\ref{the3-17}. There exists $\rho_0>0$ such that
every $h\in X$ with
\[
 \norm[X]h<\rho_0,\qquad U+h\in\MM_q,\qquad\int_{\R^N}\xi_i h\dd=0, \quad 1\leq i\leq N,
\]
satisfies
\begin{equation}\label{4-33}
 \lambda\int_{\R^N} \left(\frac{|U+h|^q-U^q}{q}-U^{q-1}h\right)\dd\leq(1-\kappa/2)\E(h).
\end{equation}
Consequently, there exists $c>0$ such that
\begin{equation}\label{4-34}
 I(U+h)-I(U)\geq\frac\kappa2\E(h)\geq c\norm[X]h^\alpha.
\end{equation}
\end{proposition}
\begin{proof}
If \eqref{4-33} fails, there are nonzero perturbations
$h_j$ satisfying the stated constraints, with $\norm[X]{h_j}<1/j$, and
\[
 \frac\lambda{\E(h_j)}\int_{\R^N} \left(\frac{|U+h_j|^q-U^q}{q}-U^{q-1}h_j\right)\dd>1-\kappa/2.
\]
For the sequence $\left\{\frac{h_j}{t_j}\right\}_j$, we deduce by  Lemmas \ref{le4-9}, \ref{le4-13} that there is a subsequence with limit $\varphi\in T_0$
and
$$\displaystyle\int_\Omega\Biggl[|\nabla U|^{p-2}
 \left(|\nabla\varphi|^2+(p-2)\, \frac{|\nabla U\cdot\nabla\varphi|^2}{|\nabla U|^2}\right)
 +(r-1)U^{r-2}\varphi^2\Biggr]\dd\leq2.$$
The spectral gap inequality of Theorem~\ref{the3-17} is equivalent to
\[
 \lambda(q-1)\int_\Omega U^{q-2}\varphi^2\dd\leq(1-\kappa)\bigintsss_\Omega\Biggl[|\nabla U|^{p-2}
 \left(|\nabla\varphi|^2+(p-2)\, \frac{|\nabla U\cdot\nabla\varphi|^2}{|\nabla U|^2}\right)
 +(r-1)U^{r-2}\varphi^2\Biggr]\dd.
\]
Therefore, by Lemma \ref{le4-11}
\begin{align*}
 1-\kappa/2
 \leq&\lim_j\frac{\lambda}{\E(h_j)}\int_{\R^N} \left(\frac{|U+h_j|^q-U^q}{q}-U^{q-1}h_j\right)\dd=\frac{\lambda(q-1)}2\int_\Omega U^{q-2}\varphi^2\dd\\
 \leq&\frac{1-\kappa}{2}\bigintsss_\Omega\Biggl[|\nabla U|^{p-2}
 \left(|\nabla\varphi|^2+(p-2)\, \frac{|\nabla U\cdot\nabla\varphi|^2}{|\nabla U|^2}\right)
 +(r-1)U^{r-2}\varphi^2\Biggr]\dd\\
 \leq&1-\kappa,
\end{align*}
a contradiction. Then \eqref{2-29} and Lemma~\ref{le2-7} imply
\eqref{4-34}.
\end{proof}
Next, we show that there exists a sequence \(\{h_j\}_j\) satisfying the assumptions of Proposition \ref{prop4-15}, and use it to establish local stability.
\begin{lemma}\label{le4-16}
There exist an open neighbourhood $\mathcal U$ of $U$ in $X$ and a $C^1$ map
$y:\mathcal U\to\R^N$ with $y(U)=0$. If
$h_u=u(\cdot+y(u))-U$, then
\begin{equation}\label{4-35}
 \int_{\R^N}\xi_i h_u\dd=0, 1\leq i\leq N,
\end{equation}
and $\norm[X]{h_u}\longrightarrow0$ as $u\to U\text{ in }X$.
\end{lemma}
\begin{proof}
Define $F:\R^N\times X\to\R^N$ by
\[
 F_i(y,u)=\int_{\R^N}\xi_i(x)(u(x+y)-U(x))\dd
 =\int_{\R^N}\xi_i(z-y)u(z)\,\mathrm dz-\int_{\R^N}\xi_iU\dd.
\]
Since $\xi_i\in C_c^\infty(\mathbb R^N)$, the maps
\begin{equation}\label{4-36}
\begin{aligned}
y\mapsto \xi_i(\cdot-y),\qquad
y\mapsto \nabla\xi_i(\cdot-y)
\end{aligned}
\end{equation}
are continuous from $\mathbb R^N$ into $L^{r'}(\mathbb R^N)$.
Moreover, for each $(u,y)\in X\times\mathbb R^N$, the derivatives of
$F$ are given by
\[
D_uF_i(u,y)[\varphi]
=
\int_{\mathbb R^N}\xi_i(x-y)\varphi(x)\,dx,
\]
and
\[
D_yF_i(u,y)[\eta]
=
-\int_{\mathbb R^N}
\nabla\xi_i(x-y)\cdot\eta\,u(x)\,dx,
\qquad \eta\in\mathbb R^N .
\]
By Hölder's inequality and \eqref{4-36}, both $D_uF$ and $D_yF$
depend continuously on $(u,y)$. Therefore,
$F\in C^1(X\times\mathbb R^N,\mathbb R^N)$.

Moreover, $F(0,U)=0$ and
\[
 \partial_{y_j}F_i(0,U)=-\int_{\R^N}(\partial_j\xi_i)U\dd
 =\int_{\R^N}\xi_i\partial_jU\dd=M_{ij}.
\]
By the explicit formula  given in \eqref{3-6},  the matrix $M=(M_{ij})$ is invertible. Hence, the implicit
function theorem yields a $C^1$ map $y(u)$, defined for $u$ in a
neighborhood of $U$, such that
\[
F(y(u),u)=0.
\]
Furthermore, since $y(u)\to0$ as $u\to U$, we have
\[
\|U(\cdot+y(u))-U\|_X\to0,
\]
This completes the proof.
\end{proof}

\begin{theorem}\label{the4-17}
There exist constants
$d_0,c_0>0$ such that, for every $u\in X$ satisfying \eqref{2-17}
and
\[
d_X(u,\MM)<d_0,
\qquad
\MM:=\{U(\cdot-z):z\in\mathbb R^N\},
\]
we have
\begin{equation}\label{4-37}
\delta[u]\geq c_0 d_X(u,\MM)^\alpha,
\qquad
\alpha=\max\{2,p\}.
\end{equation}
\end{theorem}
\begin{proof}
Let $\rho_0>0$ be the constant given by Proposition~\ref{prop4-15}.
By Lemma~\ref{le4-16}, there exists $\varepsilon_0>0$ sufficiently small
such that
\[
B_X(U,\varepsilon_0)\subset \mathcal U,
\]
and, for every $w\in B_X(U,\varepsilon_0)$, the translation parameter
$y(w)\in\mathbb R^N$ provided by Lemma~\ref{le4-16} satisfies
\[
\|w(\cdot+y(w))-U\|_X<\rho_0 .
\]

Fix a constant $d_0$ with $0<d_0<\varepsilon_0$, and let $u$ satisfy the
assumptions of the theorem. Since
\[
d_X(u,\MM)<d_0,
\]
there exists some $z\in\mathbb R^N$ such that
\[
\|u-U(\cdot-z)\|_X<\varepsilon_0 .
\]
We introduce the translated function
\[
v(x):=u(x+z),\qquad x\in\mathbb R^N .
\]
By the translation invariance, we have
\[
\|v-U\|_X=\|u-U(\cdot-z)\|_X<\varepsilon_0,
\]
and
\[
\int_{\mathbb R^N}|v|^q\,dx
=
\int_{\mathbb R^N}|u|^q\,dx
=1.
\]
Therefore,
\[
v\in \mathcal U\cap\MM_q .
\]

We can thus apply Lemma~\ref{le4-16} to $v$. Define
\[
h_v(x):=v(x+y(v))-U(x).
\]
By the choice of $\varepsilon_0$,
we obtain
\[
\|h_v\|_X<\rho_0,
\]
and the following orthogonality conditions
\[
\int_{\mathbb R^N}\xi_i h_v\,dx=0,
\qquad 1\leq i\leq N.
\]
Moreover, 
\[
\int_{\mathbb R^N}|U+h_v|^q\,dx
=
\int_{\mathbb R^N}|v|^q\,dx
=1 .
\]
Hence all the assumptions of Proposition~\ref{prop4-15} are fulfilled.

Applying Proposition~\ref{prop4-15} to $h_v$, we obtain
\[
I(U+h_v)-I(U)
\geq c\|h_v\|_X^\alpha .
\]

On the other hand,
\[
\|h_v\|_X
=
\|u-U(\cdot-z-y(v))\|_X
\geq d_X(u,\MM).
\]
Consequently,
\[
I(u)-I(U)
=
I(U+h_v)-I(U)
\geq c\|h_v\|_X^\alpha
\geq c\,d_X(u,\MM)^\alpha .
\]
Dividing both sides by $I(U)>0$ and using Lemma~\ref{le2-4},
we obtain the desired.
\end{proof}

\begin{remark}
For every function  $u$ satisfying \eqref{2-18},
\[
 d_X(u,\mathcal M_\pm)
 =\min\{d_X(u,\mathcal M),d_X(-u,\mathcal M)\},
 \qquad I(-u)=I(u),\qquad\delta[-u]=\delta[u].
\]
If the minimum is attained by $d_X(u,\mathcal M)$, apply Theorem~\ref{the4-17} to $u$;
otherwise apply it to $-u$. In either case, we have if $d_X(u,\mathcal M_\pm)<d_0$, then
\[
 \delta[u]\geq c_0d_X(u,\mathcal M_\pm)^\alpha.
\]
\end{remark}
\section{Proofs of the global stability and the sharpness }\label{sec:global}
In this section, following the approach of \cite[Theorem~3.5]{ZZ}, we combine Theorem~\ref{the4-17} with the compactness of minimizing sequences to prove Theorems~\ref{the2-5} and \ref{the5-1}. We also establish the optimality of the large- and small-distance exponents in Theorem~\ref{the1-1}, as shown in Propositions~\ref{prop5-5} and \ref{prop5-6}, respectively.

\begin{theorem}\label{the5-3}
Let $u_j\in X$, $\int_{\R^N} |u_j|^q\dd=1$,
and $I(u_j)\to I_0$. After passing to a subsequence, there exist $y_j\in\R^N$ and $v\in X$ such that
\begin{equation}\label{5-4}
 u_j(\cdot+y_j)\to v\quad\text{in }X,
 \qquad\int_{\R^N}|v|^q\dd=1,\quad I(v)=I_0.
\end{equation}
Moreover, $v=\pm U(\cdot-z)$ for some $z\in\R^N$, and $d_X(u_j,\MM_\pm)\to0$.
\end{theorem}
\begin{proof}
By the definition of $I$, the sequence $\{u_j\}_j$ is bounded in $X$. Since $X$ embeds continuously into $W^{1,p}(\mathbb R^N)$,  $\{u_j\}_j$ is also bounded in $W^{1,p}(\mathbb R^N)$.  Now we apply the  concentration-compactness principle in \cite{Lions}.

Suppose that for every fixed $L>0$
\begin{equation}\label{5-2}
 \sup_{y\in\R^N}\int_{B_L(y)}|u_j|^q\dd\to 0.
\end{equation}
Since $\{u_j\}$ is bounded in $X$, both $\{u_j\}$ and
$\{\nabla u_j\}$ are bounded in $L^r(\mathbb R^N)$ and
$L^p(\mathbb R^N;\mathbb R^N)$, respectively. Since $r<q<p^*$, the vanishing lemma in 
\cite[Lemma~I.1]{LionsII} yields
$u_j\to0$ in $L^q(\mathbb R^N)$. A contradiction with $\int_{\R^N}  u_j^q=1$.

Thus there exists $L>0$ such that 
\[
\delta:=\lim\limits_{j\to\infty}\sup_{y\in\R^N}\int_{B_L(y)}|u_j|^q\dd>0.
\]
We may assume the existence of $\{y_j\}\subset\mathbb{R}^N$ such that 
\[
\int_{B_L(y_j)}|u_j|^q\dd>\frac{\delta}{2}.
\]
Define $v_j(\cdot)=u_j(\cdot+y_j)$. Then $\int_{\R^N}|v_j|^q=1$, $I(v_j)\to I_0$ and 
\[
\int_{B_L(0)}|v_j|^q>\frac{\delta}{2}.
\]
Since $\{v_j\}$ is bounded in $W^{1,p}(\mathbb{R}^N)$, there exists $v$ such that $v_j \rightharpoonup v$ in $W^{1,p}(\mathbb{R}^N)$, $v_j\to v$ in $L^\theta_{loc}(\mathbb{R}^N)$, $1<\theta<p^*$, and $v_j\to v$ a.e. on $\mathbb{R}^N$. 

By Ekeland's variational principle, there exist sequences
$\{z_j\}\in\mathcal M_q$ and $\{\lambda_j\}\in\mathbb{R}$ such that
\[
 \|z_j-v_j\|_X\to0,\qquad I(z_j)\to I_0,
\]
and
\begin{equation}\label{ad5-1}
 I'(z_j)-\lambda_j|z_j|^{q-2}z_j\to0.
\end{equation}
Testing \eqref{ad5-1} with $z_j$, we obtain 
\[
 \lambda_j
 =\|\nabla z_j\|_p^p+\|z_j\|_r^r+o(1).
\]
Since $z_j$ is bounded in $X$,  the sequence $\{\lambda_j\}$ is also bounded. Moreover, after passing to a
subsequence,
\[
 z_j\rightharpoonup v\quad\text{in }X,\qquad
 z_j\to v\quad\text{in }L^\theta_{\mathrm{loc}}(\mathbb R^N),
 \quad 1<\theta<p^*.
\]

We next establish almost everywhere convergence of the gradients. 
Following the proof of \cite[Lemma~4.4]{GY}, we introduce  $\chi\in C_c^\infty(\mathbb R^N)$ such that $\chi\geq 0$.
Since $\chi(z_j-v)$ is bounded in $X$, testing \eqref{ad5-1} with 
 $\chi(z_j-v)$ yields
\[
\begin{aligned}
 &\int_{\mathbb R^N}
 \chi|\nabla z_j|^{p-2}\nabla z_j
 \cdot(\nabla z_j-\nabla v)\,\mathrm dx\\
 =&
 -\int_{\mathbb R^N}
 (z_j-v)|\nabla z_j|^{p-2}\nabla z_j
 \cdot\nabla\chi\,\mathrm dx-\int_{\mathbb R^N}
 \chi|z_j|^{r-2}z_j(z_j-v)\,\mathrm dx\\
 &+\lambda_j\int_{\mathbb R^N}
 \chi|z_j|^{q-2}z_j(z_j-v)\,\mathrm dx
 +o(1)\\
 =&o(1).
\end{aligned}
\]
On the other hand
\[
 \int_{\mathbb R^N}
 \chi|\nabla v|^{p-2}\nabla v
 \cdot(\nabla z_j-\nabla v)\,\mathrm dx=o(1).
\]
Combining above, we obtain
\[
 \int_{\mathbb R^N}\chi
 \bigl(
 |\nabla z_j|^{p-2}\nabla z_j
 -|\nabla v|^{p-2}\nabla v
 \bigr)
 \cdot(\nabla z_j-\nabla v)\,\mathrm dx\to0.
\]
Choose $\chi$ equal to one on an arbitrary fixed ball.  If $p\geq 2$, then 
\[
\int_{\mathbb R^N}\chi|\nabla z_j-\nabla v|^p\,\mathrm dx\leq  C\int_{\mathbb R^N}\chi
 \bigl(
 |\nabla z_j|^{p-2}\nabla z_j
 -|\nabla v|^{p-2}\nabla v
 \bigr)
 \cdot(\nabla z_j-\nabla v)\,\mathrm dx\to0.
\]
While if $1<p<2$,  then
 \[
\int_{\mathbb R^N}\chi\frac{|\nabla z_j-\nabla v|^2}{(|\nabla z_j|+|\nabla v|)^{2-p}}\,\mathrm dx
\leq \int_{\mathbb R^N}\chi \bigl( |\nabla z_j|^{p-2}\nabla z_j -|\nabla v|^{p-2}\nabla v \bigr)
 \cdot(\nabla z_j-\nabla v)\,\mathrm dx\to0,
\]
and thus
\[\begin{aligned}
\int_{\mathbb R^N}\chi|\nabla z_j-\nabla v|^p\,\mathrm dx=&\int_{\mathbb R^N}\chi\left(
\frac{|\nabla z_j-\nabla v|^2}
{(|\nabla z_j|+|\nabla v|)^{2-p}}
\right)^{p/2}\cdot
(|\nabla z_j|+|\nabla v|)^{p(2-p)/2}\,\mathrm dx\\
 \leq& \left(\int_{\mathbb R^N}\chi\frac{|\nabla z_j-\nabla v|^2}{(|\nabla z_j|+|\nabla v|)^{2-p}}\,\mathrm dx\right)^{p/2}
 \cdot\left(\int_{\mathbb R^N}\chi(|\nabla z_j|+|\nabla v|)^p\,\mathrm dx\right)^{(2-p)/2}\to 0.
\end{aligned}\]
Consequently, $\nabla z_j\to\nabla v$ in $L^p_{\mathrm{loc}}(\mathbb R^N)$ and after passing to a further subsequence,
\[
 \nabla z_j\to\nabla v
 \quad\text{a.e. in }\mathbb R^N.
\]

Applying the Brezis--Lieb lemma, we have
\[
\begin{aligned}
 \|\nabla z_j\|_p^p
 &=\|\nabla v\|_p^p
   +\|\nabla(z_j-v)\|_p^p+o(1),\\
 \|z_j\|_r^r
 &=\|v\|_r^r+\|z_j-v\|_r^r+o(1).
\end{aligned}
\]
Therefore,
\[
 I(z_j)=I(v)+I(z_j-v)+o(1).
\]
Since $\|z_j-v_j\|_X\to0$, we obtain
\[
 I(v_j)=I(v)+I(v_j-v)+o(1).
\]

Set $m=\|v\|_q^q$. Since $v\not\equiv0$,  we have $0<m\leq1$ and 
\[
 \|v_j-v\|_q^q=\|v_j\|_q^q-\|v\|_q^q+o(1)=1-m+o(1).
\]
Using Lemma \ref{le2-2}, we conclude that
\[
\begin{aligned}
 I_0=\lim_{j\to\infty}
   \bigl(I(v)+I(v_j-v)\bigr)\geq I_0m^{\frac{\gamma}{q}}+I_0(1-m)^{\frac{\gamma}{q}}.
\end{aligned}
\]
Since $I_0>0$ and $0<\frac{\gamma}{q}<1$,  it follows that $m=1$. Hence 
\[
 I(v)=I_0,\qquad I(v_j-v)\to0.
\]
Therefore $v_j\to v$ strongly in $X$.

Finally, by Lemma~\ref{le2-2}, $v=\pm U(\cdot-z)$, thus $d_X(u_j,\MM_\pm)\to0$.
\end{proof}

\begin{lemma}\label{le5-4}
For every $\varepsilon>0$, there exists
$\eta_\varepsilon>0$ such that, for every $u\in\mathcal A$, if $d_X(u,\MM_\pm)\geq\varepsilon$,  then
\begin{equation}\label{5-5}
\delta[u]\geq\eta_\varepsilon.
\end{equation}
\end{lemma}
\begin{proof} Suppose, by contradiction, that there exist \(\varepsilon>0\) and a sequence \(\{u_j\}\subset\mathcal A\) such that
\[
d_X(u_j,\MM_\pm)\geq\varepsilon
\qquad\text{and}\qquad
\delta[u_j]\to0.
\]
Then, by Lemma~\ref{le2-4}, we have
\[
I(u_j)\to I_0.
\]
Consequently, it yields from Theorem~\ref{the5-3} that $d_X(u_j,\MM_\pm)\to 0$, a contradiction.
\end{proof}

\begin{proof}[Proof of Theorem~\ref{the2-5}]
For any fixed \(D>0\), we obtain from  Lemma~\ref{le2-4} that if  \(\delta[u]\leq D\)  then \(I(u)\leq B\) for some \(B>0\). Consequently, 
\[
\begin{aligned}
d_X(u,\MM_\pm)\leq \|u\|_X+\|U\|_X\leq (pB)^{1/p}+(rB)^{1/r}+\|U\|_X
=:D_B.
\end{aligned}
\]

Let \(d_0,c_0>0\) be the constants given by Theorem~\ref{the4-17}. Combining Theorem~\ref{the4-17} with Lemma~\ref{le5-4}, we obtain
\[
\delta[u]\geq
\begin{cases}
c_0d_X(u,\MM_\pm)^\alpha,
& d_X(u,\MM_\pm)<d_0,\\[2mm]
\eta_{d_0}D_B^{-\alpha}d_X(u,\MM_\pm)^\alpha,
& d_X(u,\MM_\pm)\geq d_0.
\end{cases}
\]
Taking
\[
c_D:=\min\{c_0,\eta_{d_0}D_B^{-\alpha}\},
\]
we complete the proof.
\end{proof}

\begin{proof}[Proof of Theorem~\ref{the5-1}]
If \(I(u)\leq 2I_0\), then Lemma~\ref{le2-4} yields \(\delta[u]\leq1\). Thus, applying Theorem~\ref{the2-5} with \(D=1\), we obtain
\[
\delta[u]\geq c_1d_X(u,\MM_\pm)^\alpha.
\]

On the other hand, if \(I(u)\geq2I_0\), it yields from  Lemma~\ref{le2-4} and \(r<p\)  that
\[
\delta[u]\geq\frac{I(u)}{2I_0},
\qquad
d_X(u,\MM_\pm)^r
\leq C\bigl(I(u)^{r/p}+I(u)+1\bigr)
\leq CI(u).
\]
Combining these estimates, we obtain \eqref{5-1}, which completes the proof.
\end{proof}

Finally, we establish the optimality of the large- and small-distance exponents in Theorem~\ref{the1-1}.
\begin{proposition}\label{prop5-5}
For every \(b>r\), there is no constant $c>0$ such that
$\delta[u]\geq c d_X(u,\MM_\pm)^b$ for every $u\in\mathcal A$.

\end{proposition}
\begin{proof}
For \(n\geq2\), set
\[
t_n=n^{\frac{p-r}{pq+N(p-r)}},
\qquad
a_n=n^{-1/q}t_n^{N/q},
\qquad
e=\frac{p(q-r)}{pq+N(p-r)}>0.
\]
With \(R\) as in Lemma~\ref{le2-2}, choose $z_{n,i}\in\mathbb{R}^N$, \(1\leq i\leq n\),  such that  
\[
B_{R/t_n}(z_{n,i})\cap B_{R/t_n}(z_{n,j})=\emptyset \hbox{ for }i\neq j,
\]
 and define
\[
u_n(x)=a_n\sum_{i=1}^n U(t_n(x-z_{n,i})).
\]
By  a change of variable, we have
\[
\begin{aligned}
\|u_n\|_q^q
&=na_n^qt_n^{-N}\|U\|_q^q=1,\\
\|\nabla u_n\|_p^p
&=na_n^pt_n^{p-N}\|\nabla U\|_p^p
=n^e\|\nabla U\|_p^p,\\
\|u_n\|_r^r
&=na_n^rt_n^{-N}\|U\|_r^r
=n^e\|U\|_r^r.
\end{aligned}
\]
Consequently, \(u_n\in\mathcal A\), \(I(u_n)=n^eI_0\), and \(\delta[u_n]=n^e-1\).

Moreover, 
\[
\begin{aligned}
d_X(u_n,\MM_\pm)\geq  \|u_n\|_r-\|U\|_r=\|U\|_r(n^{e/r}-1).
\end{aligned}
\]
Since \(b>r\), it follows that
\[
0\leq
\frac{\delta[u_n]}{d_X(u_n,\MM_\pm)^b}
\leq
\frac{n^e-1}
{\|U\|_r^b(n^{e/r}-1)^b}
\to 0
\qquad\text{as }n\to\infty.
\]
\end{proof}
\begin{proposition}\label{prop5-6}
Let \(\alpha=\max\{2,p\}\). For every \(0<b<\alpha\), there exist
nonnegative functions \(u_t\) satisfying \eqref{1-4} such that $d_X(u_t,\mathcal W_\pm)\to 0$ and
\[
 \frac{\delta[u_t]}{d_X(u_t,\mathcal W_\pm)^b}\to 0
 \]
 as  \(t\to0\).
\end{proposition}

\begin{proof} We consider the cases \(1<p<2\) and \(p\geq2\) separately. Before treating these two cases, we introduce a normalization procedure that will be used in both. 

Given \(v\ne0\), set
\begin{equation}\label{add5-1}
V=\frac{\|w\|_q}{\|v\|_q}v,
\qquad
u(x)=\lambda^{N/q}V(\lambda x),
\end{equation}
where \(\lambda>0\) is chosen so that
\[
\lambda^{p+N(p-r)/q}
=\frac{\|V\|_r^r}{\|\nabla V\|_p^p}
\frac{\|\nabla w\|_p^p}{\|w\|_r^r}.
\]
A direct computation shows that \(u\) satisfies \eqref{1-4}. Moreover, since \(\delta[w]=0\), conditions \eqref{1-3} and \eqref{1-4} yield
\begin{equation}\label{optimality-delta}
\frac{\delta[u]}{\|w\|_q^\gamma}
=\frac{\|\nabla u\|_p^p}{\|\nabla w\|_p^p}-1
=\frac{\|u\|_r^r}{\|w\|_r^r}-1.
\end{equation}
In the following, we construct suitable functions \(v_t\) in the two cases and then apply this normalization.

\smallskip
\noindent\emph{Case \(1<p\leq2\).} Let
\[
A_t=\operatorname{diag}(e^t,e^{-t},1,\ldots,1),
\qquad
v_t(x)=w(A_tx).
\]
Since \(\det A_t=1\), we have
\begin{equation}\label{add5-5}
\|v_t\|_q=\|w\|_q,\qquad
\|v_t\|_r=\|w\|_r,
\end{equation}
Moreover,  noticing  \(A_t^T=A_t\)  and \(w\) is radial, making the change of variables \(y=A_tx=\rho\omega\), we have
\[
\nabla v_t(x)=A_t\nabla w(A_tx),
\qquad
\nabla w(y)=w'(\rho)\omega.
\]
Consequently,
\[
\begin{aligned}
\|\nabla v_t\|_p^p
&=\int_{\mathbb R^N}|A_t\nabla w(y)|^p\,dy\\
&=\left(\int_0^\infty |w'(\rho)|^p\rho^{N-1}\,d\rho\right)
\int_{\mathbb S^{N-1}}|A_t\omega|^p\,d\omega.
\end{aligned}
\]
Taking \(t=0\) gives
\[
\|\nabla w\|_p^p
=|\mathbb S^{N-1}|
\int_0^\infty |w'(\rho)|^p\rho^{N-1}\,d\rho.
\]
Therefore,
\[
\frac{\|\nabla v_t\|_p^p}{\|\nabla w\|_p^p}
=\frac{1}{|\mathbb S^{N-1}|}
\int_{\mathbb S^{N-1}}|A_t\omega|^p\,d\omega.
\]
For \(\omega\in\mathbb S^{N-1}\), we observe that
\[
\begin{aligned}
|A_t\omega|^2
&=1+(e^{2t}-1)\omega_1^2+(e^{-2t}-1)\omega_2^2\\
&=1+2t(\omega_1^2-\omega_2^2)+O(t^2).
\end{aligned}
\]
Thus
\[
|A_t\omega|^p
=1+pt(\omega_1^2-\omega_2^2)+O(t^2),
\]
where the remainder is uniform in \(\omega\in\mathbb S^{N-1}\). By the rotational symmetry of the sphere,
\[
\int_{\mathbb S^{N-1}}\omega_1^2\,d\omega
=\int_{\mathbb S^{N-1}}\omega_2^2\,d\omega.
\]
Hence
\[
\frac{\|\nabla v_t\|_p^p}{\|\nabla w\|_p^p}
=\frac1{|\mathbb S^{N-1}|}
\int_{\mathbb S^{N-1}}|A_t\omega|^p\,d\omega
=1+O(t^2).
\]
 Consequently, the normalization in \eqref{add5-1} together with \eqref{add5-5}  gives
\[
\lambda_t=1+O(t^2),
\qquad
u_t(x)=\lambda_t^{N/q}w(\lambda_t A_tx).
\]
In particular,
\[
u_t\to w\quad\text{in }X.
\]
Furthermore, by \eqref{optimality-delta} 
\[
\frac{\delta[u_t]}{\|w\|_q^\gamma}
=\frac{\|u_t\|_r^r}{\|w\|_r^r}-1
=\lambda_t^{N(r/q-1)}-1
=O(t^2).
\]
Thus \(\delta[u_t]=O(t^2)\).

We next prove that
\begin{equation}\label{add5-2}
d_X(u_t,\mathcal W_\pm)\geq ct
\end{equation}
for all sufficiently small \(t>0\).  Since \(\lambda_t=1+O(t^2)\), we have
\[
 \lambda_t A_tx=x+t(x_1,-x_2,0,\ldots,0)+O(t^2|x|).
\]
As \(w\in C_c^1(\mathbb R^N)\), Taylor's formula gives
\begin{equation}\label{add5-3}
 \begin{aligned}
 &u_t=w+t(x_1\partial_1w-x_2\partial_2w)+o(t),\\
& w(\cdot-y)=w-y\cdot\nabla w+o(|y|).
 \end{aligned}
\end{equation}
Moreover, since \(w\) is radial,  for any $y\ne0$, a rotation sending \(e_1\) to
\(y/|y|\) gives
\begin{equation}\label{add5-4}
 \|y\cdot\nabla w\|_r=|y|\,\|\partial_1w\|_r.
\end{equation}

Suppose, by contradiction, that \eqref{add5-2} fails. Then, along a sequence \(t\to 0\), there exists \(y_t\in\mathbb R^N\)  such that
\[
\|u_t\mp w(\cdot-y_t)\|_X=o(t).
\]
Since \(u_t,w\geq0\),  we obtain 
\[
\|u_t-w(\cdot-y_t)\|_r=o(t).
\]
Hence it follows  from \eqref{add5-3} that \(w(\cdot-y_t)\to w\) in \(L^r\). And therefore \(y_t\to0\). 
Moreover, using the  expansions in \eqref{add5-3} and \eqref{add5-4}, we obtain
\[
\begin{aligned}
&|y_t|\,\|\partial_1w\|_r
=\|y_t\cdot\nabla w\|_r\\
\leq&\|w(\cdot-y_t)-w\|_r+o(|y_t|)\\
\leq&\|w(\cdot-y_t)-u_t\|_r+\|u_t-w\|_r+o(|y_t|)\\
=&o(t)+O(t)+o(|y_t|)
=O(t)+o(|y_t|),
\end{aligned}
\]
which implies \(|y_t|=O(t)\). Passing to a subsequence, we may assume that
\[
\frac{y_t}{t}\longrightarrow a\in\mathbb R^N.
\]
Dividing the difference of the two expansions in \eqref{add5-3}  by \(t\) and passing to the limit gives
\[
x_1\partial_1w-x_2\partial_2w=-a\cdot\nabla w.
\]
This is a contradiction, since \(\Phi\) is nonzero and even, whereas \(a\cdot\nabla w\) is odd. Therefore, \eqref{add5-2} follows.

Consequently, for every \(0<b<2\),
\[
0\leq
\frac{\delta[u_t]}{d_X(u_t,\mathcal W_\pm)^b}
\leq Ct^{2-b}\to 0.
\]

\smallskip
\noindent\emph{Case \(p>2\).} Choose \(0\leq\psi\in C_c^\infty(B_1)\), \(\psi\ne0\), and \(z\in\mathbb R^N\) with \(|z|>6\). Recall that \(\operatorname{supp}w\subset B_1(0)\). For a parameter \(M>0\) to be chosen, set
\[
\ell_t=t^M,\qquad
h_t(x)=t\ell_t^{1-N/p}
\psi\left(\frac{x-z}{\ell_t}\right),
\qquad
v_t=w+h_t.
\]
A change of variables gives
\[
\|\nabla h_t\|_p^p
=t^p\|\nabla\psi\|_p^p,
\]
and
\[
\|h_t\|_a^a
=t^{a+M[N+a(1-N/p)]}\|\psi\|_a^a,
\]
where $a=r,q$. Since \(r,q<p^*\), we have
\[
N+a(1-N/p)>0.
\]
We may therefore choose \(M>0\) sufficiently large so that
\[
a+M[N+a(1-N/p)]>p.
\]
It follows that
\[
\|h_t\|_r^r+\|h_t\|_q^q=o(t^p).
\]
Since the supports of \(w\) and \(h_t\) are disjoint, we obtain
\begin{equation}\label{add5-6}
\begin{aligned}
\|v_t\|_a^a&=\|w\|_a^a+o(t^p),\\
\|\nabla v_t\|_p^p
&=\|\nabla w\|_p^p+t^p\|\nabla\psi\|_p^p,
\end{aligned}
\end{equation}
where $a=r,q$. 

To impose the constraints, let
\[
c_t=\frac{\|w\|_q}{\|v_t\|_q},
\qquad
V_t=c_tv_t,
\]
and denote by \(\lambda_t\) the corresponding dilation parameter in \eqref{add5-1}. The estimates in \eqref{add5-6}  imply
\[
c_t=1+o(t^p),
\qquad
\lambda_t=1+O(t^p).
\]
Thus 
\[
u_t(x):=c_t\lambda_t^{N/q}v_t(\lambda_tx),
\]
satisfies
\[
u_t\to w\quad\text{in }X.
\]
Furthermore, by \eqref{optimality-delta},
\[
\frac{\delta[u_t]}{\|w\|_q^\gamma}
=\frac{\|u_t\|_r^r}{\|w\|_r^r}-1
=O(t^p).
\]
Hence \(\delta[u_t]=O(t^p)\).

It remains to establish the lower bound
\[
d_X(u_t,\mathcal W_\pm)\geq ct.
\]
For this purpose, note that the two terms in
\[
 u_t(x)=c_t\lambda_t^{N/q}
 \bigl(w(\lambda_t x)+h_t(\lambda_t x)\bigr)
\]
are supported in the closed balls
\[
 B_0:=\overline{B_{1/\lambda_t}(0)},\qquad
 B_z:=\overline{B_{\ell_t/\lambda_t}(z/\lambda_t)},
\]
respectively.
For sufficiently small \(t\), the distance between these balls is greater than \(2\). On the other hand, for any \(y\in\mathbb R^N\), the support of \(w(\cdot-y)\) is contained in \(B_1(y)\). Thus \(B_1(y)\) cannot intersect both \(B_t^0\) and \(B_t^1\).

Consequently, for every \(y\), at least one of these two balls is disjoint from the support of \(w(\cdot-y)\). On that ball, the gradient of \(u_t\pm w(\cdot-y)\) coincides with the gradient of \(u_t\). Since the two components of \(u_t\) have disjoint supports, we obtain for all sufficiently small \(t>0\)
\[
\begin{aligned}
\|\nabla(u_t\pm w(\cdot-y))\|_p
&\geq
c_t\lambda_t^{1+N/q-N/p}
\min\left\{
\|\nabla w\|_p,\,
t\|\nabla\psi\|_p
\right\}\\
&\geq ct,
\end{aligned}
\]
uniformly in \(y\). Therefore,
\[
d_X(u_t,\mathcal W_\pm)\geq ct.
\]
It follows that, for every \(0<b<p\),
\[
0\leq
\frac{\delta[u_t]}{d_X(u_t,\mathcal W_\pm)^b}
\leq Ct^{p-b}\to 0.
\]
This completes the proof.
\end{proof}

\appendix
\section{Spectral analysis of the linearized operator}\label{app:sl}
The proof of Proposition~\ref{prop3-12} follows the strategy of
\cite[Section~6]{FN}.  Throughout this section, let \(U\)  and $\lambda$ satisfy 
\begin{equation}\label{adA-1}
-\Delta_p U+U^{r-1}=\lambda U^{q-1} \qquad \hbox{ in }\mathbb{R}^N,
\end{equation}
 then
\[
 U(\rho)=a_U\left(1-(\rho/R)^k\right)^\beta,
 \]
 where $k=\frac p{p-1}$,  $\beta=\frac{p-1}{p-1-s}$ and  $0<\rho=|x|<R$. We first show that the operator associated with \(\QQ\) has discrete
spectrum. To determine its negative eigenspace and kernel, we reduce
the eigenvalue problem by separation of variables to a family of
one-dimensional Sturm--Liouville problems.

To this end, let
\[
\mathcal K=L^2(\Omega;U^{q-2}\,dx)
\]
be equipped with the norm
\[
\|\varphi\|_{\mathcal K}:=\left(\int_\Omega U^{q-2}\varphi^2\dd\right)^{\frac{1}{2}}.
\]
For any fixed $\varphi\in H$, if there exists $g\in\mathcal K$ such that 
\[
 \QQ(\varphi,\psi)=(g,\psi)_{\mathcal K}\hbox{ for any }\psi\in H.
\]
 we denote
\[
\mathcal L\varphi=g,
\]
then $\mathcal L$ is a linear operator defined on 
\[
 D(\mathcal L)
=\{\varphi\in H:\ \exists g\in\mathcal K,\quad \QQ(\varphi,\psi)=(g,\psi)_{\mathcal K}
, \quad\forall\psi\in H\}.
 \]
Moreover
\[
 \mathcal L\varphi
=U^{2-q}\left[-\operatorname{div}(A_U\nabla\varphi)
 +(r-1)U^{r-2}\varphi\right]-\lambda(q-1)\varphi, \hbox{ on }0<|x|<R,
\] 
where
\[
 A_U=|\nabla U|^{p-2}\operatorname{Id}
 +(p-2)|\nabla U|^{p-4}\nabla U\otimes\nabla U.
\]
By Lemma~\ref{le3-4}, we obtain the following description of the spectrum, which is analogous to \cite[Corollary~6.3]{FN}. 
\begin{lemma}\label{leA-1}
The operator $\mathcal L$ is self-adjoint and bounded from below in $\mathcal K$. Its spectrum consists of eigenvalues
\[
\Lambda_1\leq\Lambda_2\leq\cdots\to+\infty,
\]
each having finite multiplicity. Moreover, the corresponding eigenfunctions form a complete orthonormal basis in $\mathcal K$.
\end{lemma}
\begin{proof}
Set $c=\lambda(q-1)+1$. We first show that $(\mathcal L+c)^{-1}$ is compact and self-adjoint in $\mathcal K$. Then the spectral properties of $\mathcal L$ follow from the compact self-adjoint spectral theorem.

\smallskip
Firstly,
\[
\begin{aligned}
 \QQ[u]+c\|u\|_{\mathcal K}^2
 ={}&\int_\Omega A_U\nabla u\cdot\nabla u\,dx
 +(r-1)\int_\Omega U^{r-2}u^2\,dx
 +\|u\|_{\mathcal K}^2,
\end{aligned}
\]
and hence by Lemma~\ref{adle3-1}, there exist $c_0,C_0>0$ such that
\begin{equation}\label{adA-3}
 c_0\|u\|_H^2
 \le\QQ[u]+c\|u\|_{\mathcal K}^2
 \le C_0\|u\|_H^2.
\end{equation}

We claim that $\mathcal L+c$ is invertible. Indeed, for every $g\in\mathcal K$, it yields from the direct method  that there exists a unique minimizer $u\in H$ of the functionl 
\[
F(u):=
\frac12\bigl(\mathcal Q[u]+c\|u\|_{\mathcal K}^2\bigr)
-(g,u)_{\mathcal K}.
\]
The minimizer satisfies
\begin{equation}\label{adA-2}
\mathcal Q(u,\psi)+c(u,\psi)_{\mathcal K}
=(g,\psi)_{\mathcal K}
\end{equation}
for any $\psi\in H$. Thus, $u\in D(\mathcal L)$ and $(\mathcal L+c)u=g$. On the other hand, suppose that $u_1,u_2\in D(\mathcal L)$ and $(\mathcal L+c)u_i=g$. Taking $\psi=u_1-u_2$ as a test function in \eqref{adA-2}, we obtain
\[
\mathcal Q[u_1-u_2]
+c\|u_1-u_2\|_{\mathcal K}^2=0.
\]
By \eqref{adA-3}, it follows that
\[
u_1=u_2.
\]
Therefore,
\[
\mathcal L+c:D(\mathcal L)\to \mathcal K
\quad\text{is bijective}.
\]

Now let $u=(\mathcal L+c)^{-1}g$. Taking $\psi=u$ in \eqref{adA-2}, we obtain
\[
\begin{aligned}
c_0\|u\|_H^2
&\leq \mathcal Q[u]+c\|u\|_{\mathcal K}^2=(g,u)_{\mathcal K}\\
&\leq \|g\|_{\mathcal K}\|u\|_{\mathcal K}\leq C\|g\|_{\mathcal K}\|u\|_H.
\end{aligned}
\]
It follows that
\[
\|(\mathcal L+c)^{-1}g\|_H
\leq C\|g\|_{\mathcal K}.
\]
Thus, $(\mathcal L+c)^{-1}$ maps bounded subsets of $\mathcal K$ into bounded subsets of $H$. By Lemma~\ref{le3-4}, the embedding $H\hookrightarrow\mathcal K$ is compact. Hence,
\[
(\mathcal L+c)^{-1}:\mathcal K\longrightarrow\mathcal K
\]
is compact. Moreover, the symmetry and coercivity of
\(\QQ(\varphi,\psi)+c(\varphi,\psi)_{\mathcal K}\) immediately impliy that
\((\mathcal L+c)^{-1}\) is self-adjoint
and positive on \(\mathcal K\).

Finally, we   prove the spectral properties of $\mathcal{L}$.  In fact, since $(\mathcal L+c)^{-1}$ is  compact and self-adjoint, there exists an orthonormal basis $\{e_j\}_{j\geq1}$ of $\mathcal K$ consisting of eigenfunctions of $(\mathcal L+c)^{-1}$, with corresponding eigenvalues
\[
\mu_1\geq\mu_2\geq\cdots>0,\qquad
\mu_j\to0,
\]
such that
\[
(\mathcal L+c)^{-1}e_j=\mu_j e_j.
\]
Each eigenvalue \(\mu_j\) has finite multiplicity and is repeated
according to its multiplicity.  Moreover, as the inverse of an
injective self-adjoint operator, \(\mathcal L+c\) is self-adjoint
on \(D(\mathcal L)\), and hence so is \(\mathcal L\).  The spectral correspondence
between an operator and its resolvent gives
\[
\sigma(\mathcal L)
=\{\mu_j^{-1}-c:j\geq1\}.
\]
Thus, setting $\Lambda_j=\mu_j^{-1}-c$, we obtain
\[
\Lambda_1\leq\Lambda_2\leq\cdots\to +\infty.
\]
In particular, $\mathcal L$ is bounded from below.
Each $\Lambda_j$ has the same eigenspace as $\mu_j$ and therefore
has finite multiplicity. The corresponding eigenfunctions
$\{e_j\}$ form a complete orthonormal basis in $\mathcal K$.
\end{proof}

Denote $\rho=|x|$ and $\vartheta=\frac{x}{|x|}$. For $l\geq 0$, $1\leq m\leq d_\ell$, let $\{Y_{\ell,m}\}$,  be a real orthonormal basis of spherical
harmonics, with  $\int_{\mathbb S^{N-1}}Y_{\ell,m}^2\,d\vartheta=1$,  and 
\[
 -\Delta_{\mathbb S^{N-1}}Y_{\ell,m}
 =\nu_\ell Y_{\ell,m},
 \qquad \nu_\ell=\ell(\ell+N-2).
\]
 Integrating by parts on the sphere, we obtain
\begin{equation}\label{ad3-9}
 \int_{\mathbb S^{N-1}}
 |\nabla_{\mathbb S^{N-1}}Y_{\ell,m}|^2\,d\vartheta
 =\nu_\ell.
\end{equation}

Define
\[
 \mathcal H_\ell
 =\left\{
 f\in W^{1,2}_{\loc}(0,R):
 \|f\|_{\mathcal H_\ell}<\infty
 \right\},
\]
where
\[
 \|f\|_{\mathcal H_\ell}^2
 =\int_0^R
 \left[
 W\left(|f'|^2+\frac{\nu_\ell}{\rho^2}|f|^2\right)
 +V|f|^2
 \right]\rho^{N-1}\,d\rho,
\]
and $W=|U'|^{p-2}$, $V=U^{r-2}$.

%Suppose that $\varphi\in D(\mathcal L)$ is an eigenfunction
%with eigenvalue $\alpha$ and has the form
%\[
% \varphi(x)=f(\rho)Y_{\ell,m}(\vartheta),
% \qquad
 %\rho=|x|,\quad \vartheta=\frac{x}{|x|},
% \qquad.
%\]
%for some  $f\in\mathcal H_\ell$. 
By separation of variables, we now reduce the eigenvalue problem
for $\mathcal L$ to a family of one-dimensional eigenvalue problems.

Set
\[
\begin{aligned}
 \omega(\rho)&=\rho^{N-1}U(\rho)^{q-2},\quad P(\rho)=(p-1)\rho^{N-1}|U'(\rho)|^{p-2},\\
 \mathcal V_\ell(\rho)
 &=\nu_\ell\rho^{N-3}|U'|^{p-2}
 +\rho^{N-1}
 \left((r-1)U^{r-2}-\lambda(q-1)U^{q-2}\right).
\end{aligned}
\]
We have the following correspondence of eigenfunctions.
\begin{lemma}\label{le:eigenfunction-correspondence}
The following statements hold.
\begin{enumerate}[label=\textup{(\roman*)}]
\item
For every $\varphi\in H$, its spherical harmonic coefficients
\[
 f_{\ell,m}(\rho)
 =\int_{\mathbb S^{N-1}}
 \varphi(\rho\vartheta)Y_{\ell,m}(\vartheta)\,d\vartheta
\]
belong to $\mathcal H_\ell$.
If, in addition, $\varphi\in D(\mathcal L)$ and
$\mathcal L\varphi=\alpha\varphi$, then each $f_{\ell,m}$
satisfies 
\begin{equation}\label{A-4} 
 \int_0^R(Pf'z'+\mathcal V_\ell fz)\,d\rho
 =\alpha\int_0^R\omega fz\,d\rho,
 \qquad\text{for every }z\in\mathcal H_\ell.
\end{equation}

\item
For every $f\in\mathcal H_\ell$, the function
\[
 \varphi_{\ell,m}(x)
 =f(|x|)Y_{\ell,m}\!\left(\frac{x}{|x|}\right), 1\leq m\leq d_\ell,
\]
belongs to $H$.
If, in addition, $f$ satisfies \eqref{A-4} with eigenvalue
$\alpha$, then
$\varphi_{\ell,m}\in D(\mathcal L)$ and
\begin{equation}\label{adA-eigen}
 \QQ(\varphi,\psi)
 =\alpha(\varphi,\psi)_{\mathcal K}.
\end{equation}
\end{enumerate}
\end{lemma}
\begin{proof} We divide the proof into two steps. First, we establish the relation between \(H\) and \(\mathcal H_\ell\). We then use this relation to establish the correspondence between the eigenfunctions and eigenvalues of  \eqref{A-4} and \eqref{adA-eigen}. 

\smallskip
\textbf{Step 1. }We first show that \(zY_{\ell,m}\in H\) for every \(z\in\mathcal H_\ell\). Conversely, for any \(\psi\in H\), its spherical harmonic coefficient corresponding to \(Y_{\ell,m}\) belongs to \(\mathcal H_\ell\).

Fixing $z\in\mathcal H_\ell$ and setting
$\psi(x)=z(\rho)Y_{\ell,m}(\vartheta)$, we first verify that $\psi\in H$. To this end, on every annulus compactly contained in $\Omega$, we have
\[
 \nabla\psi
 =z'Y_{\ell,m}\vartheta
 +\frac z\rho\nabla_{\mathbb S^{N-1}}Y_{\ell,m}.
\]
Since $\vartheta\cdot\nabla_{\mathbb S^{N-1}}Y_{\ell,m}=0$,
it yields from \eqref{ad3-9} that
\begin{equation}\label{adA-4}
 \int_{\Omega\setminus\{0\}}
 \left(W|\nabla\psi|^2+V|\psi|^2\right)\,dx
 =\|z\|_{\mathcal H_\ell}^2<\infty.
 \end{equation}
 Thus for each  $b<R$,  as in  \eqref{ad3-5}, we obtain 
 \[
 \int_{B_b}(|\psi| +|\nabla\psi|) \dd\leq \left(\int_{B_b}W|\nabla \psi|^2\right)^{\frac{1}{2}}\left(\int_{B_b}W^{-1}\right)^{\frac{1}{2}} +\left(\int_{B_b}V| \psi|^2\right)^{\frac{1}{2}}\left(\int_{B_b}V^{-1}\right)^{\frac{1}{2}}<\infty.
 \]
We now justify the classical derivatives of $\psi$ away from the origin coincide with its weak
derivatives on $\Omega$. Consequently $\psi\in W^{1,1}_{\loc}(\Omega)$,
and  \eqref{adA-4} then yields $\psi\in H$. Indeed, denote
\[
\widehat x_i=(x_1,\ldots,x_{i-1},x_{i+1},\ldots,x_N)\in\mathbb R^{N-1}
\]
and choose a smooth cutoff $0\le\chi_\varepsilon(x)\le1$ with
\[
 \chi_\varepsilon(x)=0 \hbox{ if }|\widehat x_i|\le\varepsilon,
 \qquad \chi_\varepsilon(x)=1\hbox{ if }|\widehat x_i|\ge2\varepsilon.
\]
For $\zeta\in C_c^\infty(\Omega)$, we have $\chi_\varepsilon\zeta\in C_c^\infty(\Omega\setminus\{0\})$ and $\partial_i\chi_\varepsilon=0$. Since $N\ge2$, the axis \(\{x= x_i\}\) has measure zero, and hence $\chi_\varepsilon\to1$ almost everywhere. By the Lebesgue dominated convergence theorem 
\[
 \int_\Omega \psi\,\partial_i\zeta\,dx
 =\lim_{\varepsilon\to 0}\int_\Omega \psi\,\partial_i(\chi_\varepsilon\zeta)\,dx
 =-\lim_{\varepsilon\to 0}\int_\Omega \partial_i\psi\chi_\varepsilon\zeta\,dx
 =-\int_\Omega \partial_i\psi\zeta\,dx.
\]
Hence $\psi\in W^{1,1}_{\loc}(\Omega)$ with the weak derivative $\nabla\psi$. It then yields from \(\eqref{adA-4}\)  that  \(\psi\in H\) .

Conversely, for any $\psi\in H$, define
\[
 z_{\ell,m}(\rho)=\int_{\mathbb S^{N-1}}
 \psi(\rho,\vartheta)Y_{\ell,m}(\vartheta)\,d\vartheta.
\]
We now  verify that $z_{\ell,m}\in H_\ell$.  On every compact subinterval of $(0,R)$, the weak derivative of $z_{\ell,m}$ is given by 
\[
 z_{\ell,m}'(\rho)=\int_{\mathbb S^{N-1}}
 \partial_\rho\psi(\rho,\vartheta)Y_{\ell,m}(\vartheta)\,d\vartheta.
\]
Thus, it yields from  H\"older's inequality that
\[
 |z_{\ell,m}|^2\leq\int_{\mathbb S^{N-1}}|\psi|^2\,d\vartheta,
 \qquad
 |z_{\ell,m}'|^2\leq\int_{\mathbb S^{N-1}}
 |\partial_\rho\psi|^2\,d\vartheta.
\]
On the other hand, for  $\ell\geq1$, integration by parts on the sphere gives
\[
 \nu_\ell z_{\ell,m}
 =\int_{\mathbb S^{N-1}}\nabla_{\mathbb S^{N-1}}\psi
 \cdot\nabla_{\mathbb S^{N-1}}Y_{\ell,m}\,d\vartheta,
\]
thus
\[
 \nu_\ell|z_{\ell,m}|^2
 \leq\int_{\mathbb S^{N-1}}
 |\nabla_{\mathbb S^{N-1}}\psi|^2\,d\vartheta.
\]
Multiplying by the weights and integrating on $\Omega$, we obtain 
\[
 \|z_{\ell,m}\|_{\mathcal H_\ell}^2\leq\|\psi\|_H^2,
\]
that is $z_{\ell,m}\in H_\ell$.

\textbf{Step 2. }We now establish the correspondence between the eigenvalues  of \(\mathcal L\) and those of the one-dimensional
problems \eqref{A-4}.

Suppose that \(\varphi\in D(\mathcal L)\) satisfies
\(\mathcal L\varphi=\alpha\varphi\).
For fixed \(\ell\) and \(m\), set
\[
 f(\rho):=f_{\ell,m}(\rho)
 =\int_{\mathbb S^{N-1}}
 \varphi(\rho\vartheta)Y_{\ell,m}(\vartheta)\,d\vartheta.
\]
By Step 1, \(f\in\mathcal H_\ell\) and
\(\psi:=zY_{\ell,m}\in H\) for every \(z\in\mathcal H_\ell\).
Thus, taking \(\psi\) as a test function in \eqref{adA-eigen},
we obtain, in polar coordinates,
\begin{equation}\label{ad3-7}
 \int_{S^{N-1}}\nabla\varphi\cdot\nabla\psi\,d\vartheta
 =f'z'+\frac{\nu_\ell}{\rho^2}fz.
\end{equation}
Moreover, $\nabla U=U'\vartheta$ and $U'\ne0$ on $(0,R)$, so
\begin{equation}\label{ad3-8}
\int_{S^{N-1}} \frac{(\nabla U\cdot\nabla\varphi)
       (\nabla U\cdot\nabla\psi)}
      {|\nabla U|^2}\,d\vartheta
 =f'z'.
\end{equation}

Recall that
\[
\begin{aligned}
 \omega(\rho)&=\rho^{N-1}U(\rho)^{q-2},\quad P(\rho)=(p-1)\rho^{N-1}|U'(\rho)|^{p-2},\\
 \mathcal V_\ell(\rho)
 &=\nu_\ell\rho^{N-3}|U'|^{p-2}
 +\rho^{N-1}
 \left((r-1)U^{r-2}-\lambda(q-1)U^{q-2}\right).
\end{aligned}
\]
Using\eqref{ad3-7} and \eqref{ad3-8}, we obtain 
\begin{equation}\label{A-2}
 \QQ(\varphi,\psi)
 =\int_0^R(Pf'z'+\mathcal V_\ell fz)\,d\rho\hbox{ and }
 (\varphi,\psi)_{\mathcal K}
 =\int_0^R\omega fz\,d\rho.
\end{equation}
Thus \eqref{adA-eigen} becomes
\[
 \int_0^R(Pf'z'+\mathcal V_\ell fz)\,d\rho
 =\alpha\int_0^R\omega fz\,d\rho,
 \qquad\text{for every }z\in\mathcal H_\ell.
\]

Conversely, suppose that \(f\in\mathcal H_\ell\) is an eigenfunction
of \eqref{A-4} with eigenvalue \(\alpha\).
For any \(\psi\in H\), set
\[
 z_{\ell,m}(\rho)
 :=\int_{\mathbb S^{N-1}}
 \psi(\rho\vartheta)Y_{\ell,m}(\vartheta)\,d\vartheta.
\]
By Step 1, \(fY_{\ell,m}\in H\) and
\(z_{\ell,m}\in\mathcal H_\ell\).
Arguing as in \eqref{A-2}, we obtain
\begin{equation}\label{A-projection}
\begin{aligned}
 \QQ(fY_{\ell,m},\psi)
 &=\int_0^R(Pf'z_{\ell,m}'+\mathcal V_\ell fz_{\ell,m})\,d\rho,\\
 (fY_{\ell,m},\psi)_{\mathcal K}
 &=\int_0^R\omega fz_{\ell,m}\,d\rho.
\end{aligned}
\end{equation}
Taking \(z_{\ell,m}\) as a test function in \eqref{A-4}, we obtain
\[
 \QQ(fY_{\ell,m},\psi)
 =\alpha(fY_{\ell,m},\psi)_{\mathcal K}
 \qquad\text{for every }\psi\in H.
\]
Hence, by the definition of \(\mathcal L\),
\[
 fY_{\ell,m}\in D(\mathcal L),\qquad
 \mathcal L(fY_{\ell,m})=\alpha fY_{\ell,m}.
\]
The proof is completed.
\end{proof}
%--------------------------------------------------------------------------------------------
By Lemma \ref{le:eigenfunction-correspondence},  every nonzero sphercial harmonic coefficient $f_{\ell,m}$ is an eigenfunction of \eqref{A-4}  with the
same eigenvalue. In particular, taking $z\in C_c^\infty(0,R)$ in \eqref{A-4}, we obtain 
\begin{equation}\label{A-3}
 -(Pf')'+\mathcal V_\ell f=\alpha\omega f
 \qquad\text{in }\mathcal D'(0,R).
\end{equation}
Since $P>0$ and $P$, $\mathcal V_\ell$, and $\omega$ are smooth on $(0,R)$,
local regularity gives $f\in C^2(0,R)$.
Hence \eqref{A-3} holds pointwise on $(0,R)$.

Therefore, by Lemma \ref{le:eigenfunction-correspondence}, the eigenvalue problem for \(\mathcal L\) reduces to the study of the one-dimensional  eigenvalue problems in \eqref{A-4},  where  \(P\) and \(\omega\) are smooth and positive on \((0,R)\), but may degenerate or become unbounded near the endpoints. In the following, we establish an appropriate Sturm--Liouville theory by adapting the arguments of \cite[Lemma~6.4]{FN}.
\begin{lemma}[Sturm--Liouville theory]\label{leA-2}
For each fixed \(\ell\geq0\), problem \eqref{A-4} has the following properties:
\begin{enumerate}[label=\textup{(\roman*)}]
\item Every eigenvalue is simple, and the eigenvalues can therefore be arranged in increasing order as
\[
\alpha_{\ell,1}<\alpha_{\ell,2}<\cdots
\to+\infty.
\]

\item An eigenfunction corresponding to \(\alpha_{\ell,n}\) has exactly \(n-1\) zeros in \((0,R)\), all of which are simple.
\end{enumerate}
\end{lemma}

For each fixed \(\ell\), every eigenvalue of \eqref{A-4}  is also an eigenvalue of \(\mathcal L\). By Lemma~\ref{leA-1}, each such eigenvalue has finite multiplicity, and the eigenvalues have no finite accumulation point.  To further prove Lemma \ref{leA-2},   we introduce the  weighted Wronskian
\[
 \mathcal W(\rho)
 :=P(\rho)\bigl(f(\rho)g'(\rho)-f'(\rho)g(\rho)\bigr),
 \qquad 0<\rho<R.
\]
\begin{lemma}\label{leA-3}
Let \(f\) and \(g\) be eigenfunctions of \eqref{A-4} corresponding to the same \(\nu_\ell\), with eigenvalues \(\alpha\) and \(\widetilde\alpha\), respectively. Then \(\mathcal W\) extends to an absolutely continuous function on \([0,R]\) and satisfies
\[
\mathcal W'=(\alpha-\widetilde\alpha)\omega fg,
\qquad
\mathcal W(0)=\mathcal W(R)=0.
\]
\end{lemma}
\begin{proof}
Let \(f\) and \(g\) be eigenfunctions corresponding to \(\alpha\) and \(\widetilde\alpha\), respectively. Set
\[
\mathcal W=P(fg'-f'g).
\]
By \eqref{A-3}, we have
\begin{equation}\label{A-5}
\mathcal W'
=f(Pg')'-g(Pf')'
=(\alpha-\widetilde\alpha)\omega fg, \hbox{ on }0<\rho<R.
\end{equation}
Moreover, by H\"older's  inequality,
\[
\begin{aligned}
\int_0^R|\mathcal W'|\,d\rho
\leq |\alpha-\widetilde\alpha|
\left(\int_0^R\omega f^2\,d\rho\right)^{1/2}\left(\int_0^R\omega g^2\,d\rho\right)^{1/2}
<\infty.
\end{aligned}
\]
Thus, both limits \(\mathcal W(0^+)\) and \(\mathcal W(R^-)\) exist and are finite.

Next, let \(\chi\in C^\infty([0,R])\) be constant near each endpoint. Since
\[
(\chi f)'=\chi f'+\chi'f
\]
and $\operatorname{supp}\chi'$ compactly contained in $(0,R)$, we have \(\chi f,\chi g\in\mathcal H_\ell\).
Testing the eigenvalue equations for \(f\) and \(g\) with \(\chi g\) and \(\chi f\), respectively, and subtracting the resulting identities, we obtain
\[
\begin{aligned}
\int_0^R\mathcal W'\chi\,d\rho=(\alpha-\widetilde\alpha)
\int_0^R\chi\omega fg\,d\rho
=\int_0^R P\chi'(f'g-g'f)\,d\rho=-\int_0^R\chi'\mathcal W\,d\rho.
\end{aligned}
\]
Thus
\[
\int_0^R(\chi\mathcal W)'\,d\rho=0.
\]
Since \(\mathcal W\) has finite limits at both endpoints, it follows that
\[
\chi(R)\mathcal W(R^-)-\chi(0)\mathcal W(0^+)=0.
\]
Choosing \(\chi\) such that \((\chi(0),\chi(R))=(1,0)\) and then \((0,1)\), we conclude that
\[
\mathcal W(0^+)=\mathcal W(R^-)=0.
\]
\end{proof}

\begin{proof}[Proof of Lemma~\ref{leA-2}]
\emph{Proof of (i).}
Let \(f\) and \(g\) correspond to the same eigenvalue. By \eqref{A-5}, the corresponding weighted Wronskian satisfies
\[
\mathcal W'=0,\qquad \mathcal W(0^+)=0.
\]
Hence, \(\mathcal W\equiv0\). Choose \(\rho_0\in(0,R)\) such that \(g(\rho_0)\neq0\), and set
\[
b=\frac{f(\rho_0)}{g(\rho_0)}.
\]
Then it yields from $\mathcal W(\rho_0)=0$ that 
\[
(f-bg)(\rho_0)=0,\qquad
(f-bg)'(\rho_0)=0.
\]
Since $f-bg$ is a solution to \eqref{A-3},  by the uniqueness, we obtain \(f=bg\) on \((0,R)\).  

\smallskip

\noindent\emph{Proof of (ii).}
By the standard nodal-domain argument (see, for instance, \cite[Chapter~VI, Section~6]{CourantHilbert}), $f_n$ has at most $n-1$ zeros in $(0,R)$. In particular, the first eigenfunction has no interior zeros
and may be chosen strictly positive on $(0,R)$.

We now show that \(f_n\) has at least \(n-1\) zeros, which completes the proof.  Let $f,g$ be eigenfunctions associated with
$\alpha<\widetilde\alpha$, respectively, and let $(a,b)$ be a nodal
interval of $f$. By the uniqueness of solutions to \eqref{A-3}, it follows that every zero of a nontrivial eigenfunction is simple, that is $f'(\rho_0)\neq0$ if $f(\rho_0)=0$. Indeed, if there exists $\rho_0>0$ such that
\[
f(\rho_0)=f'(\rho_0)=0,
\]
then $f=0$, a contradiction.

 Set $\mathcal W=P(fg'-f'g)$.
If $g$ has no zero on $(a,b)$, we may assume $f,g>0$ on $(a,b)$.
If $0<a<b<R$, then 
\[
\begin{array}{ll}
 f(a)=0,\quad f'(a)>0,\quad g(a)\ge0,
 &\mathcal W(a)=-P(a)f'(a)g(a)\le0,\\
f(b)=0,\quad f'(b)<0,\quad g(b)\ge0,
 &\mathcal W(b)=-P(b)f'(b)g(b)\ge0.
\end{array}
\]
If $a=0$ or $b=R$, using Lemma \ref{leA-3},  we obtain 
\[
 0\le\mathcal W(b)-\mathcal W(a)
 =(\alpha-\widetilde\alpha)\int_a^b\omega fg\,d\rho<0,
\]
a contradiction. Hence every nodal interval of $f$ contains a zero of $g$.
Since \(f_1\) has no zeros, an induction argument based on comparing consecutive eigenfunctions shows that \(f_n\) has at least \(n-1\) zeros.
\end{proof}

To determine the negative eigenspace and the kernel of \(\mathcal L\),
we construct three explicit eigenfunctions \(f_-,f_+\) and \(g\).
By counting their zeros and applying Lemma~\ref{leA-2}, we show
that \(f_-\) and \(f_+\) correspond to the first and second
eigenvalues of \eqref{A-4} for \(\ell=0\), respectively, and
that \(g\) corresponds to the first eigenvalue for \(\ell=1\).
We first establish two identities for \(a_U\), \(R\) and \(\lambda\)
needed in the computations below.
\begin{lemma}\label{le:profile-coefficients}
The constants \(a_U\), \(R\), and \(\lambda\) satisfy
\begin{equation}\label{A-1}
\begin{gathered}
 \frac{(a_U\beta k)^{p-1}}{R^p}(\beta-1)(p-1)k=a_U^{r-1},\\
 \lambda=\frac{(a_U\beta k)^{p-1}}{R^p}
 \bigl[N+(\beta-1)(p-1)k\bigr]a_U^{1-q}.
\end{gathered}
\end{equation}
\end{lemma}

\begin{proof}
Denoting  $a=(\beta-1)(p-1)$ and $t=(\rho/R)^k$, then  it yields from  $(k-1)(p-1)=1$ that 
\[
|U'|^{p-2}U'=-\frac{(a_U\beta k)^{p-1}}{R^p}\rho(1-t)^a.
\]
Therefore
\[
\begin{aligned}
 -\Delta_pU
 &=-\rho^{1-N}\bigl(\rho^{N-1}|U'|^{p-2}U'\bigr)'\\
 &=\frac{(a_U\beta k)^{p-1}}{R^p}
   \bigl[N(1-t)^a-ak t(1-t)^{a-1}\bigr]\\
 &=\frac{(a_U\beta k)^{p-1}}{R^p}
   \bigl[(N+ak)(1-t)^a-ak(1-t)^{a-1}\bigr].
\end{aligned}
\]
By the definitions of $\beta,r,q$,
\[
 a=\frac{s}{p-1-s}\cdot(p-1)=\beta(q-1),\qquad a-1=\frac{ps-(p-1)}{p-1-s}=\beta(r-1).
\]
Consequently,
\[
 -\Delta_pU=\frac{(a_U\beta k)^{p-1}}{R^p}
 \bigl[(N+ak)a_U^{1-q}U^{q-1}-aka_U^{1-r}U^{r-1}\bigr],
\]
 which, together with \eqref{adA-1}, implies that 
\[
 \left[\frac{(a_U\beta k)^{p-1}}{R^p}(N+ak)a_U^{1-q}-\lambda\right]U^{q-r}
 +1-\frac{(a_U\beta k)^{p-1}}{R^p}aka_U^{1-r}=0.
\]
Since $q>r$ and $U$ is strictly decreasing on $(0,R)$, we obtain 
\[
\frac{(a_U\beta k)^{p-1}}{R^p}(N+ak)a_U^{1-q}-\lambda=0\hbox{ and }1-\frac{(a_U\beta k)^{p-1}}{R^p}aka_U^{1-r}=0,
\]
which yields \eqref{A-1}. 
\end{proof}

Now, define the radial functions
\[
 f_-=\frac1{a_U}\left(U-\frac{\rho U'}{\beta k}\right),
 \qquad
 f_+=\frac1{a_Uk}\left(NU+r\rho U'\right),
 \qquad
 g=-U'.
\]
Setting $t=(\rho/R)^k$ and using $r\beta=p(\beta-1)$, we obtain
\[
 f_-=(1-t)^{\beta-1},
 \qquad
 f_+=(1-t)^{\beta-1}
 \left[\frac Nk-\left(\frac Nk+p(\beta-1)\right)t\right].
\]
and 
\[
 g
 =\frac{a_U\beta k}{R}t^{\frac{k-1}{k}}
 \left(1-t\right)^{\beta-1}.
\]
Then we have the following. 
\begin{lemma}\label{le:explicit-eigenfunctions}
The functions \(f_-\) and \(f_+\) belong to \(\mathcal H_0\), while \(g\) belongs to \(\mathcal H_1\).  Moreover, for every $z\in\mathcal H_0$,
\[
 \int_0^R
 \left(Pf_-'z'+\mathcal V_0f_-z\right)\,d\rho
 =-\eta(\beta-1)\int_0^R\omega f_-z\,d\rho
\]
and
\[
 \int_0^R
 \left(Pf_+'z'+\mathcal V_0f_+z\right)\,d\rho
 =\eta\left[\frac Nk+(p-1)(\beta-1)\right]
 \int_0^R\omega f_+z\,d\rho.
\]
For every $z\in\mathcal H_1$,
\[
 \int_0^R
 \left(Pg'z'+\mathcal V_1gz\right)\,d\rho=0.
\]
Thus $f_-$ and $f_+$ are eigenfunctions of \eqref{A-4}
for $\ell=0$, with eigenvalues
\[
 -\eta(\beta-1)
 \quad\text{and}\quad
 \eta\left[\frac Nk+(p-1)(\beta-1)\right],
\]
respectively, and $g$ is an eigenfunction for $\ell=1$
with eigenvalue zero.
\end{lemma}
\begin{proof} 
The proof is divided into three steps.

\textbf{Step 1.} We first derive the differential equations satisfied by
$f_-$, $f_+$, and $g$.

Set \(t=(\rho/R)^k\) and define
\[
\mathcal D_\ell f=-(Pf')'+\mathcal V_\ell f.
\]
By \eqref{A-1}, we have
\[
\frac{\mathcal V_0}{\omega}
=\eta(\beta-1)\left[
\frac{(p-1)(\beta-1)-1}{1-t}
-\frac Nk-(p-1)(\beta-1)
\right],
\]
where
 $\eta=R^{-p} a_U^{2-q}(p-1)k^2(a_U\beta k)^{p-2}>0$. Moreover
\[
\frac{f_-'}{f_-}
=-\frac{(\beta-1)k\rho^{k-1}}{R^k(1-t)}.
\]
Since $\beta(q-2)=(p-2)(\beta-1)-1$, we have
\[
 \omega
 =a_U^{q-2}\rho^{N-1}(1-t)^{(p-2)(\beta-1)-1},
 \qquad
 \omega f_-
 =a_U^{q-2}\rho^{N-1}(1-t)^{(p-1)(\beta-1)-1}.
\]
A direct computation gives
\[
\frac{(Pf_-')'}{\omega f_-}=\frac{(-P\frac{(\beta-1)k\rho^{k-1}}{R^k(1-t)}f_-)'}{\omega f_-}
=\eta(\beta-1)\left[
-\frac Nk+
\frac{((p-1)(\beta-1)-1)t}{1-t}
\right].
\]
It follows that
\[
\begin{aligned}
\frac{\mathcal D_0f_-}{\omega f_-}
&=\frac{\mathcal V_0}{\omega}
-\frac{(Pf_-')'}{\omega f_-}\\
&=\eta(\beta-1)\left[
\frac{(p-1)(\beta-1)-1}{1-t}
-(p-1)(\beta-1)
-\frac{((p-1)(\beta-1)-1)t}{1-t}
\right]\\
&=-\eta(\beta-1).
\end{aligned}
\]
Therefore,
\begin{equation}\label{adA-8}
-(Pf_-')'+\mathcal V_0f_-
=-\eta(\beta-1)\omega f_-, \hbox{ on }(0,R).
\end{equation}

Next, we consider \(tf_-\). Since
\[
\mathcal D_0(tf_-)
=t\mathcal D_0f_--(Pt')'f_--2Pt'f_-',
\]
where
\[
\frac{(Pt')'}{\omega}
=\eta\left[
\frac Nk(1-t)-(p-2)(\beta-1)t
\right]\hbox{ and }
\frac{2Pt'f_-'}{\omega f_-}=-2\eta(\beta-1)t.
\]
Using these identities together with the formula for \(\mathcal D_0f_-\), we obtain
\begin{equation}\label{A-12}
\begin{aligned}
\mathcal D_0(tf_-)
&=\eta\omega f_-
\left[
-\frac Nk+
\left(\frac Nk+(p-1)(\beta-1)\right)t
\right].
\end{aligned}
\end{equation}
Recalling 
\[
f_+=\frac Nk f_-
-\left[\frac Nk+p(\beta-1)\right]tf_-,
\]
we deduce  from \eqref{A-12}  that
\begin{equation}\label{A-13}
-(Pf_+')'+\mathcal V_0f_+
=\eta\left[\frac Nk+(p-1)(\beta-1)\right]\omega f_+, \hbox{ on }(0,R)
.\end{equation}

Finally, we consider the third function \(g=U'\). Differentiating the equation
\[
-(|U'|^{p-2}U')'
-\frac{N-1}{\rho}|U'|^{p-2}U'
+U^{r-1}=\lambda U^{q-1}
\]
on \((0,R)\), we obtain
\[
\begin{aligned}
&-\big((p-1)|U'|^{p-2}U''\big)'
-\frac{N-1}{\rho}(p-1)|U'|^{p-2}U''\\
&\quad+
\left[
\frac{N-1}{\rho^2}|U'|^{p-2}
+(r-1)U^{r-2}
-\lambda(q-1)U^{q-2}
\right]U'=0.
\end{aligned}
\]
Multiplying the equation by $\rho^{N-1}$ and recalling that
$P=(p-1)\rho^{N-1}|U'|^{p-2}$ and $\nu_1=N-1$, we obtain
\[
 -(PU'')'+\mathcal V_1U'=0.
\]
Since $g=-U'$, it follows that
\begin{equation}\label{adA-9}
-(Pg')'+\mathcal V_1g=0
 \qquad\text{on }(0,R).
\end{equation}

\textbf{Step 2. }We then verify that
$f_-,f_+\in\mathcal H_0$ and $g\in\mathcal H_1$. Near \(\rho=0\), we have
\[
f_\pm=O(1),\qquad f_\pm'=O(\rho^{k-1}),
\]
and
\[
g=O(\rho^{k-1}),\qquad
g'=O(\rho^{k-2}),\qquad V=O(1).
\]
It follows that
\begin{equation}\label{adA-14}
\begin{aligned}
\rho^{N-1}(W|f_\pm'|^2+Vf_\pm^2)
&=O(\rho^{N+k-1}+\rho^{N-1}),\\
\rho^{N-1}\left[
W\left(|g'|^2+\frac{\nu_1}{\rho^2}g^2\right)
+Vg^2\right]
&=O(\rho^{N+k-3}+\rho^{N+2k-3}).
\end{aligned}
\end{equation}
Thus, the corresponding  integrands are integrable near \(\rho=0\).

Next, near \(\rho=R\), for \(f=f_-,f_+,g\), we have
\[
|f|=O((R-\rho)^{\beta-1}),
\qquad
|f'|=O((R-\rho)^{\beta-2}).
\]
Using
\[
\beta(r-2)=(p-2)(\beta-1)-2,
\]
we obtain
\begin{equation}\label{adA-12}
\rho^{N-1}(W|f'|^2+Vf^2)
=O((R-\rho)^{p(\beta-1)-2}),
\end{equation}
and
\begin{equation}\label{adA-13}
\rho^{N-3}Wf^2
=O((R-\rho)^{p(\beta-1)}).
\end{equation}

Recall that $\frac{p-1}{p}<s<p-1$.
By the definition of \(\beta\), this gives
\[
\beta-1=\frac{s}{p-1-s}>\frac1{p-1}.
\]
In particular,
\[
(p-1)(\beta-1)>1,
\qquad
p(\beta-1)>1.
\]
Hence, both  integrands in \eqref{adA-12} and \eqref{adA-13} are integrable near \(\rho=R\).

Combining the estimates at both endpoints, we conclude that
\[
f_-,f_+\in\mathcal H_0,
\qquad
g\in\mathcal H_1.
\]

\textbf{Step 3. }We now use \eqref{adA-8}, \eqref{A-13}, and \eqref{adA-9} to show that \(f_-\), \(f_+\), and \(g\) satisfy the eigenvalue problem \eqref{A-4}. 

For any \(z\in\mathcal H_\ell\) and \(\rho\in(0,R)\), we obtain from H\"older's  inequality that
\[
|z(\rho)|\leq |z(R/2)|
+\left(\int_0^R P|z'|^2\,d\tau\right)^{1/2}
\left(\int_{R/2}^{\rho} P^{-1}\,d\tau\right)^{1/2}.
\]
Since
\[
P(\rho)=O(\rho^{N+1-k})
\text{ near }\rho=0,
\]
 it follows that
\begin{equation}\label{A-9}
|z(\rho)|\leq C_z
\begin{cases}
\rho^{(k-N)/2},&k<N,\\
1+|\log(\rho/R)|^{1/2},&k=N,\\
1,&k>N,
\end{cases}
\end{equation}
as $\rho\to0$.
Similarly, near  $\rho=R$
\begin{equation}\label{adA-11}
P(\rho)=O((R-\rho)^{(p-2)(\beta-1)}).
\end{equation}
Setting \(d=(p-2)(\beta-1)\), we obtain
\begin{equation}\label{A-10}
|z(\rho)|\leq C_z
\begin{cases}
(R-\rho)^{(1-d)/2},&d>1,\\
1+|\log((R-\rho)/R)|^{1/2},&d=1,\\
1,&d<1,
\end{cases}
\end{equation}
as $\rho\to R$.

For any $\delta$,  integrating  \eqref{adA-8}, \eqref{A-13} and \eqref{adA-9}  on \((\delta,R-\delta)\), we obtain  
\[
\begin{aligned}
&\int_\delta^{R-\delta}
(Pf'z'+\mathcal V_\ell fz)\,d\rho=\alpha\int_\delta^{R-\delta}
\omega fz\,d\rho
+Pf'z\Big|^{R-\delta}_\delta,
\end{aligned}
\]
where $f=f_-$, $f_+$, $g$, with the corresponding values of $\ell$ and $\alpha$. The integrals converge absolutely as \(\delta\to0\).  It remains to show that the boundary terms vanish as \(\delta\to0\).

 Near \(\rho=0\), we have
\[
Pf_\pm'=O(\rho^N),
\qquad
Pg'=O(\rho^{N-1}).
\]
In view of \eqref{A-9} and
\[
N-1+\frac{k-N}{2}
=\frac{N+k-2}{2}>0,
\]
we obtain
\[
\lim_{\rho\to 0}Pf_\pm'z
=\lim_{\rho\to 0}Pg'z=0
\]
for \(z\in\mathcal H_0\) and \(z\in\mathcal H_1\), respectively. 

Near \(\rho=R\), we have for $f=f_-,f_+,g$
\[
Pf'=O((R-\rho)^{(p-1)(\beta-1)-1}).
\]
By the assumption on \(s\), $(p-1)(\beta-1)-1>0$. Moreover, if \(d>1\), 
\[
\begin{aligned}
 (p-1)(\beta-1)-1+\frac{1-d}{2}=\frac{p(\beta-1)-1}{2}>0.
\end{aligned}
\]
Thus,
\[
\lim_{\rho\to R}Pf'z=0.
\]

Consequently,
\begin{equation}\label{A-11}
\lim_{\rho\to 0}Pf'z
=\lim_{\rho\to R}Pf'z=0.
\end{equation}
 By \eqref{A-11}, the boundary term tends to zero. Therefore,
\[
\int_0^R(Pf'z'+\mathcal V_\ell fz)\,d\rho
=\alpha\int_0^R\omega fz\,d\rho.
\]

Thus, for  \(\ell=0\), \(f_-\) and \(f_+\) are eigenfunctions of \eqref{A-4} corresponding to eigenvalues \(-\eta(\beta-1)\) and \(\eta[N/k+(p-1)(\beta-1)]\), respectively. Similarly, \(g\) is a radial eigenfunction for \(\ell=1\) with eigenvalue zero. 
\end{proof}
By Lemma \ref{le:eigenfunction-correspondence}, the corresponding functions
\[
 f_-Y_{0,1},\qquad f_+Y_{0,1},\qquad
 gY_{1,m}, ~~1\leq m\leq N
\]
belong to $D(\mathcal L)$ and are eigenfunctions of $\mathcal L$
with eigenvalues
\[
 -\eta(\beta-1),\qquad
 \eta\left[\frac Nk+(p-1)(\beta-1)\right],\qquad
 0,
\]
respectively.
We now use Lemma~\ref{leA-2} to show that these are precisely
the first two eigenvalues of \eqref{A-4} for \(\ell=0\) and the
first eigenvalue for \(\ell=1\). We then prove by comparison
that all eigenvalues for \(\ell\geq2\) are positive.
Together with Lemma~\ref{le:eigenfunction-correspondence},
these results yield the following characterization of the
negative eigenspace and the kernel of \(\mathcal L\).
\begin{theorem}\label{the:sl-low}
The operator $\mathcal L$ has exactly one negative eigenvalue, which
is simple, and
\[
 \ker\mathcal L
 =\operatorname{span}\{\partial_1U,\ldots,\partial_NU\}.
\]
\end{theorem}
\begin{proof}
 For  $\ell=0$ and $\ell=1$. The function \(f_-\) is positive on \((0,R)\), whereas \(f_+\) has exactly one zero, given by
\[
\rho_*=R\left(\frac{N/k}{N/k+p(\beta-1)}\right)^{1/k}\in(0,R).
\]
By Lemma~\ref{leA-2} \textup{(ii)}, their eigenvalues are therefore the first and second eigenvalues of \eqref{A-4} with \(\ell=0\), respectively. 
\[
\alpha_{0,1}=-\eta(\beta-1)<0,
\qquad
\alpha_{0,2}=\eta\left[\frac Nk+(p-1)(\beta-1)\right]>0.
\]
Thus, for \(\ell=0\), problem \eqref{A-4} has exactly one negative
eigenvalue and no zero eigenvalue. By Lemma~\ref{leA-2} \textup{(i)},
the eigenspace corresponding to \(\alpha_{0,1}\) is spanned by \(f_-\).

For \(\ell=1\), since \(g=-U'>0\) on \((0,R)\), Lemma~\ref{leA-2}
gives
\[
 \alpha_{1,1}=0<\alpha_{1,2}.
\]
Moreover, the simplicity of \(\alpha_{1,1}\) implies that the
corresponding eigenspace is spanned by \(g\).

For \(\ell\geq2\), since \(\nu_\ell>\nu_1>0\), the spaces \(\mathcal H_\ell\) and \(\mathcal H_1\) coincide, with equivalent norms. Let \(f>0\) be a first eigenfunction of \eqref{A-4} with \(\ell\). Since \(f,g\in\mathcal H_1=\mathcal H_\ell\), we can test the equation for \(f\) with \(g\) and the equation for \(g\) with \(f\). Subtracting the two identities, we obtain
\[
\begin{aligned}
\alpha_{\ell,1}\int_0^R\omega fg\,d\rho
&=\int_0^R(\mathcal V_\ell-\mathcal V_1)fg\,d\rho\\
&=(\nu_\ell-\nu_1)
\int_0^R\rho^{N-3}|U'|^{p-2}fg\,d\rho>0.
\end{aligned}
\]
Both integrals are finite  and positive, since \(f,g\in\mathcal H_1\) and \(f,g>0\). Hence \(\alpha_{\ell,1}>0\), and all eigenvalues corresponding to \(\ell\geq2\) are positive.

Now, let \(\mathcal L\varphi=\alpha\varphi\) with $\varphi=\sum\limits_{\ell,m}f_{\ell,m}Y_{\ell,m}$ and \(\alpha\leq0\). Then the  coefficient \(f_{\ell,m}\) satisfies \eqref{A-4}  with eigenvalue \(\alpha\). The preceding results then give
\[
\begin{array}{ll}
\hbox{If  } \alpha<0:&
f_{\ell,m}=0\hbox{ for $\ell\geq1$, and } f_{0,1}\in\operatorname{span}\{f_-\},\\[2pt]
\hbox{If  }\alpha=0:&
f_{\ell,m}=0\hbox{ for $\ell\neq1$, and } f_{1,m}\in\operatorname{span}\{g\}.
\end{array}
\]
Thus if  \(\alpha<0\), then 
\[
\alpha=-\eta(\beta-1),
\qquad
\varphi\in\operatorname{span}\{f_-Y_{0,1}\}.
\]
That is, \(-\eta(\beta-1)\) is the only negative eigenvalue of \(\mathcal L\), and its eigenspace is one-dimensional. If \(\alpha=0\), only the coefficients with \(\ell=1\) can be nonzero. Since
\[
Y_{1,i}(\vartheta)
=\left(\frac{N}{|\mathbb S^{N-1}|}\right)^{1/2}
\vartheta_i,
\qquad 1\leq i\leq N,
\]
and  \(\partial_iU=-g\vartheta_i\), we obtain
\[
\begin{aligned}
\ker\mathcal L
&\subseteq \operatorname{span}\{gY_{1,i}:1\leq i\leq N\}=\operatorname{span}\{\partial_1U,\ldots,\partial_NU\}.
\end{aligned}
\]
The reverse inclusions follow from the explicit eigenfunctions verified above.  This completes the proof.
\end{proof}

In the following, we prove the identity in Lemma~\ref{le3-15}.
\begin{proof}[Proof of Lemma~\ref{le3-15}]
For $t>0$, set $U_t(x)=tU(t^{(r-p)/p}x)$. Since
$p-1+p(r-p)/p=r-1$, the equation for $U$ gives
\[
\begin{aligned}
 -\Delta_p U_t(x)+U_t(x)^{r-1}
 &=t^{r-1}(-\Delta_p U+U^{r-1})(t^{(r-p)/p}x)=\lambda t^{r-q}U_t(x)^{q-1}.
\end{aligned}
\]
On every compact annulus in $\Omega\setminus\{0\}$, both $U_t$ and
$|\nabla U_t|$ are bounded away from zero for $t$ sufficiently close
to $1$. We may therefore differentiate the equation there at $t=1$.
Since
\[
 \left.\frac{\partial U_t}{\partial t}\right|_{t=1}
 =U+\frac{r-p}{p}x\cdot\nabla U=S,
\]
we obtain, for $0<|x|<R$,
\begin{equation}\label{addAA}
\begin{aligned}
 &-\operatorname{div}\!\left(
 |\nabla U|^{p-2}\nabla S
 +(p-2)|\nabla U|^{p-4}(\nabla U\cdot\nabla S)\nabla U
 \right)\\
 &+\big[(r-1)U^{r-2}-\lambda(q-1)U^{q-2}\big]S
 =-\lambda(q-r)U^{q-1}.
\end{aligned}
\end{equation}

To obtain the identity for all test functions in $H$, recall that
the radial extensions of $f_-$ and $f_+$ belong to $D(\mathcal L)$
by Lemmas~\ref{le:explicit-eigenfunctions}
and~\ref{le:eigenfunction-correspondence}. Since
\[
 a_U f_-=U-\frac{\rho U'}{\beta k},
 \qquad a_U k f_+=NU+r\rho U',
\]
and $r+N/(\beta k)>0$, we have
\[
 S\in\operatorname{span}\{U,\rho U'\}
 =\operatorname{span}\{f_-,f_+\}\subset D(\mathcal L)\subset H.
\]
Since $S\in D(\mathcal L)$, by the definition of $\mathcal L$, there exists $g\in \mathcal K$ such that
\[
 \QQ(S,\varphi)=\int_\Omega U^{q-2}g\varphi\,dx,
 \qquad\text{for every }\varphi\in H.
\]
To identify $g$, it suffices to test \eqref{addAA} against
$\varphi\in C_c^\infty(\Omega\setminus\{0\})$. Integration by parts gives
\[
 \QQ(S,\varphi)=-\lambda(q-r)\int_\Omega U^{q-1}\varphi\,dx.
\]
Comparing the two identities, we obtain
\[
g=-\lambda(q-r)U
\]
almost everywhere in $\Omega$. Thus, we conclude that
\[
 \QQ(S,\varphi)
 =-\lambda(q-r)\int_\Omega U^{q-1}\varphi\,dx
 =-\lambda(q-r)m(\varphi),
 \qquad\text{for every }\varphi\in H.
\]
Finally,  \(U^q\in C^1(\overline\Omega)\) and the boundary condition \(U=0\) on \(\partial\Omega\) imply
\[
\begin{aligned}
m(S)
&=\int_\Omega U^q\,dx
+\frac{r-p}{pq}\int_\Omega x\cdot\nabla(U^q)\,dx\\
&=1+\frac{N(p-r)}{pq}>0.
\end{aligned}
\]
Consequently
\[
\mathcal Q[S]=-\lambda(q-r)m(S)<0.
\]
\end{proof}


\begin{thebibliography}{99}
\bibitem{Agueh08} M. Agueh,
Sharp Gagliardo--Nirenberg inequalities via $p$-Laplacian type equations,
\textit{Nonlinear Differ. Equ. Appl.}, 15 (2008), 457--472.

\bibitem{BE}
G.~Bianchi and H.~Egnell,
A note on the Sobolev inequality,
\textit{J. Funct. Anal.}, 100 (1991), 18--24.

\bibitem{BDNS25}
M.~Bonforte, J.~Dolbeault, B.~Nazaret and N.~Simonov,
Stability in Gagliardo--Nirenberg--Sobolev inequalities: Flows, regularity and the entropy method,
\textit{Mem. Amer. Math. Soc.}, 308 (2025),  viii+166 pp.

\bibitem{BV04}
S.~Boyd and L.~Vandenberghe,
\emph{Convex Optimization},
Cambridge University Press, Cambridge, 2004.

\bibitem{CKN84}
L.~Caffarelli, R.~Kohn and L.~Nirenberg,
First order interpolation inequalities with weights,
\textit{Compositio Math.}, 53 (1984), 259--275.

\bibitem{CF13}
E.~A.~Carlen and A.~Figalli,
Stability for a GNS inequality and the log-HLS inequality, with application to the critical mass Keller--Segel equation,
\textit{Duke Math. J.}, 162 (2013), 579--625.

\bibitem{CFLL24}
C.~Cazacu, J.~Flynn, N.~Lam and G.~Lu,
Caffarelli--Kohn--Nirenberg identities, inequalities and their stabilities,
\textit{J. Math. Pures Appl.}, 182 (2024), 253--284.

\bibitem{CFMP09}
A.~Cianchi, N.~Fusco, F.~Maggi and A.~Pratelli,
The sharp Sobolev inequality in quantitative form,
\textit{J. Eur. Math. Soc.}, 11 (2009), 1105--1139.

\bibitem{CL12}
M.~Cicalese and G.~P.~Leonardi,
A selection principle for the sharp quantitative isoperimetric inequality,
\textit{Arch. Ration. Mech. Anal.}, 206 (2012), 617--643.

\bibitem{CourantHilbert}
R.~Courant and D.~Hilbert,
\emph{Methods of Mathematical Physics}, Vol.~I,
Wiley Classics Library, John Wiley \& Sons, New York, 1989.

\bibitem{DPD02} M. Del Pino and J. Dolbeault,
Best constants for Gagliardo--Nirenberg inequalities and applications to nonlinear diffusions,
\textit{J. Math. Pures Appl.}, 81 (2002), 847--875.

\bibitem{DPD03} M. Del Pino and J. Dolbeault,
The optimal Euclidean $L^p$-Sobolev logarithmic inequality,
\textit{J. Funct. Anal.}, 197 (2003), 151--161.

\bibitem{DTHS}
S.~Deng and X.~Tian,
On the stability of the Hardy--Sobolev inequality involving $p$-Laplace,
\textit{Nonlinearity}, 38 (2025), Paper No.~085016.
%\href{https://doi.org/10.1088/1361-6544/adfa5f}{doi:10.1088/1361-6544/adfa5f}.

\bibitem{DTCKN}
S.~Deng and X.~Tian,
Caffarelli--Kohn--Nirenberg-type inequalities related to
weighted \(p\)-Laplace equations,
\textit{J. Funct. Anal.}, 288 (2025),  Paper No.~110867.

\bibitem{DT13}
J.~Dolbeault and G.~Toscani,
Improved interpolation inequalities, relative entropy andfast diffusion equations,
\textit{Ann. Inst. H. Poincar\'e C Anal. Non Lin\'eaire}, 30 (2013),  917--934.

\bibitem{DT16}
J.~Dolbeault and G.~Toscani,
Stability results for logarithmic Sobolev andGagliardo--Nirenberg inequalities,
\textit{Int. Math. Res. Not. IMRN}, 2016 (2016), 473--498.

\bibitem{FMP10}
A.~Figalli, F.~Maggi and A.~Pratelli,
A mass transportation approach to quantitative isoperimetric inequalities,
\textit{Invent. Math.}, 182 (2010), 167--211.

\bibitem{FJ17}
A.~Figalli and D.~Jerison,
Quantitative stability for the Brunn--Minkowski inequality,
\textit{Adv. Math.}, 314 (2017), 1--47.

\bibitem{FN} A. Figalli and R. Neumayer,
Gradient stability for the Sobolev inequality: the case $p\geq2$,
\textit{J. Eur. Math. Soc.}, 21 (2019), 319--354.

\bibitem{FZ} A. Figalli and Y. Ru-Ya Zhang,
Sharp gradient stability for the Sobolev inequality,
\textit{Duke Math. J.}, 171 (2022), 2407--2459.

\bibitem{FHT}
A.~Figalli, P.~van Hintum and M.~Tiba,
\textnormal{Sharp quantitative stability of the Brunn--Minkowski inequality},
\href{https://arxiv.org/abs/2310.20643}{arXiv:2310.20643} (2023).

\bibitem{FP24}
R.~L.~Frank and J.~W.~Peteranderl,
Degenerate stability of the Caffarelli--Kohn--Nirenberg inequality along the Felli--Schneider curve,
\textit{Calc. Var. Partial Differential Equations}, 63 (2024), Paper No.~44.

\bibitem{FMP08}
N.~Fusco, F.~Maggi and A.~Pratelli,
The sharp quantitative isoperimetric inequality,
\textit{Ann. of Math. }, 168 (2008), 941--980.

\bibitem{GY}
N.~Ghoussoub and C.~Yuan,
Multiple solutions for quasi-linear PDEs involving the critical Sobolev and Hardy exponents,
\textit{Trans. Amer. Math. Soc.}, 352 (2000), no.~12, 5703--5743.

\bibitem{Lions} P.-L. Lions,
The concentration-compactness principle in the calculus of variations. The locally compact case, part 1,
\textit{Ann. Inst. H. Poincar\'e C Anal. Non Lin\'eaire}, 1 (1984), 109--145.

\bibitem{LionsII}
P.-L.~Lions,
The concentration-compactness principle in the calculus of variations. The locally compact case, part 2,
\textit{Ann. Inst. H. Poincar\'e C Anal. Non Lin\'eaire}, 1 (1984), 223--283.

\bibitem{Neu20}
R.~Neumayer,
A note on strong-form stability for the Sobolev inequality,
\textit{Calc. Var. Partial Differential Equations}, 59 (2020), Paper No.~25.

\bibitem{Nguyen}
V.~H.~Nguyen,
The sharp Gagliardo--Nirenberg--Sobolev inequality in quantitative form,
\textit{J. Funct. Anal.}, 277 (2019), 2179--2208.

\bibitem{Seuffert}
F.~Seuffert,
\textnormal{A stability result for a family of sharp Gagliardo--Nirenberg inequalities},
\href{https://arxiv.org/abs/1610.06869}{arXiv:1610.06869} (2016).

\bibitem{Seuffert17}
F.~Seuffert,
An extension of the Bianchi--Egnell stability estimate to Bakry, Gentil, and Ledoux's generalization of the Sobolev inequality to continuous dimensions,
\textit{J. Funct. Anal.}, 273 (2017), 3094--3149.

\bibitem{WW22}
J.~Wei and Y.~Wu,
On the stability of the Caffarelli--Kohn--Nirenberg inequality,
\textit{Math. Ann.}, 384 (2022), 1509--1546.

\bibitem{WWFS}
J.~Wei and Y.~Wu,
Stability of the Caffarelli--Kohn--Nirenberg inequality along the Felli--Schneider curve: Critical points at infinity,
\textit{Proc. Lond. Math. Soc. (3)}, 132 (2026),  Paper No.~e70146.
%\href{https://doi.org/10.1112/plms.70146}{doi:10.1112/plms.70146}.

\bibitem{ZZ} C. Zhang and X. Zhang,
Stability estimates for Gagliardo--Nirenberg--Sobolev inequality,
\textit{Math. Ann.}, 392 (2025),  5235--5273.
%\href{https://doi.org/10.1007/s00208-025-03224-4}{doi:10.1007/s00208-025-03224-4}.

\bibitem{ZZFS}
Y.~Zhou and W.~Zou,
Degenerate stability of critical points of the Caffarelli--Kohn--Nirenberg inequality along the Felli--Schneider curve,
\textit{J. Lond. Math. Soc. (2)}, 113 (2026), Paper No.~e70454.
%\href{https://doi.org/10.1112/jlms.70454}{doi:10.1112/jlms.70454}.

\bibitem{ZZCKN}
Y.~Zhou and W.~Zou,
The stability on the Caffarelli--Kohn--Nirenberg and Hardy-type inequalities and beyond,
\textit{J. Differential Equations}, 450 (2026), Paper No.~113738.
\end{thebibliography}
\end{document}